\documentclass[11pt,a4paper]{article}

\usepackage[T1]{fontenc}
\usepackage[english]{babel}
\usepackage{amsmath}
\usepackage{amssymb}
\usepackage{amsthm}
\usepackage{mathtools}
\usepackage{dsfont}
\usepackage{graphicx}
\usepackage[square, numbers, sort]{natbib}
\usepackage{geometry}
\usepackage[pdfpagelabels=false]{hyperref}
\usepackage[shortlabels]{enumitem}

\numberwithin{equation}{section}

\newcommand{\1}[1]{\mathds{1}_{ \{ #1 \} }}
\newcommand{\R}{\ensuremath{\mathbb{R}}}
\newcommand{\N}{\ensuremath{\mathbb{N}}}

\newcommand{\abs}[1]{\left\lvert #1 \right\rvert}

\newcommand{\Pb}[2]{\mathbb{P}_{#1}\bigl( #2 \bigr)}
\newcommand{\Pbe}[3]{\mathbb{P}_{#1}^{#2}\bigl( #3 \bigr)}
\newcommand{\E}[2]{\mathbb{E}_{#1}\!\Bigl[ #2 \Bigr]}
\newcommand{\Ee}[3]{\mathbb{E}_{#1}^{#2}\Bigl[ #3 \Bigr]}

\newcommand{\Qo}{\widehat{\mathbb{P}}^\xi}
\newcommand{\EQo}{\widehat{\mathbb{E}}^\xi}
\newcommand{\mP}{\hat{\nu}}

\newtheorem{theorem}{Theorem}[section]
\newtheorem{proposition}[theorem]{Proposition}
\newtheorem{lemma}[theorem]{Lemma}
\newtheorem{corollary}[theorem]{Corollary}

\newtheorem*{remark}{Remark}

\title{Branching Brownian motion with increased branching rate on the half-line}

\author{
  	Pascal Hanigk
  	\thanks{Institut für Mathematik, 
    Johannes Gutenberg-Universität Mainz,
    Staudingerweg 9,
    55099 Mainz, Germany.
    Email: \url{pahanigk@uni-mainz.de}}
    \and
     Lisa Hartung
    \thanks{Institut für Mathematik, 
    Johannes Gutenberg-Universität Mainz,
    Staudingerweg 9,
    55099 Mainz, Germany \& RMU Co-Affiliate of Technical University Darmstadt, Germany.
    Email: \url{lhartung@uni-mainz.de}}
}

\date{December 14, 2026}

\begin{document}

\maketitle

\begingroup
\renewcommand{\thefootnote}{}
\endgroup

\begin{abstract}
We study branching Brownian motion with branching rate $\mu_-$ on the negative half-line and an increased branching rate $\mu_+>\mu_-$ on the positive half-line, and investigate the minimal particle position and the associated extremal process.
If $\mu_+>2\mu_-$, the extremal process converges to a randomly shifted decorated Poisson point process whose decorations are those of a branching Brownian motion with branching rate $\mu_-$ conditioned on a large deviation event for its minimum. The random shift is given by the limit of a martingale built from particles that stay in the positive half-line.

In contrast to standard branching Brownian motion, minimal particles typically perform an excursion in the positive half-line, where branching is faster, for an approximately deterministic fraction of the time before descending to their final position.
This excursion produces the martingale limit, and the late, unusually fast descent gives rise to the large deviation decorations.
\end{abstract}

\thispagestyle{empty}
\tableofcontents

\section{Introduction and main results}
Branching Brownian motion (BBM) is a particle system in continuous time in which a single initial particle moves as a standard Brownian motion and, after an independent exponential waiting time, is replaced by a random number of offspring, each of which evolves independently according to the same rules. It is a prototype of a spatial branching process and has been studied extensively over the last decades, not least because of its connection with the F-KPP equation, whose solutions can be expressed through the law of the extremal particle positions of BBM.

The extremal particles of BBM with a constant branching rate are by now well understood. For binary branching at rate $1$, Bramson \cite{Bramson1978,bramson1983convergence} showed that the minimal particle position $M_t$ is located at $-\sqrt{2}t+\frac{3}{2\sqrt{2}}\log t+O(1)$ and that, after this centering, it converges in law. Lalley and Sellke \cite{LalleySellke87} identified the limit as a Gumbel distribution randomly shifted by the limit of the derivative martingale. The full extremal process was described by Arguin, Bovier and Kistler \cite{BBMextremal2013} and by A{\"{\i}}d{\'e}kon, Berestycki, Brunet and Shi \cite{BBMtip2013}: it is a randomly shifted decorated Poisson point process, whose Poisson points have an exponential intensity and whose decorations are given by BBMs conditioned on an unusually large displacement. 

A natural question is how this picture changes in the presence of inhomogeneities. BBM with time-inhomogeneous variance, also called variable-speed BBM, and its extremes have been studied extensively; see, for example, \cite{FangZeitouni2012,MaillardZeitouni2016,TwoSpeedExtremal2014,VarSpeedBBM2015,VarSpeedBBM2020,VarSpeedBBM2025}.
Notably, in the weakly correlated regime \cite{TwoSpeedExtremal2014,VarSpeedBBM2015}, the extremal process exhibits a new family of decorations, which are no longer those of standard BBM: they are the extremal processes of a BBM conditioned on a large deviation event for its maximum, i.e.\ on its extremal particle having a linear speed strictly larger than the typical one. Berestycki, Brunet, Cortines and Mallein \cite{lDevExtremal} gave a simple backward construction of this one-parameter family of point processes along the trajectory of the extremal particle.

Branching Brownian motions with spatially inhomogeneous branching rates have received considerable attention as well, but results on the fine structure of the extremes are much scarcer than in the time-inhomogeneous case. Lalley and Sellke \cite{LS1988,LS1989} studied BBM with an integrable branching rate that vanishes at $\pm\infty$, and the degenerate case of catalytic branching at a single point was investigated in \cite{BocharovHarris2016,CatalyticBBM2020}. Branching rates that grow polynomially in space were considered in \cite{HH2009}. For periodic branching rates, Lubetzky, Thornett and Zeitouni \cite{LTZ2022} established convergence in distribution of the centered maximum along subsequences, and for spatially random branching rates, \v{C}ern\'{y}, Drewitz and Oswald \cite{CDO2025} proved quenched tightness of the centered maximum. In two dimensions, an angle-dependent branching rate leads to a polynomial slowdown of the maximal displacement \cite{BGP2026}.
To the best of our knowledge, the convergence of the full extremal process has so far not been obtained for any non-degenerate spatially inhomogeneous branching rate.

In this article we consider one of the simplest spatially inhomogeneous environments in which the extremes are affected in a non-trivial way: particles branch at rate $\mu_+$ on the positive half-line and at the lower rate $\mu_-$ on the negative half-line, and we study the minimal particles, i.e.\ the extremes on the side with the lower branching rate. 
This environment already appeared in our previous work \cite{drewitz2026sublinearpowerlawgrowthlevel}, and similarly in \cite{HN2022}, in the analysis of level sets of the F-KPP equation with a spatially varying reaction term, which is dual to BBM with spatially inhomogeneous branching rates.
Under the assumption $\mu_+>2\mu_-$, we show that minimal particles spend a roughly deterministic fraction of time in the positive half-line before descending linearly, and that the extremal process converges to a randomly shifted decorated Poisson point process. Its decorations are those of a BBM with branching rate $\mu_-$ conditioned on a large deviation event for its minimum, similar to the decorations of variable-speed BBM in the weakly correlated regime.

\subsection{Inhomogeneous branching Brownian motion}
We define a \emph{branching Brownian motion in environment $\xi$} (BBM$\xi$) as follows. Fix an environment $\xi: \mathbb{R} \to [0,\infty)$ and an initial position $x \in \mathbb{R}$. A single particle starts at $x$ and evolves as a standard Brownian motion $(B_t)_{t\geq0}$ on $\mathbb{R}$. While at position $y$, the particle dies at rate $\xi(y)$, meaning that its lifetime $\sigma$ satisfies
\[
\mathbb{P}_x^\xi(\sigma > t) = \E{x}{\exp\Bigl(-\int_0^t \xi(B_s)\,\mathrm{d}s\Bigr)}, \quad t \geq 0;
\]
equivalently, $\sigma = \inf\big\{t\geq0:\int_0^t\xi(B_s)\,{\rm d} s \geq S \big\}$
for an independent exponentially distributed random variable $S$ with rate $1$.
Upon death at position $y$, the particle gives birth to $k$ offspring with probability $p_k$, $k\in\N$, where $\N=\{1,2,\dots\}$. The new particles start at position $y$ and evolve independently of everything else, according to the same stochastic behavior as their parent.
Note that every particle has at least one offspring, so genealogies do not die out. We allow $p_1>0$, i.e.\ a particle may be replaced by a single descendant; consequently, a particle at position $y$ branches into more than one particle at rate $\xi(y)(1-p_1)$.
In order to use classical tools for branching Brownian motions, specifically the many-to-one and many-to-two lemmas (Lemmas~\ref{lem:many-to-one} and~\ref{lem:many-to-two}) and their analogues for stopping lines (Lemmas~\ref{lem:stopping_line1} and~\ref{lem:stopping_line2}), we impose the following moment conditions on the offspring distribution:
\begin{equation}\label{eq:mom_offspr}
    \sum_{k=1}^\infty p_k=1,\quad \sum_{k=1}^\infty kp_k = 2, \quad \text{and} \quad
  m_2 \coloneqq \sum_{k=1}^\infty k^2 p_k<\infty.
\end{equation}
We denote the corresponding probability measure by $\mathbb{P}_x^\xi$ and write $\mathbb{E}_{x}^\xi$ for the respective expectation. When $\xi \equiv c$ is constant, we write $\mathbb{P}_x^c$ instead.
We denote by $N(t)$ the (random) set of particles alive at time $t$, and for $\nu\in N(t)$ we let $(X_s^\nu)_{s\in[0,t]}$ be the trajectory of $\nu$ and its ancestors. Furthermore, $M_t \coloneqq \min \{ X^\nu_t : \nu\in N(t) \}$ denotes the position of the leftmost particle at time $t\geq0$.

\subsection{Results}
We focus on branching Brownian motion in the piecewise constant environment
\begin{equation}\label{def:xi}
    \xi(z) \coloneqq \begin{cases}
        \mu_+, & z\geq0, \\
        \mu_-, & z<0,
    \end{cases}
\end{equation}
for fixed $\mu_+,\mu_->0$ with
\begin{equation}\label{eq:main_assumption}
    \mu_+ > 2\mu_-;
\end{equation}
see Section~\ref{sec:discussion} for a discussion of this assumption.

\paragraph{The random shift.}
To describe the martingale that determines the random shift, let $r>0$ and define
\begin{equation}\label{def:D_t^r}
    D_t^{(r)} \coloneqq {\rm e}^{-\mu_+t}\sum_{\nu\in N(t)} X_t^\nu\, \1{X_l^\nu \geq0  \,\forall\, l\in[r,t]}, \qquad t\geq r.
\end{equation}
Only particles that stay in the positive half-line after time $r$ contribute to $D^{(r)}_t$; after time $r$, these branch at rate $\mu_+$ .
By the branching property and the many-to-one lemma, $(D_t^{(r)})_{t\geq r}$ is a non-negative martingale with respect to the natural filtration $(\mathcal{F}_t)_{t\geq r}$ and therefore has an almost sure limit $D^{(r)}_\infty \coloneqq \lim_{t\to\infty} D_t^{(r)}$.
Since $D_t^{(r)}$ is non-decreasing in $r$ for every realization, so is $D^{(r)}_\infty$, and hence
\begin{equation}\label{def:D}
    \mathcal{D} \coloneqq \sup_{\substack{r>0 \\ r\in\mathbb{Q}}}\Bigl(\lim_{t\to\infty} D_t^{(r)}\Bigr)
\end{equation}
exists almost surely.
\begin{lemma}\label{lem:K^r_limit_welldefined}
    The iterated limit
    \begin{equation*}
        \lim_{r\to\infty}\lim_{t\to\infty}D^{(r)}_t = \mathcal{D}
    \end{equation*}
    exists almost surely and in $L^1$. Moreover, $\Pbe{0}{\xi}{\mathcal{D}\in(0,\infty)}=1$.
\end{lemma}
The proof is given in Appendix~\ref{sec:martingale}; it uses a second-moment estimate for the $L^1$-convergence and a zero-one argument for the almost sure positivity.

\paragraph{The extremal process.}
Define
\begin{equation}\label{def:m(t)}
    m_\mu(t) \coloneqq \frac{\mu_+t}{\sqrt{2(\mu_+-\mu_-)}} - \frac{3\log(t)}{2\sqrt{2(\mu_+-\mu_-)}}.
\end{equation}
Throughout the article we write
\begin{equation}\label{def:lambda_rho0}
    \lambda\coloneqq\mu_+-\mu_- \quad\text{and}\quad \rho_0\coloneqq\sqrt{2\lambda}
\end{equation}
and abbreviate
\begin{equation}\label{def:m(t)_v_l}
    v_\mu \coloneqq \frac{\mu_+}{\rho_0} \quad\text{ and }\quad \ell_\mu(t) \coloneqq \frac{3}{2\rho_0}\log(t),
\end{equation}
so that $m_\mu(t) = v_\mu t - \ell_\mu(t)$. Our object of interest is the limit of the centered point process
\begin{equation}\label{def:E_t}
    \mathcal{E}_t \coloneqq \sum_{\nu\in N(t)} \delta_{X^\nu_t + m_\mu(t)}.
\end{equation}
In order to characterize $\lim_{t\to\infty}\mathcal{E}_t$, we introduce the point process describing the configuration seen from a minimal particle. Let $(\sigma_k)_{k\in\N}$ be the atoms of a Poisson point process on $[0,\infty)$ with intensity $2\mu_-\,{\rm d}s$, and let $(\mathcal{O}_k)_{k\in\N}$ be i.i.d.\ random variables, independent of $(\sigma_k)_{k\in\N}$, with the size-biased offspring distribution
\begin{equation}\label{def:size_biased}
    \mathbb{P}(\mathcal{O}_k = j) = \widetilde p_j \coloneqq \frac{jp_{j}}{2}, \qquad j\in\N.
\end{equation}
Given $(\mathcal{O}_k)_{k\in\N}$, let $(N^{(k,i)})_{k\in\N,\,1\leq i<\mathcal{O}_k}$ be independent branching Brownian motions started at $0$, with constant branching rate $\mu_-$ and offspring distribution $(p_j)_{j\in\N}$, and let $(B_s)_{s\geq0}$ be an independent standard Brownian motion. For $\rho>\sqrt{2\mu_-}$ define
\begin{equation}\label{def:B_rho}
    \mathcal{B}^\rho \coloneqq \delta_0 + \sum_{k\in\N,\,i<\mathcal{O}_k}\ \sum_{\nu\in N^{(k,i)}(\sigma_k)} \delta_{B_{\sigma_k} + X^\nu_{\sigma_k}+\rho\,\sigma_k}.
\end{equation}
\begin{figure}[htbp]
\centering
\includegraphics[width=0.6\textwidth]{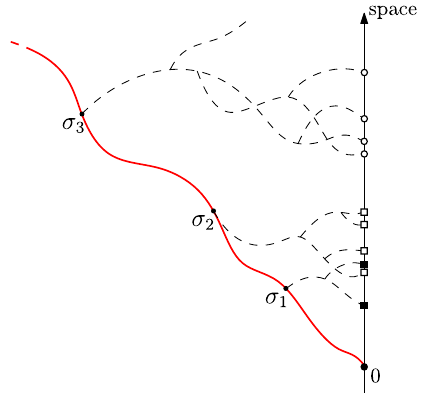}
\caption{A sketch of $\mathcal{B}^\rho$ with binary branching. The red line shows a Brownian motion with drift, run backward in time; the marks on the space axis are the atoms of $\mathcal{B}^\rho$.}
\label{fig:decoration}
\end{figure}
In words, $\mathcal{B}^\rho$ consists of an atom at $0$ and, for every $k$, the positions at time $\sigma_k$ of $\mathcal{O}_k-1$ independent branching Brownian motions, shifted by $B_{\sigma_k}+\rho\,\sigma_k$. 
A sketch of $\mathcal{B}^\rho$ in the case of binary branching is provided in Figure~\ref{fig:decoration}.
The proof of \cite[Lemma~2.2]{lDevExtremal}, adapted from binary branching to general offspring distributions, shows that $\mathcal{B}^\rho$ is almost surely locally finite. Moreover, \cite[Lemma~2.4]{lDevExtremal} gives that
\begin{equation}\label{def:q_B}
    q_{\mathcal{B}} \coloneqq \mathbb{P}\bigl(\mathcal{B}^{\rho_0}((-\infty,0))=0\bigr) > 0,
\end{equation}
since $\rho_0>\sqrt{2\mu_-}$ by \eqref{eq:main_assumption}.
We write $\overline{\mathcal{B}}$ for a point process with the law of $\mathcal{B}^{\rho_0}$ conditioned on $\{\mathcal{B}^{\rho_0}((-\infty,0))=0\}$, i.e.\ conditioned on the atom at $0$ being its minimum.
Finally, let
\begin{equation}\label{def:r_*}
    r_* \coloneqq \frac{\mu_+-2\mu_-}{2\lambda} \in (0,1)
\end{equation}
and
\begin{equation}\label{def:C_star}
    C_\ast \coloneqq \frac{q_{\mathcal{B}}}{\sqrt{2\pi}\,\lambda\,r_*^{3/2}}.
\end{equation}
Our main theorem characterizes the limit of $\mathcal{E}_t$ from \eqref{def:E_t}.
\begin{theorem}\label{thm:main}
    Under $\mathbb{P}_{0}^{\xi}$, the point process $\mathcal{E}_t$ converges in distribution, with respect to the topology of vague convergence, to
    \[
        \mathcal{E} \coloneqq \sum_{i,j}\delta_{x_i+\Delta^{(i)}_j},
    \]
    where, conditionally on $\mathcal{D}$ from \eqref{def:D}, $(x_i)_i$ are the atoms of a Poisson point process with intensity $C_\ast\,\mathcal{D}\,\rho_0\,{\rm e}^{\rho_0x}\,{\rm d}x$, and for each $i$, $(\Delta^{(i)}_j)_j$ are the atoms of independent copies of $\overline{\mathcal{B}}$, independent of $\mathcal{D}$ and $(x_i)_i$.
\end{theorem}
As a consequence, the law of $M_t+m_\mu(t)$ converges to a randomly shifted Gumbel distribution.
\begin{corollary}\label{cor:min}
    With $C_\ast$ as in \eqref{def:C_star}, for all $y\in\R$,
    \begin{equation*}
        \lim_{t\to\infty}\Pbe{0}{\xi}{M_t + m_\mu(t) \geq y} = \Ee{0}{\xi}{\exp\bigl\{-C_\ast\, \mathcal{D}\,{\rm e}^{\rho_0y}\bigr\}}.
    \end{equation*}
\end{corollary}

\begin{figure}[htbp]
\centering
\includegraphics[width=0.9\textwidth]{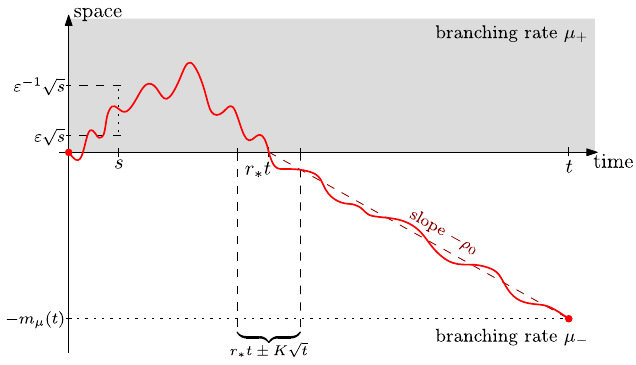}
\caption{Typical trajectory of a minimal particle. The particle performs an excursion in the positive half-line up to time $r_*t+O(\sqrt{t})$. In order to reach the height $-m_\mu(t)$ in the remaining time $(1-r_*)t=\frac{v_\mu t}{\rho_0}$, it moves with slope $-\rho_0$ afterwards.}
\label{fig:heuristic}
\end{figure}

\paragraph{Trajectories of minimal particles.}
As part of the proof of Theorem~\ref{thm:main}, we characterize the trajectories of minimal particles. The parameter $r_*$ from \eqref{def:r_*} is the fraction of time that a minimal particle spends in the positive half-line.
For $\varepsilon,s,K,t>0$ define
\begin{equation}\label{def:N_sK}
\begin{split}
\mathcal{N}_{\varepsilon,s,K}(t) \coloneqq \Big\{ \nu\in N(t) : \,
    & \varepsilon\sqrt{s} \leq X_s^\nu \leq \varepsilon^{-1}\sqrt{s} , \\
    & X^\nu_l \geq 0 \text{ for all } l\in [s, r_*t - K\sqrt{t}), \\
    & X^\nu_l < 0 \text{ for all } l\in (r_*t + K\sqrt{t},t] \Big\}.
\end{split}
\end{equation}
\begin{theorem}\label{thm:localization1}
    For every fixed $y\in\R$,
    \begin{equation*}
        \lim_{\varepsilon\downarrow0}\limsup_{s\to\infty}\limsup_{K\to\infty}\limsup_{t\to\infty} \Pbe{0}{\xi}{\exists\nu\in N(t)\setminus\mathcal{N}_{\varepsilon,s,K}(t) : X^\nu_t\leq -m_\mu(t)-y} = 0.
    \end{equation*}
\end{theorem}
In words, with high probability every particle that is minimal at time $t$ is at height of order $\sqrt{s}$ at a fixed time $s$, stays in the positive half-line until time $r_*t-K\sqrt{t}$, and stays in the negative half-line after time $r_*t+K\sqrt{t}$. This is illustrated in Figure~\ref{fig:heuristic}.

\subsection{Discussion}\label{sec:discussion}

\paragraph{Heuristics for the first order of $M_t$.}
The trajectory of minimal particles is determined by a trade-off between the number of particles and the probability for a single Brownian motion to reach a low level. With the environment $\xi$ from \eqref{def:xi}, most particles are on the positive half-line, while we are interested in the extremes on the negative half-line. Consider a particle that stays in the positive half-line until time $rt$, $r\in[0,1]$, and then moves to the level $-vt$. By the many-to-one lemma, the expected number of such particles is, to exponential order, ${\rm e}^{t f_v(r)}$ with
\[
    f_v(r) \coloneqq \mu_+r+\mu_-(1-r)-\frac{v^2}{2(1-r)}.
\]
For a given $v>0$, the optimal time to begin the descent to level $-vt$ is obtained by finding the maximizer of $r\mapsto f_v(r)$.
The maximizer of $f_v$ is $r_v=1-v/\rho_0$, provided it lies in $[0,1]$, and then $f_v(1-v/\rho_0)=\mu_+-\rho_0v$. Among particle following this strategy is, the minimal one is located, to first order, at the level $-vt$ with $f_v(r_v)=0$, i.e.\ at $v=\mu_+/\rho_0=v_\mu$, which corresponds to $r_v=1-\frac{\mu_+}{2\lambda}=r_*$. Hence minimal particles stay in the positive half-line until time $r_*t$ and then descend to level $-v_\mu t$ over time $(1-r_*)t$. Since $v_\mu t=\rho_0(1-r_*)t$, they do so with slope $-\rho_0$; see Figure~\ref{fig:heuristic}. This heuristic requires $r_*>0$, which is equivalent to \eqref{eq:main_assumption}. Theorem~\ref{thm:localization1} makes it rigorous.
\begin{remark}[Branching random walk]
    Consider a branching random walk (BRW) with standard Gaussian increments in which a particle at position $x$ has mean offspring number $\mathcal{O}_+$ if $x\geq0$ and $\mathcal{O}_-$ if $x<0$, where $\mathcal{O}_+>\mathcal{O}_-\geq1$. The heuristic above carries over with $\mu_\pm$ replaced by $\log \mathcal{O}_\pm$: by the many-to-one lemma, the expected number of particles that stay in the positive half-line until generation $rn$ and then move to the level $-vn$ is, to exponential order,
    \[
        \mathcal{O}_+^{rn}\, \mathcal{O}_-^{(1-r)n}\, {\rm e}^{-\frac{v^2n}{2(1-r)}}.
    \]
    Hence, with $\tilde\lambda\coloneqq\log \mathcal{O}_+-\log \mathcal{O}_-$ and $\tilde\rho_0\coloneqq\sqrt{2\tilde\lambda}$, minimal particles should stay in the positive half-line until generation $\tilde r_*n$, where
    \[
        \tilde r_*\coloneqq\frac{\log \mathcal{O}_+-2\log \mathcal{O}_-}{2\tilde\lambda},
    \]
    and then descend with slope $-\tilde\rho_0$ to the level $-\frac{\log \mathcal{O}_+}{\tilde\rho_0}\,n$. This requires $\tilde r_*>0$, i.e.\ $\mathcal{O}_+>\mathcal{O}_-^2$, the analogue of \eqref{eq:main_assumption}. We therefore expect an analogue of Theorem~\ref{thm:main}: the extremal process should converge to a randomly shifted decorated Poisson point process with intensity proportional to ${\rm e}^{\tilde\rho_0x}\,{\rm d}x$, whose decorations are those of a BRW with mean offspring $\mathcal{O}_-$ conditioned on a large deviation of its minimum. These decorations, the BRW counterpart of $\overline{\mathcal{B}}$, also appear in the two-speed BRW \cite{TwoSpeedBRW}.
\end{remark}

\paragraph{Comparison with standard BBM.}
When $\mu_+ = \mu_- = 1$ (constant branching rate), it is known from \cite{BBMextremal2013,BBMtip2013} that
\begin{equation*}
    \lim_{t\to\infty}\sum_{\nu\in N(t)}\delta_{X^\nu_t+\sqrt{2}t-\frac{3}{2\sqrt{2}}\log t} \overset{d}{=} \sum_{i,j\in\N} \delta_{x_i+\Delta_j^{(i)}},
\end{equation*}
where, conditionally on the limit $Z_\infty$ of the derivative martingale, $(x_i)_i$ are the atoms of a Poisson point process with intensity $CZ_\infty\sqrt{2}{\rm e}^{\sqrt{2}x}{\rm d}x$, and for each $i$ the $(\Delta^{(i)}_j)_j$ are the atoms of independent copies of the limit of $\sum_{\nu\in N(t)}\delta_{X^\nu_t-M_t}$ conditioned on $\{M_t+\sqrt{2}t<0\}$. In this case, minimal particles stay within distance of order $\sqrt{t}$ of the line $s\mapsto -\sqrt{2}s$.

Theorem~\ref{thm:main} shows that the extremal process has the same structure for the environment \eqref{def:xi}, but both ingredients change. The random shift $\mathcal{D}$ stems from the particles that stay in the positive half-line, in accordance with the excursion of minimal particles in Theorem~\ref{thm:localization1}. The decorations stem from the final descent: since $\rho_0>\sqrt{2\mu_-}$, a minimal particle descends faster than the minimal particles of a BBM with constant branching rate $\mu_-$, which move at speed $\sqrt{2\mu_-}$. Accordingly, its cluster is that of a BBM with branching rate $\mu_-$ conditioned on an unusually small minimum, and $\mathcal{B}^{\rho_0}$ is the backward construction of \cite{lDevExtremal}, extended to general offspring distributions. In particular, for binary branching and up to a reflection and Brownian scaling, $\overline{\mathcal{B}}$ has the law of the decorations that also appear for variable-speed BBM in the weakly correlated regime \cite{TwoSpeedExtremal2014, VarSpeedBBM2015}. 
Thus the spatial inhomogeneity produces the same decorations as a time inhomogeneity, although the underlying mechanism is different: here the minimal particle is faster than the minimal particles of a BBM with branching rate $\mu_-$ because it starts its descent late, not because the variance changes.
The logarithmic correction in $m_\mu(t)$ is again of the form $\frac{3}{2}\log t$, divided by the slope $\rho_0$ of the final descent.

The constant $C_\ast$ from \eqref{def:C_star} has two sources. The factor $\bigl(\sqrt{2\pi}\,\lambda\,r_*^{3/2}\bigr)^{-1}$ comes from the expected number of particles that leave the positive half-line around time $r_*t$ and then descend to the minimal level; the time these particles still spend above $0$ before their final descent is already included (see the remark after Proposition~\ref{prop:Erho_limit}). The factor $q_{\mathcal{B}}$ accounts for the fact that each atom $x_i$ is the minimum of its cluster.

\paragraph{The case $\mu_+\leq2\mu_-$.}
If $\mu_+\leq2\mu_-$, the maximizer in the heuristic above is at $r=0$, so minimal particles do not perform an excursion of linear length. In \cite{drewitz2026sublinearpowerlawgrowthlevel} we obtained a tightness result for $\mu_+=2\mu_-$; in that case, minimal particles seem to perform an excursion of order $\sqrt{t}$ rather than of linear order.
The methods of this article are not sufficient to prove the convergence of the extremal process in that case, and we leave the description of the extremal process for $\mu_+\leq2\mu_-$ for future work.

\paragraph{Organization of the paper.}
In Section~\ref{sec:loc} we prove the localization results leading to Theorem~\ref{thm:localization1}, whose proof is completed in Section~\ref{sec:path}. Section~\ref{sec:change_of_measure} introduces a change of measure, which we use in Section~\ref{sec:extr_process} to analyze the extremal process. The proofs of Theorem~\ref{thm:main} and Corollary~\ref{cor:min} are given in Section~\ref{sec:main_proof}. The appendices contain the proof of Lemma~\ref{lem:K^r_limit_welldefined} (Appendix~\ref{sec:martingale}), the many-to-one and many-to-two lemmas for stopping lines (Appendix~\ref{sec:many}), and the Laplace transforms of Brownian occupation times on the positive half-line (Appendix~\ref{sec:laplace}). The latter are used mainly in Section~\ref{sec:loc}.

\paragraph{Notation.} We use generic constants such as $C,C'$ to represent positive finite constants that may change their value from one line to the next within an inequality. For a function $t\mapsto a_t$ we write $a_t=o_t(1)$ if $\lim_{t\to\infty}a_t=0$.

\paragraph{Statement on AI usage.} We used Opus 5.5 for proofreading and to check the text for grammatical, notational and stylistic inconsistencies.
AI tools were not used to develop mathematical ideas or in the writing of the first draft.
All suggested changes were reviewed by the authors, who take full responsibility for the content of the paper.

\paragraph{Acknowledgment.} The work of PH and LH was partly funded by the Deutsche Forschungsgemeinschaft (DFG, German Research Foundation) through Project-ID 44391315 within SPP 2265.

\section{Localization results}\label{sec:loc}
This section establishes trajectory localization properties of minimal particles in BBM$\xi$.
Any constant $C>0$ appearing in this section may depend on $\mu_+$ and $\mu_-$. In Section~\ref{sec:h_0} we prove that minimal particles pass through the origin for the last time at time $r_*t+O(\sqrt{t})$. We then infer bounds on the first hitting time of the origin when starting above zero.
In Section~\ref{sec:a_s} we prove that at fixed times $s$, as $t\to\infty$, the height of particles that are minimal at time $t$ is of order $\sqrt{s}$.
Lastly, Section~\ref{sec:path} is dedicated to proving that minimal particles indeed perform an excursion above the origin until a time $r_*t+O(\sqrt{t})$ and then stay below zero afterwards, hence proving Theorem~\ref{thm:localization1}.

Recall $\lambda=\mu_+-\mu_-$ and $\rho_0=\sqrt{2\lambda}$ from \eqref{def:lambda_rho0}.

\subsection{Hitting times of zero}\label{sec:h_0}

In this section we prove that minimal particles  at time $t$ cross the origin for the last time at time $r_*t+O(\sqrt{t})$. Moreover, we infer bounds on the first hitting time of the origin when the BBM is started from $z\geq 0$.
To that end, we define for $\nu\in N(t)$,
\begin{equation}\label{def:h-g}
    h^\nu_0 \coloneqq \inf\{s>0 : X^\nu_s=0 \}, \qquad g_t^\nu \coloneqq \sup\{s\in[0,t] : X^\nu_{s}=0\}
\end{equation}
the first hitting time and the last passage time of the origin of the particle $\nu$. Moreover, let
\begin{equation}\label{def:Ng}
    \mathcal{N}^g_K(t) \coloneqq \{ \nu\in N(t) : \abs{g^\nu_t-r_*t}\leq K\sqrt{t} \}.
\end{equation}
We will also need to control the time a Brownian motion $(B_t)_{t\geq0}$ spends in $[0,\infty)$. Define
\begin{equation}\label{def:T_occ}
    T_t^{\geq0} \coloneqq \int_0^t \1{B_s\geq 0}\,\mathrm{d}s.
\end{equation}
We first prove that minimal particles leave the origin at times close to $r_*t$. 
\begin{proposition}\label{prop:g_t}
    There exists a constant $C>0$ such that
    for every fixed $z\geq0$, every $y=o(\sqrt{t})$ and $K\geq1$,
    \begin{equation*}
    \begin{split}
        &\Pbe{z}{\xi}{\exists\nu\in N(t)\setminus\mathcal{N}^g_K(t) : X_t^\nu \leq -v_\mu t-y}\leq \frac{C(z\vee1)}{(r_*t)^{3/2}}{\rm e}^{-\rho_0y}\,{\rm e}^{-\lambda K^2}
    \end{split}
    \end{equation*}
    for $t$ large enough.
    In particular, for every fixed $y\in\R$,
    \begin{equation*}
        \lim_{K\to\infty}\limsup_{t\to\infty}\Pbe{z}{\xi}{\exists\nu\in N(t)\setminus\mathcal{N}^g_K(t) : X_t^\nu \leq -m_\mu(t)-y} = 0.
    \end{equation*}
\end{proposition}
\begin{proof}
    By definition \eqref{def:Ng} of $\mathcal{N}^g_K(t)$ and Markov's inequality,
    \begin{equation}\label{eq:g_t-eq00}
    \begin{split}
        &\Pbe{z}{\xi}{\exists\nu\in N(t)\!\setminus\!\mathcal{N}^g_K(t) : X^\nu_t \leq -v_\mu t-y} \leq \Ee{z}{\xi}{\sum_{\nu\in N(t)} \1{\abs{g^\nu_t-r_*t}>K\sqrt{t},\, X^\nu_t \leq -v_\mu t-y} }.
    \end{split}
    \end{equation}
    Since $\xi=\mu_-+\lambda\mathds{1}_{[0,\infty)}$, we have $\int_0^t\xi(B_r)\,{\rm d}r=\mu_-t+\lambda T^{\geq0}_t$.
    Applying the many-to-one lemma (Lemma~\ref{lem:many-to-one}) to the right hand side of \eqref{eq:g_t-eq00} thus yields that it equals
    \begin{equation}\label{eq:g_t-eq0}
        {\rm e}^{\mu_-t}\,\E{z}{{\rm e}^{\lambda T_t^{\geq0}} \1{\abs{g_t-r_*t} > K\sqrt{t},\,B_t\leq-v_\mu t-y}}.
    \end{equation}
    We first consider $z>0$. Since $\rho_0\,v_\mu = \mu_+$ and therefore $1-\frac{v_\mu}{\rho_0}=1-\frac{\mu_+}{2\lambda}=r_*$, Lemma~\ref{lem:BB_laplace3} yields that the right hand side of \eqref{eq:g_t-eq0} equals
    \begin{align}\label{eq:g_t-eq1}
        \frac{z\,{\rm e}^{-\rho_0y}}{\lambda(2\pi)^{3/2}} \int_{0}^t \frac{{\rm e}^{-\lambda\frac{(s-r_*t+y/\rho_0)^2}{t-s}}}{(t-s)^{1/2}s^{3/2}} f(s) \1{\abs{s-r_*t}>K\sqrt{t}}\,{\rm d}s
    \end{align}
    where
    \[
        f(s) \coloneqq f(s,z) \coloneqq s^{3/2} \int_{0}^s \frac{{\rm e}^{-\frac{z^2}{2h}}}{h^{3/2}} \frac{1-{\rm e}^{-\lambda (s-h)}}{(s-h)^{3/2}}\,{\rm d}h.
    \]
    After the change of variables $u = \frac{s-r_*t}{\sqrt{t}}$, the integral in \eqref{eq:g_t-eq1} becomes
    \begin{equation}\label{eq:g_t-eq2}
        (r_*t)^{-\frac32}\int_{-r_*\sqrt{t}}^{(1-r_*)\sqrt{t}}\frac{{\rm e}^{-\lambda\frac{(u+y/\sqrt{2\lambda t})^2}{(1-r_*)-u/\sqrt{t}}}}{((1-r_*)-u/\sqrt{t})^{\frac12}(1+u/(r_*\sqrt{t}))^{\frac32}} f(u\sqrt{t}+r_*t) \1{\abs{u}>K}\,{\rm d}u.
    \end{equation}
    By Lemma~\ref{lem:BB_laplace3_h} the function $f$ satisfies for every fixed $u$,
    \begin{align*}
        &\lim_{t\to\infty} f(u\sqrt{t}+r_*t) = \frac{\sqrt{2\pi}}{z} + 2\sqrt{\pi\lambda}.
    \end{align*}
    Applying dominated convergence to \eqref{eq:g_t-eq2} and using $y=o(\sqrt{t})$ therefore gives 
    \begin{equation}\label{eq:g_t-eq3}
        \eqref{eq:g_t-eq2} = \frac{1+o_t(1)}{(r_*t)^{3/2}(1-r_*)^{1/2}} \Bigl(\frac{\sqrt{2\pi}}{z} + 2\sqrt{\pi\lambda}\Bigr) \int_{-\infty}^\infty {\rm e}^{-\lambda \frac{u^2}{(1-r_*)}}\1{\abs{u}>K}\,{\rm d}u.
    \end{equation}
    Upper bounding
    \begin{equation}\label{eq:g_t-eq4}
        \int_{-\infty}^\infty {\rm e}^{-\lambda \frac{u^2}{(1-r_*)}}\1{\abs{u}>K}\,{\rm d}u \leq 2\lambda^{-1}{\rm e}^{-\lambda K^2},
    \end{equation}
    for $K\geq1$,
    and plugging this bound into \eqref{eq:g_t-eq3} and going back to \eqref{eq:g_t-eq1} provides
    \begin{equation}\label{eq:g_t-eq4.5}
    \begin{split}
        &\Pbe{z}{\xi}{\exists\nu\in N(t)\setminus\mathcal{N}^g_K(t) : X^\nu_t \leq -v_\mu t-y} \\
        &\quad\leq \frac{z\,{\rm e}^{-\rho_0y}}{\lambda^2(2\pi)^{3/2}} \frac{2(1+o_t(1))}{(r_*t)^{3/2}(1-r_*)^{1/2}} \Bigl(\frac{\sqrt{2\pi}}{z} + 2\sqrt{\pi\lambda}\Bigr) {\rm e}^{-\lambda K^2},
    \end{split}
    \end{equation}
    thereby proving the first assertion of Proposition~\ref{prop:g_t} for $z>0$. The second assertion follows by choosing $y=-\ell_\mu(t)+x$ with $x\in\R$ fixed and $\ell_\mu(t)$ from \eqref{def:m(t)_v_l}. Then $-\rho_0y=\frac32\log(t)-\rho_0x$, which cancels the $t^{-3/2}$ term and the right hand side of \eqref{eq:g_t-eq4.5} becomes independent of $t$. Letting $K\to\infty$, it then goes to $0$.
    
    The case $z=0$ follows by a similar, and slightly simpler, calculation. Applying \eqref{eq:BB_laplace_avg_<0} of Lemma~\ref{lem:BB_laplace_avg}, together with \eqref{eq:exp_optimal}, to \eqref{eq:g_t-eq0} yields
    \begin{equation}\label{eq:g_t-eq5}
    \begin{split}
        &\Pbe{0}{\xi}{\exists\nu\in N(t)\setminus\mathcal{N}^g_K(t) : X^\nu_t \leq -v_\mu t-y} \\
        &\quad\leq \frac{{\rm e}^{-\rho_0y}}{\lambda\,2\pi} \int_{0}^t \frac{1-{\rm e}^{-\lambda s}}{(t-s)^{1/2}s^{3/2}} {\rm e}^{-\lambda\frac{(s-r_*t+y/\rho_0)^2}{t-s}} \1{\abs{s-r_*t}>K\sqrt{t}}\,{\rm d}s.
    \end{split}
    \end{equation}
    The change of variables $u=\frac{s-r_*t}{\sqrt{t}}$ together with an application of the dominated convergence theorem, bounding the remaining integral by \eqref{eq:g_t-eq4}, yields
    \begin{align*}
        \eqref{eq:g_t-eq5} \leq \frac{{\rm e}^{-\rho_0y}}{\lambda^2\,2\pi} \frac{1+o_t(1)}{(r_*t)^{3/2}(1-r_*)^{1/2}} {\rm e}^{-\lambda K^2}.
    \end{align*}
    This proves Proposition~\ref{prop:g_t} for $z=0$ and the proof is finished.
\end{proof}
\begin{remark}
    Since the integration variable $s$ in \eqref{eq:g_t-eq1} represents the time at which a particle leaves the positive half-line (where particles branch at the higher rate $\mu_+$), the exponential term ${\rm e}^{-\lambda\frac{(s-r_*t+y/\rho_0)^2}{t-s}}$ reflects the trade-off between the gain of the branching rate $\mu_+$ and the cost of delaying the descent into the negative half-line. From this we also see that the descent optimally begins at time $r_*t+O(\sqrt{t})$.
    The function $f$ on the other hand represents a correlation term between the first and last passage time of the origin. It ensures that either $h_0^\nu$ is close to $g_t^\nu$, or, if conditioned otherwise, $h_0^\nu$ remains small.
\end{remark}
Following the previous proof, we obtain a first upper bound on the probability that $\{ M_t + m_\mu(t) \leq -y\}$.
\begin{lemma}\label{lem:first_bound}
    There exists a constant $C>0$ such that for every fixed $z\geq0$ and $y= o(\sqrt{t})$,
    \[
        \Pbe{z}{\xi}{M_t \leq -v_\mu t-y} \leq \frac{C(z\vee1)}{(r_*t)^{3/2}} {\rm e}^{-\rho_0y}
    \]
    for $t$ large enough. In particular, for $y\in\R$ fixed,
    \[
        \limsup_{t\to\infty}\Pbe{z}{\xi}{M_t + m_\mu(t) \leq -y} \leq C(z\vee1)\,{\rm e}^{-\rho_0y}.
    \]
\end{lemma}
\begin{proof}
    As in \eqref{eq:g_t-eq0},
    \begin{equation}\label{eq:first_bound-eq1}
        \Pbe{z}{\xi}{M_t \leq -v_\mu t-y} \leq {\rm e}^{\mu_-t}\,\E{z}{{\rm e}^{\lambda T_t^{\geq0}} \1{B_t\leq -v_\mu t-y}}.
    \end{equation}
    Rewriting the right hand side as in \eqref{eq:g_t-eq1}--\eqref{eq:g_t-eq3} with $K=0$, we obtain that there exist two constants $C,C^\prime>0$ such that
    \begin{equation*}
    \begin{split}
        {\rm e}^{\mu_-t}\,\E{z}{{\rm e}^{\lambda T_t^{\geq0}} \1{B_t\leq -v_\mu t-y}} = \frac{C(1+\rho_0z)(1+o_t(1))}{(r_*t)^{3/2}} {\rm e}^{-\rho_0y}
    \end{split}
    \end{equation*}
    for $z>0$
    and
    \begin{equation*}
    \begin{split}
        {\rm e}^{\mu_-t}\,\E{0}{{\rm e}^{\lambda T_t^{\geq0}} \1{B_t\leq -v_\mu t-y}} = \frac{C^\prime(1+o_t(1))}{(r_*t)^{3/2}} {\rm e}^{-\rho_0y}
    \end{split}
    \end{equation*}
    for $z=0$. Plugging these into \eqref{eq:first_bound-eq1} finishes the proof.
\end{proof}
Let
\begin{equation}\label{def:Nh+}
    \mathcal{N}^h_{K,+}(t) \coloneqq \{ \nu\in N(t) : h^\nu_0 \leq r_*t+K\sqrt{t} \}.
\end{equation}
As an immediate consequence of Proposition~\ref{prop:g_t} we get that particles $\nu\notin\mathcal{N}^h_{K,+}(t)$ cannot become minimal.
\begin{lemma}\label{lem:h_0+}
    There exists a constant $C>0$ such that
    for $z>0$ fixed, $y=o(\sqrt{t})$ and for every $K\geq1$,
    \begin{equation*}
        \Pbe{z}{\xi}{\exists\nu\in N(t)\setminus\mathcal{N}^h_{K,+}(t) : X^\nu_t \leq -v_\mu t-y} \leq \frac{C(z\vee1)\, {\rm e}^{-\rho_0\,y}}{(r_*t)^{3/2}}\,{\rm e}^{-\lambda K^2}
    \end{equation*}
    for $t$ large enough.
    In particular, for every fixed $y\in\R$,
    \begin{equation*}
         \lim_{K\to\infty}\limsup_{t\to\infty}\Pbe{z}{\xi}{\exists\nu\in N(t)\setminus\mathcal{N}^h_{K,+}(t) : X^\nu_t \leq -m_\mu(t)-y} = 0.
    \end{equation*}
\end{lemma}
\begin{proof}
   The assertion follows immediately from Proposition~\ref{prop:g_t} by observing that $h_0^\nu \leq g_t^\nu$.
\end{proof}
Let
\begin{equation}\label{def:Nh-}
    \mathcal{N}^h_{K,-}(t) \coloneqq \{ \nu\in N(t) : h^\nu_0 \geq r_*t-K\sqrt{t} \}.
\end{equation}
Next we prove an upper bound for the probability that a particle outside $\mathcal{N}^h_{K,-}(t)$ becomes minimal.
\begin{lemma}\label{lem:h_0-}
    There exists a constant $C>0$ such that
    for every $z>0$, every $y=o(\sqrt{t})$ and every fixed $K\geq2$,
    \begin{equation*}
        \Pbe{z}{\xi}{\exists\nu\in N(t)\setminus\mathcal{N}^h_{K,-}(t) : X_t^\nu \leq -v_\mu t-y} \leq \frac{C\,(1+z\,{\rm e}^{-\lambda K^2/4})}{(r_*t)^{3/2}}{\rm e}^{-\rho_0y}
    \end{equation*}
    for all $t$ large enough.
    In particular, for every fixed $y\in\R$,
    \begin{equation*}
        \limsup_{K\to\infty}\limsup_{t\to\infty}\Pbe{z}{\xi}{\exists\nu\in N(t)\setminus\mathcal{N}^h_{K,-}(t) : X_t^\nu \leq -m_\mu(t)-y} \leq C\,{\rm e}^{-\rho_0y}.
    \end{equation*}
\end{lemma}
\begin{proof}
    We use Proposition~\ref{prop:g_t} to restrict attention to particles inside $\mathcal{N}^g_{K/2}(t)$ (see \eqref{def:Ng}).
    This yields
    \begin{equation}\label{eq:h_0-eq1}
    \begin{split}
        &\Pbe{z}{\xi}{\exists\nu\in N(t)\setminus\mathcal{N}^h_{K,-}(t) : X_t^\nu \leq -v_\mu t-y}\\
        &\leq \Pbe{z}{\xi}{\exists\nu\in \mathcal{N}^g_{K/2}(t)\setminus\mathcal{N}^h_{K,-}(t) : X_t^\nu \leq -v_\mu t-y} + \frac{C(z\vee1)}{(r_*t)^{3/2}}\,{\rm e}^{-\rho_0y}{\rm e}^{-\lambda K^2/4}
    \end{split}
    \end{equation}
    for $t$ large enough.
    The choice of $K/2$ ensures that
    \[
        g_t^\nu - h_0^\nu \geq \tfrac{K}{2} \sqrt{t} \qquad \text{for all }\nu\in\mathcal{N}^g_{K/2}(t)\setminus\mathcal{N}^h_{K,-}(t).
    \]
    It remains to estimate the first summand on the right hand side of \eqref{eq:h_0-eq1}.
    By Markov's inequality and the many-to-one lemma,
    \begin{equation}\label{eq:h_0-eq2}
    \begin{split}
        &\Pbe{z}{\xi}{\exists\nu\in \mathcal{N}^g_{K/2}(t)\setminus\mathcal{N}^h_{K,-}(t) : X_t^\nu \leq -v_\mu t-y} \\
        &\leq {\rm e}^{\mu_-t}\,\E{z}{{\rm e}^{\lambda T_t^{\geq0}} \1{h_0\in[0,r_*t-K\sqrt{t})}\1{\abs{g_t-r_*t}\leq \frac{K}{2}\sqrt{t}} \1{B_t\leq -v_\mu t-y}}.
    \end{split}
    \end{equation}
    Applying Lemma~\ref{lem:BB_laplace3}, this equals
    \begin{align}\label{eq:h_0-eq3}
        \frac{z\,{\rm e}^{-\rho_0y}}{\lambda(2\pi)^{3/2}}  \int_{r_*t-K\sqrt{t}/2}^{r_*t+K\sqrt{t}/2} \frac{{\rm e}^{-\lambda\frac{(s-r_*t+y/\rho_0)^2}{t-s}}}{(t-s)^{1/2}} \int_{0}^{r_*t-K\sqrt{t}} \frac{{\rm e}^{-\frac{z^2}{2h}}}{h^{3/2}} \frac{1-{\rm e}^{-\lambda (s-h)}}{(s-h)^{3/2}}\,{\rm d}h{\rm d}s.
    \end{align}
    Next we bound the inner integral. Since
    \[
        s-h \geq r_*t - \tfrac{K}{2}\sqrt{t} - h >0,
    \]
    we have
    \begin{equation}\label{eq:h_0-eq4}
    \begin{split}
        &\int_{0}^{r_*t-K\sqrt{t}} \frac{{\rm e}^{-\frac{z^2}{2h}}}{h^{3/2}} \frac{1-{\rm e}^{-\lambda (s-h)}}{(s-h)^{3/2}}\,{\rm d}h \leq \int_{0}^{r_*t-K\sqrt{t}} \frac{{\rm e}^{-\frac{z^2}{2h}}}{h^{3/2}(r_*t-\frac{K}{2}\sqrt{t}-h)^{3/2}} \,{\rm d}h.
    \end{split}
    \end{equation}
    Splitting the integral at $r_*t/2$, the right hand side of \eqref{eq:h_0-eq4} is at most
    \begin{equation}\label{eq:h_0-eq5}
    \begin{split}
         &\frac{1+o_t(1)}{(r_*t)^{3/2}} \int_0^{\infty} \frac{{\rm e}^{-\frac{z^2}{2h}}}{h^{3/2}}\,{\rm d}h + \frac{2^{3/2}}{(r_*t)^{3/2}} \int_{r_*t/2}^{r_*t-K\sqrt{t}} (r_*t-\tfrac{K}{2}\sqrt{t}-h)^{-3/2}\,{\rm d}h \\
        &\quad= \frac{1+o_t(1)}{(r_*t)^{3/2}} \frac{\sqrt{2\pi}}{z}.
    \end{split}
    \end{equation}
    Then \eqref{eq:h_0-eq5} implies
    \begin{equation*}
    \begin{split}
        \eqref{eq:h_0-eq3} &\leq \frac{(1+o_t(1)){\rm e}^{-\rho_0y}}{\lambda\,2\pi(r_*t)^{3/2}}  \int_{r_*t-\frac{K}{2}\sqrt{t}}^{r_*t+\frac{K}{2}\sqrt{t}} {{\rm e}^{-\lambda\frac{(s-r_*t+y/\rho_0)^2}{t-s}}}\,\frac{{\rm d}s}{(t-s)^{\frac12}} \\
        &\leq \frac{(1+o_t(1)){\rm e}^{-\rho_0y}}{\lambda\,2\pi(r_*t)^{3/2}} \bigl( (1-r_*)t-\tfrac{K}{2}\sqrt{t} \bigr)^{-1/2} \int_{-\infty}^\infty{\rm e}^{-\lambda \frac{s^2}{t}}\,{\rm d}s
    \end{split}
    \end{equation*}
    for $t$ large enough.
    The remaining integral on the right hand side equals $\sqrt{\frac{t\pi}{\lambda}}$.
    Thus,
    \begin{align*}
         \eqref{eq:h_0-eq3} \leq \frac{C\,{\rm e}^{-\rho_0y}}{(r_*t)^{3/2}}
    \end{align*}
    for all $t$ large enough.
    Combining this estimate with \eqref{eq:h_0-eq1} and \eqref{eq:h_0-eq2} finishes the proof.
\end{proof}

\subsection{Particle position at fixed times}\label{sec:a_s}
In this section we prove that at a time $s$ that is fixed as $t\to\infty$, a particle that eventually becomes minimal has to be roughly at height $\sqrt{s}$ at time $s$. 
\begin{lemma}\label{lem:a_s}
    For every fixed $y\in\R$,
    \begin{equation*}
        \lim_{\varepsilon\downarrow0}\limsup_{s\to\infty}\limsup_{t\to\infty} \Pbe{0}{\xi}{\exists \nu\in N(t): X^\nu_s \notin [\varepsilon\sqrt{s},\varepsilon^{-1}\sqrt{s}] \text{ and } X_t^\nu \leq -m_\mu(t)-y} = 0.
    \end{equation*}
\end{lemma}
\begin{proof}
    We split the proof into two parts. First we prove that 
    \begin{equation}\label{eq:a_s-goal1}
        \lim_{\varepsilon\downarrow0}\limsup_{s\to\infty}\limsup_{t\to\infty} \Pbe{0}{\xi}{\exists \nu\in N(t): X^\nu_s < \varepsilon\sqrt{s} \text{ and } X_t^\nu \leq -m_\mu(t)-y} = 0.
    \end{equation}
     Conditioning on the process at time $s$, and using a union bound together with the many-to-one lemma, gives
    \begin{equation}\label{eq:a_s_0-eq1}
    \begin{split}
        &\Pbe{0}{\xi}{\exists \nu\in N(t): X_s^\nu < \varepsilon\sqrt{s} \text{ and } X_t^\nu \leq -m_\mu(t)-y}\\
        &\quad\leq {\rm e}^{\mu_-s}\,\E{0}{{\rm e}^{\lambda T^{\geq0}_s}\1{B_s< \varepsilon\sqrt{s}} \Pbe{B_s}{\xi}{M_{t-s}\leq -m_\mu(t)-y}}.
    \end{split}
    \end{equation}
    By \eqref{def:m(t)},
    \[
        m_\mu(t) = m_\mu(t-s) + v_\mu s + o_t(1).
    \]
    Hence, on $\{B_s>0\}$, Lemma~\ref{lem:first_bound} yields
    \begin{equation}\label{eq:a_s_0-eq2}
        \1{B_s>0}\limsup_{t\to\infty}\Pbe{B_s}{\xi}{M_{t-s}\leq -m_\mu(t)-y} \leq \1{B_s>0}\,C (B_s\vee1) {\rm e}^{-\rho_0y-\mu_+s}.
    \end{equation}     
    On $\{B_s\leq0\}$, we distinguish whether the ancestral line of a particle has hit the origin during the time interval $[0,t-s]$.
    Particles whose ancestors stay below $0$ evolve in the 
    constant environment $\mu_-$, i.e.\ for $z\geq0$,
    \begin{equation*}
    \begin{split}
        &\Pbe{-z}{\xi}{\exists\nu\in N(t-s) : X^\nu_r<0\,\forall r\in[0,t-s] \text{ and } X^\nu_{t-s} \leq -m_\mu(t)-y}\\
        &\quad\leq \Pbe{-z}{\mu_-}{M_{t-s}\leq -m_\mu(t)-y}
    \end{split}
    \end{equation*}
    For the remaining particles we use the many-to-one lemma and Lemma~\ref{lem:BB_below0}:
    \begin{equation*}
    \begin{split}
        &\Pbe{-z}{\xi}{\exists\nu\in N(t-s):\exists r\in[0,t-s] \text{ s.t. } X^\nu_r\geq0 \text{ and } X^\nu_{t-s}\leq-m_\mu(t)-y}\\
        &\quad\leq {\rm e}^{\mu_-(t-s)} \E{0}{{\rm e}^{\lambda T^{\geq0}_{t-s}}\1{B_{t-s}\leq-m_\mu(t)-y-z}}.
    \end{split}
    \end{equation*}
    Together, using $z\geq0$ in the second bound,
    \begin{equation*}
    \begin{split}
        &\Pbe{B_s}{\xi}{M_{t-s}\leq -m_\mu(t)-y}\\
        &\quad\leq \Pbe{B_s}{\mu_-}{M_{t-s}\leq -m_\mu(t)-y} 
        + {\rm e}^{\mu_-{(t-s)}}\,\E{0}{{\rm e}^{\lambda T^{\geq0}_{t-s}}\1{B_{t-s}\leq -m_\mu(t)-y}}.
    \end{split}
    \end{equation*}
    Since $v_\mu > \sqrt{2\mu_-}$, the first term converges to $0$ as $t\to\infty$. 
    The second term is 
    precisely the first moment estimated in the proof of Lemma~\ref{lem:first_bound} (case $z=0$), hence
    \begin{equation}\label{eq:a_s_0-eq2.5}
        \1{B_s\leq0}\limsup_{t\to\infty}\Pbe{B_s}{\xi}{M_{t-s}\leq -m_\mu(t)-y} \leq C{\rm e}^{-\rho_0y-\mu_+s}.
    \end{equation}
    Combining \eqref{eq:a_s_0-eq2.5} with \eqref{eq:a_s_0-eq1} and \eqref{eq:a_s_0-eq2}, together with Fatou's lemma, we obtain
    \begin{equation}\label{eq:a_s_0-eq3}
    \begin{split}
        &\limsup_{t\to\infty}\Pbe{0}{\xi}{\exists \nu\in N(t): X_s^\nu < \varepsilon\sqrt{s} \text{ and } X_t^\nu \leq -m_\mu(t)-y}\\
        &\quad\leq C{\rm e}^{-\rho_0y-\lambda s}\,\E{0}{{\rm e}^{\lambda T^{\geq0}_s}\bigl((B_s\vee1)\1{0<B_s< \varepsilon\sqrt{s}} + \1{B_s\leq0}\bigr)}.
    \end{split}
    \end{equation}
    For the first term inside the expectation, we use $\1{0<B_s< \varepsilon\sqrt{s}}B_s \leq \varepsilon\sqrt{s}\1{B_s\geq0}$.
    Hence, by Lemma~\ref{lem:BB_laplace_Bt>0},
    \[
        {\rm e}^{-\lambda s}\E{0}{{\rm e}^{\lambda T^{\geq0}_s}(B_s\vee1)\1{0<B_s< \varepsilon\sqrt{s}} } \leq \frac{1+o_s(1)}{\sqrt{\pi\lambda}} \,\varepsilon.
    \]
    Moreover, Lemma~\ref{lem:BB_laplace_Bt0} gives
    \[
        {\rm e}^{-\lambda s}\,\E{0}{{\rm e}^{\lambda T^{\geq0}_s}\1{B_s\leq0}} = \frac{1+o_s(1)}{2\sqrt{\pi}\lambda^{3/2}} \frac{1}{s^{3/2}}=o_s(1).
    \]
    Substituting these two estimates into \eqref{eq:a_s_0-eq3} proves \eqref{eq:a_s-goal1}. 
    Next we prove for fixed $s>0$,
    \begin{equation}\label{eq:a_s-goal2}
        \lim_{\varepsilon\downarrow0}\limsup_{t\to\infty} \Pbe{0}{\xi}{\exists \nu\in N(t): X^\nu_s > \varepsilon^{-1}\sqrt{s} \text{ and } X_t^\nu \leq -m_\mu(t)-y} = 0.
    \end{equation}
    Note that in this case there is no need to let $s\to\infty$.
    Calculations analogous to those leading to \eqref{eq:a_s_0-eq1} and \eqref{eq:a_s_0-eq2} give
    \begin{equation}\label{eq:a_s_0-eq4}
    \begin{split}
        &\limsup_{t\to\infty}\Pbe{0}{\xi}{\exists \nu\in N(t): X_s^\nu > \varepsilon^{-1}\sqrt{s} \text{ and } X_t^\nu \leq -m_\mu(t)-y}\\
        &\quad\leq C{\rm e}^{-\rho_0y-\lambda s}\,\E{0}{{\rm e}^{\lambda T^{\geq0}_s}B_s\1{B_s> \varepsilon^{-1}\sqrt{s}}}.
    \end{split}
    \end{equation}
    Lemma~\ref{lem:BB_laplace2} bounds the last term, so that
    \begin{equation*}
        \eqref{eq:a_s_0-eq4} \leq C{\rm e}^{-\rho_0y} \int_{1/\varepsilon}^\infty x^2 {\rm e}^{-x^2/2}\,{\rm d}x.
    \end{equation*}
    Taking $\varepsilon\downarrow0$ proves \eqref{eq:a_s-goal2}.
\end{proof}

\subsection{Path localization}\label{sec:path}
The previous localization results collectively characterize the trajectory of minimal particles. We now use these results to prove Theorem~\ref{thm:localization1}.
\begin{proof}[Proof of Theorem~\ref{thm:localization1}]
    Fix $\varepsilon,s,K>0$. By definition \eqref{def:N_sK} of $\mathcal{N}_{\varepsilon,s,K}(t)$, a union bound gives
    \begin{equation}\label{eq:path-eq1}
    \begin{split}
        &\Pbe{0}{\xi}{\exists\nu\in N(t)\setminus\mathcal{N}_{\varepsilon,s,K}(t) : X^\nu_t\leq -m_\mu(t)-y}\\
        &\leq \Pbe{0}{\xi}{\exists \nu\in N(t): X_s^\nu < \varepsilon\sqrt{s} \text{ and } X_t^\nu \leq -m_\mu(t)-y}\\
        &\quad+ \Pbe{0}{\xi}{\exists \nu\in N(t): X_s^\nu > \tfrac{1}{\varepsilon}\sqrt{s} \text{ and } X_t^\nu \leq -m_\mu(t)-y}\\
        &\quad+  \Pbe{0}{\xi}{\exists\nu\in N(t) : g_t^\nu > r_*t+K\sqrt{t} \text{ and } X_t^\nu \leq -m_\mu(t)-y}\\
        &\quad+ \Ee{0}{\xi}{\sum_{\substack{\nu\in N(s) \\ \varepsilon\sqrt{s}\leq X^\nu_s\leq \varepsilon^{-1}\sqrt{s}}} \mathbb{P}_{X^\nu_s}^{\xi}\Bigl({\begin{array}{@{}l@{}}
            \exists\nu\in N(t-s) : h_0^\nu \notin [r_*t - s \pm K\sqrt{t}], \\
            X^\nu_{t-s} + m_\mu(t-s) \leq -v_\mu s - y + o_t(1)
            \end{array}}\Bigr) },
    \end{split}
    \end{equation}
    where for the last summand we used the Markov property at time $s$ together with a second union bound. 
    Lemma~\ref{lem:a_s} deals with the first and second summands while Proposition~\ref{prop:g_t} deals with the third. By Lemmas~\ref{lem:h_0+} and \ref{lem:h_0-}, the fourth summand is asymptotically bounded by
    \begin{equation*}
        C \,\Ee{0}{\xi}{\sum_{\nu\in N(s)}\1{X^\nu_s>0}} {\rm e}^{-\rho_0(v_\mu s+y)} = C \,\Ee{0}{\xi}{\sum_{\nu\in N(s)}\1{X^\nu_s>0}} {\rm e}^{-\mu_+s-\rho_0y}
    \end{equation*}
    as first $t\to\infty$ and then $K\to\infty$. The many-to-one lemma together with Lemma~\ref{lem:BB_laplace_Bt>0} gives
    \begin{equation*}
        \Ee{0}{\xi}{\sum_{\nu\in N(s)}\1{X^\nu_s>0}} = {\rm e}^{\mu_-s}\,\E{0}{{\rm e}^{\lambda T^{\geq0}_s}\1{B_s>0}} = \frac{{\rm e}^{\mu_+s}}{\sqrt{\pi\lambda s}} (1+o_s(1)).
    \end{equation*}
    Hence the fourth summand in \eqref{eq:path-eq1} also converges to $0$.
\end{proof}

The final two lemmata of this section are auxiliary results that will be useful for proving Theorem~\ref{thm:main}.
For $0<r<s<t$ define 
\begin{equation}\label{def:N_rs}
\begin{split}
\mathcal{N}_{r}^s(t) \coloneqq \Big\{ \nu\in N(t) : X^\nu_l \geq 0 \text{ for all } l\in [r, s] \text{ and } s^{1/4} < X_s^\nu < s^{3/4} \Big\}.
\end{split}
\end{equation}
\begin{lemma}\label{lem:localization2}
    For $y\in\R$ fixed,
    \begin{equation*}
        \lim_{r\to\infty}\limsup_{s\to\infty}\limsup_{t\to\infty} \Pbe{0}{\xi}{\exists\nu\in N(t)\setminus\mathcal{N}_r^s(t) : X^\nu_t\leq -m_\mu(t)-y} = 0.
    \end{equation*}
\end{lemma}
\begin{proof}
    Theorem~\ref{thm:localization1} lets us restrict to particles that stay above $0$ between times $r$ and $s$, whereas an additional application of Lemma~\ref{lem:a_s} gives the restriction to particle positions at time $s$.
\end{proof}
The next lemma shows that $\mathcal{D}$ from \eqref{def:D} can be approximated using only the particles in $\mathcal{N}_r^s(s)$.
\begin{lemma}\label{lem:W_to_D}
    For $0<r<s$ let
    \begin{equation*}
        W^{(r)}_s \coloneqq {\rm e}^{-\mu_+s}\sum_{\nu\in\mathcal{N}_r^s(s)} X^\nu_s.
    \end{equation*}
    Then
    \begin{equation*}
        \lim_{r\to\infty}\limsup_{s\to\infty}\Ee{0}{\xi}{\abs{W^{(r)}_s-\mathcal{D}}} = 0.
    \end{equation*}
    In particular, $W^{(r)}_s\to\mathcal{D}$ in probability and in $L^1$ as first $s\to\infty$ and then $r\to\infty$.
\end{lemma}
\begin{proof}
    Recall $D^{(r)}_s$ from \eqref{def:D_t^r}. We split
    \begin{equation*}
        \abs{W^{(r)}_s-\mathcal{D}} \leq \abs{W^{(r)}_s-D^{(r)}_s} + \abs{D^{(r)}_s-\mathcal{D}}.
    \end{equation*}
    By Lemma~\ref{lem:K^r_limit_welldefined}, the expectation of the second term converges to $0$ in the iterated limit as first $s\to\infty$ and then $r\to\infty$. It therefore suffices to show that the expectation of the first term converges to $0$ as $s\to\infty$, uniformly in $r$.
    The particles counted in $W^{(r)}_s$ are exactly those counted in $D^{(r)}_s$ with $s^{1/4}<X^\nu_s<s^{3/4}$. Hence, dropping the constraint on $[r,s]$ and using the many-to-one lemma,
    \begin{equation*}
    \begin{split}
        0\leq \Ee{0}{\xi}{D^{(r)}_s-W^{(r)}_s} 
        &\leq {\rm e}^{-\mu_+s}\,\Ee{0}{\xi}{\sum_{\nu\in N(s)} X^\nu_s\bigl(\1{0\leq X^\nu_s\leq s^{1/4}}+\1{X^\nu_s\geq s^{3/4}}\bigr)} \\
        &\leq s^{1/4}\,{\rm e}^{-\lambda s}\,\E{0}{{\rm e}^{\lambda T^{\geq0}_s}\1{B_s\geq0}} + {\rm e}^{-\lambda s}\,\E{0}{{\rm e}^{\lambda T^{\geq0}_s}B_s\1{B_s\geq s^{3/4}}}.
    \end{split}
    \end{equation*}
    By Lemma~\ref{lem:BB_laplace_Bt>0}, the first term equals $s^{1/4}(1+o_s(1))/\sqrt{\pi\lambda s}$, and by Lemma~\ref{lem:BB_laplace2}, the second term is at most $(\pi\lambda)^{-1/2}\int_{s^{1/4}}^\infty x^2{\rm e}^{-x^2/2}\,{\rm d}x$. Both converge to $0$ as $s\to\infty$, independently of $r$.
\end{proof}

\section{Change of measure}\label{sec:change_of_measure}
    We make use of the so-called spine decomposition.
    Construct the spine as follows: at time $t=0$ the initial particle is assigned a mark. Whenever a marked particle branches into offspring, the mark is passed to one of its children, selected uniformly at random. Among all particles $N(t)$ alive at time $t$, let $\mP=\mP(t)$ denote the unique marked particle. Furthermore, for any $\nu\in N(t)$, let $A_t(\nu)$ be the number of branching events in its ancestral lineage up to time $t$. Moreover, given $A_t(\nu)$, let $\mathcal{O}^\nu_i$, ${1\leq i\leq A_t(\nu)}$, denote the number of offspring at the $i$-th branching event along $\nu$'s ancestry. 
    Under $\mathbb{P}_x^\xi$, the $(\mathcal{O}^{\mP}_i)_{i}$ are i.i.d. with law $(p_k)_{k\in\N}$ and independent of $( X^{\mP}_s)_{s\leq t}$ and $A_t(\mP)$. Set
    \begin{equation}\label{def:Lambda}
        \Lambda_t(\nu) \coloneqq \prod_{i=1}^{A_t(\nu)}\mathcal{O}^\nu_i
    \end{equation}
    with the convention that the empty product equals $1$.
    Let $(\mathcal{F}_t)_{t\geq0}$ denote the natural filtration of BBM$\xi$. Then, for any particle $\nu\in N(t)$,
    \begin{equation}\label{eq:mPart}
        \Pbe{x}{\xi}{\nu=\mP\,\vert\, \mathcal{F}_t} = \Lambda_t(\nu)^{-1} > 0 \quad\text{a.s.},
    \end{equation} 
    since at the $i$-th branching event along the ancestral lineage of $\nu$ the mark is passed to the correct child with probability $1/\mathcal{O}^\nu_i$, independently of all other branching events.
    Next, define
    \begin{equation}\label{def:zeta1}
        \zeta_t^{(1)} \coloneqq \Lambda_t(\mP)\,{\rm e}^{-\int_0^t\xi(X^{\mP}_r)\,\mathrm{d}r}
    \end{equation}
    and note that
    \begin{equation*}
        \Ee{x}{\xi}{\zeta^{(1)}_t} = 1 \quad\text{and}\quad Z_t \coloneqq \Ee{x}{\xi}{\zeta^{(1)}_t\,\big\vert\, \mathcal{F}_t} = \sum_{\nu\in N(t)} {\rm e}^{-\int_0^t\xi(X^{\nu}_r)\,\mathrm{d}r}.
    \end{equation*}
    The first equality follows by conditioning on the trajectory of $\mP$ together with
    \begin{equation}\label{eq:At_law}
        A_t(\mP)\,\vert\,(X^{\mP}_r)_{r\leq t} \sim {\rm Poi}\bigl(\int_0^{t} \xi(X^{\mP}_r)\,{\rm d}r\bigr)
    \end{equation}
    as well as the independence of $(\mathcal{O}^\nu_i)_{1\leq i\leq A_t(\nu)}$ and $\Ee{x}{\xi}{\mathcal{O}^\nu_1}=2$ by \eqref{eq:mom_offspr}.
    The second equality follows by summing over all possibilities for $\mP$ while making use of \eqref{eq:mPart}. Let $\widehat{\mathcal{F}}_t$ denote the sigma-algebra $\mathcal{F}_t$ enriched with the information about the marked particle. 
    By the Markov property and the mean-one property it is immediate that $(\zeta^{(1)}_t)_{t\geq0}$ defines a martingale with respect to the filtration $(\widehat{\mathcal{F}}_t)_{t\geq0}$. Define a new measure $\Qo_x$ by
    \begin{equation}\label{def:Q}
        \frac{\mathrm{d}\Qo_x}{\mathrm{d}\mathbb{P}_x^\xi}\Bigg\vert_{\widehat{\mathcal{F}}_t} = \zeta^{(1)}_t
    \end{equation}
    and denote expectations with respect to $\Qo_x$ by $\EQo_x$.
    This change of measure has the following notable consequences:
    \begin{itemize}
        \item For $\nu\in N(t)$ we have
        \begin{equation}\label{eq:QmPart}
            \Qo_x\bigl(\nu=\mP\,\vert\,\mathcal{F}_t\bigr) = \frac1{Z_t} {\rm e}^{-\int_0^t\xi(X^{\nu}_r)\,\mathrm{d}r}.
        \end{equation}
        \item The trajectory of the spine $\mP$ is a standard Brownian motion started at $x$ under $\Qo_x$.
        \item At each branching event the $\mathcal{O}^{\mP}_i-1$ non-spine offspring start independent BBM$\xi$ (under $\mathbb{P}_x^\xi$ as well as $\Qo_x$).
        \item Along the trajectory of $\mP$, branching occurs at an accelerated rate. More precisely, at position $y$, the marked particle $\mP$ branches with rate $2\xi(y)$ and the number of offspring is given by the size-biased distribution from \eqref{def:size_biased}:
        \begin{equation}\label{eq:Qoffspring}
            \Qo_x\bigl(\mathcal{O}^{\mP}_i = j\bigr) = \widetilde{p}_j = \frac{jp_j}{2}, \quad j\in\N.
        \end{equation}
    \end{itemize}
    A more general construction and change of measure is given in \cite{harris_robert_multiple_spines}. The proof that under the new measure $\Qo$ the marked particle behaves as claimed is identical to the proof of \cite[Theorem~5]{ChauvinRouault88}.
    
\section{The extremal process}\label{sec:extr_process}
    In this section, we fully characterize the limit of $\mathcal{E}_t$ defined in \eqref{def:E_t} and prove Theorem~\ref{thm:main}.
    As a consequence, we also obtain the limiting distribution of $M_t+m_\mu(t)$.
    In order to prove convergence of the extremal process, define for a point process $\mathcal{P}$ and a function $\varphi$,
    \[
        \langle \mathcal{P}, \varphi \rangle = \int \varphi(x) \mathcal{P}({\rm d}x).
    \]
    We make use of the following lemma:
    \begin{lemma}[Lemma~4.4 in \cite{lDevExtremal}]\label{lem:PP_Conv}
        Let $(\mathcal{P}_t, \mathcal{P}_\infty)$ be point processes on $\R$ such that $\mathcal{P}_\infty((-\infty,0))<\infty$ a.s. The following four statements are equivalent: as $t\to\infty$,
        \begin{enumerate}[label=(\roman*)]
            \item $(\mathcal{P}_t, \min \mathcal{P}_t) \Rightarrow (\mathcal{P}_\infty, \min \mathcal{P}_\infty)$;
            \item $\mathcal{P}_t \Rightarrow \mathcal{P}_\infty$ and $\min\mathcal{P}_t \Rightarrow \min\mathcal{P}_\infty$;
            \item $\mathbb{E}\bigl[{\rm e}^{-\langle \mathcal{P}_t, \varphi \rangle}\bigr] \to \mathbb{E}\bigl[{\rm e}^{-\langle \mathcal{P}_\infty, \varphi \rangle}\bigr]$ for all continuous functions $\varphi$ with support bounded from the right.
            \item $\mathbb{E}\bigl[{\rm e}^{-\langle \mathcal{P}_t, \varphi \rangle}\bigr] \to \mathbb{E}\bigl[{\rm e}^{-\langle \mathcal{P}_\infty, \varphi \rangle}\bigr]$ for all $\mathcal{C}^\infty$ non-increasing functions $\varphi$ with support bounded from the right and such that for some $a\in\R$, $\varphi(x)$ is constant for $x<a$.
        \end{enumerate}
    \end{lemma}
    This lemma states that in order to prove convergence of $\mathcal{E}_t$, it is sufficient to calculate its Laplace functional for certain kinds of test functions. We prove the following theorem, which, together with Lemma~\ref{lem:PP_Conv}, implies Theorem~\ref{thm:main}.
    \begin{theorem}\label{the:extremal_process}
        Let $\varphi$ be a continuous, non-increasing function with support bounded from the right. Then
        \begin{equation*}
        \begin{split}
            &\lim_{t\to\infty}\Ee{0}{\xi}{{\rm e}^{-\langle\mathcal{E}_t,\varphi\rangle}}\\
            &= \Ee{0}{\xi}{\exp\Bigl\{ -\frac{\mathcal{D}}{\sqrt{\pi\lambda\,r_*^3}} \!\int_{\R}{\rm e}^{\rho_0x} \E{0}{\bigl(1\!-\!{\rm e}^{-\langle\mathcal{B}^{\rho_0},\varphi(x+\cdot)\rangle}\bigr)\1{\mathcal{B}^{\rho_0}((-\infty,0))=0}}{\rm d}x  \Bigr\}},
        \end{split}
        \end{equation*}
        where $\rho_0$ and $\lambda$ are as in \eqref{def:lambda_rho0}, $\mathcal{D}$ denotes the martingale limit in Lemma~\ref{lem:K^r_limit_welldefined} and $\mathcal{B}^{\rho_0}$ is defined in \eqref{def:B_rho}.
    \end{theorem}
        We prove Theorem~\ref{the:extremal_process} in three steps, which go through the trajectory in Figure~\ref{fig:heuristic} backward in time. By Theorem~\ref{thm:localization1}, minimal particles perform an excursion above zero until roughly time $r_*t$, after which they descend to their eventual extremal position.

    We first describe the extremal process from the time when extremal particles leave the positive half-line, i.e.\ for a process started at the origin with remaining time approximately $(1-r_*)t$; this is the descent after time $r_*t$ in Figure~\ref{fig:heuristic}. Since
    \[
        v_\mu t=\rho_0\,(1-r_*)t
    \]
    (recall \eqref{def:lambda_rho0}), this can be done by considering the point process with drift $\rho_0$. This speed is precisely the one for which particles that reach the level $-\rho_0 t$ spend only time of order one on the positive half-line. Consequently, the clusters around minimal particles are those of a branching Brownian motion in the constant environment $\mu_-$. This is established in Proposition~\ref{prop:Erho_limit}.

    Afterwards, we describe the limit of $\mathcal{E}_t$ when the process is started above the origin at suitable heights. We then condition on the stopping line corresponding to the first passage through the origin and use Lemmas~\ref{lem:h_0+} and~\ref{lem:h_0-} to restrict attention to passage times close to $r_*t$. Proposition~\ref{prop:Erho_limit} then allows us to describe the point process after this passage time. The resulting statement is given in Proposition~\ref{prop:extr_0}.

    Finally, Lemma~\ref{lem:localization2} ensures that, at some fixed time $s$, the minimal particles are at the appropriate height. We then apply the preceding step to describe the extremal process from time $s$ onward. In this step we also show the emergence of the martingale limit $\mathcal{D}$, completing the proof of Theorem~\ref{the:extremal_process}.
    
\subsection{Extremal process with drift}
    The goal of this section is to characterize the point process of particle positions when shifted by a drift large enough that minimal particles spends little time above zero.
    
    We let $\rho>0$ denote the drift parameter and define
    \begin{equation}\label{def:E_rho}
        \mathcal{E}^\rho_t \coloneqq \sum_{\nu\in N(t)} \delta_{X^\nu_t + \rho t} 
    \end{equation}
    the point process shifted by $\rho t$. We also describe $\mathcal{E}^\rho_t$ from the view of the spine particle $\mP$. 
    To that end, let $(\hat{\sigma}_k)_{k\in\N}$ denote the sequence of branching times along the trajectory of $\mP$, when running time backward from $t$ (i.e. $t-\hat\sigma_1$ is the last branching event before $t$ and, given the trajectory of $\mP$, the sequence $(\hat{\sigma}_k)_{k\in\N}$ is a Poisson point process with intensity $\xi(X^{\mP}_{t-s})\,{\rm d}s$ under $\mathbb{P}^\xi_x$ and with intensity $2\xi(X^{\mP}_{t-s})\,{\rm d}s$ under $\Qo_x$). 
    Furthermore, recall $\mathcal{O}^{\mP}_i$ from Section~\ref{sec:change_of_measure} and let $\widehat{\mathcal{O}}_k \coloneqq \mathcal{O}^{\mP}_{A_t(\mP)+1-k}$ denote the number of offspring at the branching event at time $t-\hat\sigma_k$, i.e.\ the $k$-th branching event along $\mP$ counted backward from time $t$. Given $(\hat\sigma_k,\widehat{\mathcal{O}}_k)_{k\in\N}$, let $(\widehat{N}^{(k,i)})_{k\in\N,\,1\leq i\leq\widehat{\mathcal{O}}_k-1}$ denote a collection of independent realizations of branching Brownian motion starting at $0$ and evolving in the shifted environment $\xi(\cdot + X^{\mP}_{t-\hat{\sigma}_k})$. By Section~\ref{sec:change_of_measure}, the $\widehat{\mathcal{O}}_k$ are i.i.d.\ with law $(p_j)_{j\in\N}$ under $\mathbb{P}^\xi_x$ and with law $(\widetilde p_j)_{j\in\N}$ from \eqref{def:size_biased} under $\Qo_x$, and in both cases they are independent of the trajectory of $\mP$ and of $(\hat\sigma_k)_{k\in\N}$.
    Define
    \begin{equation}\label{def:Ehat_rho}
        \widehat{\mathcal{E}}^\rho_t \coloneqq \delta_{X^{\mP}_t + \rho t} + \sum_{\substack{k\in\N,\,i<\widehat{\mathcal{O}}_k \\ \hat{\sigma}_k \leq t}} \sum_{\nu\in \widehat{N}^{(k,i)}(\hat{\sigma}_k)} \delta_{X^{\mP}_{t-\hat{\sigma}_k} + X^\nu_{\hat{\sigma}_k} + \rho t}.
    \end{equation}
    The structure of $\widehat{\mathcal{E}}^\rho_t$ is the same as that of $\mathcal{B}^\rho$ in Figure~\ref{fig:decoration}: the spine $\mP$ plays the role of the red line, run backward from time $t$, and at each time $t-\hat\sigma_k$ the subtrees $\widehat{N}^{(k,i)}$ branch off it.
    
    Note that, under $\mathbb{P}^\xi_x$ as well as $\Qo_x$, the backward construction $\widehat{\mathcal{E}}^\rho_t$ has the same law as $\mathcal{E}^\rho_t$.
    In this section we prove the following proposition, which makes the correspondence between $\widehat{\mathcal{E}}^\rho_t$ and $\mathcal{B}^{\rho_0}_t$ precise for suitable choices of $\rho$.
    \begin{proposition}\label{prop:Erho_limit}
        Let $\varphi$ be a continuous, non-increasing function with support bounded from the right. Let $\rho=\rho(t)$ be such that $\rho t = \rho_0t + O(\sqrt{t})$.
        Set $\gamma_\rho(t) \coloneqq \sqrt{2\pi t} \,{\rm e}^{-(\mu_-t-\frac{\rho^2t}{2})}$.
        Then,
        \begin{equation*}
            \lim_{t\to\infty}\gamma_\rho(t)\,\Ee{0}{\xi}{1-{\rm e}^{-\langle \mathcal{E}^\rho_t, \varphi\rangle}} = C_\bullet\int_{\R} {\rm e}^{\rho_0x}\, \E{0}{\bigl(1-{\rm e}^{-\langle\mathcal{B}^{\rho_0},\varphi(x+\cdot)\rangle}\bigr)\1{\mathcal{B}^{\rho_0}((-\infty,0))=0}}{\rm d}x,
        \end{equation*}
        where
        \[
            C_{\bullet} = \E{0}{{\rm e}^{\lambda\int_0^\infty\1{B_r\geq\rho_0r}\,{\rm d}r}}.
        \]
    \end{proposition}
    The proof of Proposition~\ref{prop:Erho_limit} is given at the end of this section.
    \begin{remark}
        The constant $C_\bullet$ accounts for the fact that a particle started from the origin does not necessarily descend right away: before its final descent it may spend additional time in $[0,\infty)$, where it branches with the higher rate $\mu_+$, and each particle created there is a further candidate for the minimum. $C_\bullet$ is the resulting factor in the expected number of particles near $-\rho_0t+O(\sqrt{t})$. Since this additional time is of order one, $C_\bullet$ is finite; in fact, 
        \begin{equation}\label{eq:C_bullet}
            C_\bullet=2.
        \end{equation}
        To see this, let $X_r\coloneqq B_r-\rho_0 r$ and $g\coloneqq\sup\{r\geq0 : X_r=0\}$, which has density $\rho_0(2\pi t)^{-1/2}{\rm e}^{-\lambda t}$ (see \cite[Ch.~IV 31]{handbookBM}). Since $X<0$ after $g$ and, conditionally on $g=t$, $(X_r)_{r\leq t}$ is a Brownian bridge whose occupation time of $[0,\infty)$ is uniformly distributed on $[0,t]$ (see \cite{Pitman99}),
        \begin{equation*}
            C_\bullet = \int_0^\infty \frac{\rho_0\,{\rm e}^{-\lambda t}}{\sqrt{2\pi t}}\,\frac{{\rm e}^{\lambda t}-1}{\lambda t}\,{\rm d}t = \frac{\rho_0}{\lambda\sqrt{2\pi}}\int_0^\infty \frac{1-{\rm e}^{-\lambda t}}{t^{3/2}}\,{\rm d}t = 2.
        \end{equation*}
    \end{remark}
    Let
    \begin{equation}\label{def:That}
        \widehat{T}^{\geq0}_t \coloneqq \int_0^t\1{X^{\mP}_r\geq0}{\rm d}r
    \end{equation}
    denote the time the spine spends in $[0,\infty)$ up to time $t$, the analogue of $T^{\geq0}_t$ for the trajectory of $\mP$.
    The proof of Proposition~\ref{prop:Erho_limit} proceeds in three steps.
    In Lemma~\ref{lem:Ehat_limit1} we prove the convergence of ${\widehat{\mathcal{E}}}^\rho_t$ to $\mathcal{B}^{\rho_0}$ under $\Qo_0$ (defined in \eqref{def:Q}), weighted with ${\rm e}^{\lambda\widehat{T}^{\geq0}_t}$ from \eqref{def:That} and conditioned on $\{X^{\mP}_t+\rho\, t = x\}$. This weight arises when expressing $\mathbb{P}^\xi_0$-expectations as $\Qo_0$-expectations, since $\int_0^t\xi(X^{\mP}_r)\,{\rm d}r=\mu_-t+\lambda\widehat{T}^{\geq0}_t$.
    In Lemma~\ref{lem:Ehat_limit2} we then show how to obtain the convergence of ${\widehat{\mathcal{E}}}^\rho_t$ under $\mathbb{P}_{0}^{\xi}$ on the event that there is at least one particle at the level $-\rho t$ by changing the underlying measure to $\Qo_0$ and averaging over the particle position of $\mP$ at time $t$. 
    Proposition~\ref{prop:Erho_limit} is then an immediate consequence.
    \begin{lemma}\label{lem:Ehat_limit1}
        With the notation of Proposition~\ref{prop:Erho_limit},
        \begin{align*}
            \lim_{t\to\infty}\EQo_0\bigl[{\rm e}^{\lambda\widehat{T}^{\geq0}_t}{\rm e}^{-\langle{\widehat{\mathcal{E}}}^\rho_t, \varphi \rangle} \1{\widehat{\mathcal{E}}^\rho_t( (-\infty,x) )=0} &\mid X^{\mP}_t+\rho\, t = x \bigr]\\
            &= C_{\bullet}\,\mathbb{E}_0\bigl[{\rm e}^{-\langle \mathcal{B}^{\rho_0}, \varphi(x+\cdot)\rangle}\1{\mathcal{B}^{\rho_0}( (-\infty,0) )=0}\bigr]
        \end{align*}
        for any fixed $x\in\R$, with $\mathcal{B}^{\rho_0}$ as defined in \eqref{def:B_rho}.
    \end{lemma}
    \begin{proof}
        For simplicity, we only consider the case $x=0$. The proof for general $x\in\R$ is analogous.
        We proceed in several steps. 
        In Step~1, we prove that $\mP$ spends at most $O(1)$ time in the positive half-line (see \eqref{eq:Ehat_l1-main0}). This allows us to truncate $\widehat{T}^{\geq0}_t$ from then on. 
        In Step~2 we couple the trajectory of $\mP$ with a standard Brownian motion, which describes backward motion of $\mP$ under the conditioning $\{X^{\mP}_t=-\rho\,t\}$ (see \eqref{eq:mP_BB} and \eqref{eq:BB-coupling}).
        In Step~3 we show that only finitely many branching events along the spine $\mP$ contribute to particles within distance $O(1)$ of $-\rho\,t$ (see \eqref{eq:Ehat_l1-main1}).
        In Step~4 we argue that by Step~1, $\widehat{T}^{\geq0}_t$ only depends on the very beginning of the trajectory of $\mP$, whereas, by Step~3 and choice of $\varphi$, $\langle{\widehat{\mathcal{E}}}^\rho_t, \varphi \rangle$ only at the very end. This implies that $\widehat{T}^{\geq0}_t$ and $\langle{\widehat{\mathcal{E}}}^\rho_t, \varphi \rangle$ are asymptotically independent (see \eqref{eq:Ehat_l1-main2}).
        In Steps~5 and 6 we prove convergence of the resulting two expectations (see \eqref{eq:Ehat_l1-main3} and \eqref{eq:Ehat_l1-main4}).

        \bigskip

        \noindent\textbf{Step 1:} We start by arguing that we may assume $\widehat{T}^{\geq0}_t$ to be bounded.
        More precisely, we show
        \begin{equation}\label{eq:Ehat_l1-main0}
            \lim_{K\to\infty}\limsup_{t\to\infty}\EQo_0\bigl[{\rm e}^{\lambda\widehat{T}^{\geq0}_t} \1{g_t^{\mP}\geq K} \mid X^{\mP}_t=-\rho\, t \bigr] = 0.
        \end{equation}
        Since under $\Qo_0$ the trajectory of $\mP$ is a standard Brownian motion, Lemma~\ref{lem:BB_laplace1} gives
        \begin{equation}\label{eq:Ehat_l1-eq0}
        \begin{split}
            \EQo_0\bigl[{\rm e}^{\lambda\widehat{T}^{\geq0}_t} \1{g_t^{\mP}\geq K} \mid X^{\mP}_t=-\rho\, t \bigr] &= \frac{\rho t^{3/2}}{\lambda\sqrt{2\pi}} \int_K^t \frac{{\rm e}^{\lambda s}-1}{(s(t-s))^{\frac32}} {\rm e}^{-\frac{\rho^2st}{2(t-s)}}\,{\rm d}s \\
            &= \frac{\rho}{\lambda\sqrt{2\pi}} \int_K^t \frac{1-{\rm e}^{-\lambda s}}{(s(1-s/t))^{\frac32}}{\rm e}^{\lambda s- \frac{\rho^2st}{2(t-s)}}\,{\rm d}s.
        \end{split}
        \end{equation}
        We rewrite the exponential term on the right hand side as follows:
        \begin{equation}\label{eq:Ehat_l1-uniform}
        \begin{split}
            \lambda s- \frac{\rho^2st}{2(t-s)} &= \frac{(-1)}{2(t-s)}\bigl( 2\lambda s^2+2\rho_0(\rho-\rho_0)st+(\rho-\rho_0)^2st \bigr) \\
            &= \frac{(-1)}{2(t-s)}\bigl( \rho_0s+(\rho-\rho_0)t \bigr)^2 + \frac{t}{2}(\rho-\rho_0)^2.
        \end{split}
        \end{equation}
        By assumption $\frac{t}{2}(\rho-\rho_0)^2 = O(1)$, hence plugging \eqref{eq:Ehat_l1-uniform} into \eqref{eq:Ehat_l1-eq0}, together with an application of dominated convergence, we obtain \eqref{eq:Ehat_l1-main0}.
        
        \bigskip

        \noindent \textbf{Step 2:}
        We proceed by rewriting $\widehat{\mathcal{E}}^\rho_t$. Under the conditioning $\{X^{\mP}_t = -\rho t\}$, the trajectory of $\mP$ can be written as a standard Brownian bridge with drift:
        \begin{equation}\label{eq:mP_BB}
            X^{\mP}_s = \beta_t(s) - \rho\,s,
        \end{equation}
        where
        \[
            \beta_t(s) \coloneqq X^{\mP}_s - \tfrac{s}{t}X^{\mP}_t, \quad s\in[0,t],
        \]
        is independent of $X^{\mP}_t$. Thus, under $\Qo_0(\cdot \mid X^{\mP}_t = -\rho t )$,
        \begin{equation}\label{eq:Ehat_l1-eq1}
            \langle\widehat{\mathcal{E}}^\rho_t,\varphi\rangle = \varphi(0) + \sum_{\substack{k\in\N,\,i<\widehat{\mathcal{O}}_k \\ \hat{\sigma}_k \leq t}} \sum_{\nu\in \widehat{N}^{(k,i)}(\hat{\sigma}_k)} \varphi\bigl(\beta_t(t-\hat\sigma_k) + X^\nu_{\hat{\sigma}_k} + \rho\,\hat{\sigma}_k\bigr),
        \end{equation}
        where $(\hat{\sigma}_k)_{k\in\N}$ is a Poisson point process with intensity $2\xi\bigl(\beta_t(t-s) - \rho(t-s)\bigr)\,{\rm d}s$ (the factor $2$ being a consequence of the measure $\Qo$; cf. \eqref{def:Q}), the $(\widehat{\mathcal{O}}_k)_{k\in\N}$ are i.i.d. with law $(\widetilde{p}_j)_{j\in\N}$ from \eqref{eq:Qoffspring}, independent of $(\hat{\sigma}_k)_{k\in\N}$ and $\beta_t$, and $(\widehat{N}^{(k,i)})_{k\in\N, i<\widehat{\mathcal{O}}_k}$ denotes a collection of independent realizations of branching Brownian motion starting at $0$ and evolving in the shifted environment 
        \[
            \xi^{(k)}\coloneqq\xi\bigl(\cdot+\beta_t(t-\hat\sigma_k)-\rho(t-\hat\sigma_k)\bigr).
        \]
        Due to the independence of $(\beta_t(s))_{s\in[0,t]}$ and $X^{\mP}_t$, we may drop the conditioning in what comes below. Moreover, by reversibility, we may couple $\beta_t$ with a standard Brownian motion $B$, such that
        \begin{equation}\label{eq:BB-coupling}
            \beta_{t}(t-s) = B_s - \tfrac{s}{t}B_t, \quad s\in[0,t].
        \end{equation}
        We continue to work with this coupling. 

        \bigskip

        \noindent\textbf{Step 3:}
        For $k\in\N$ let
        \[
            M^{(k)} \coloneqq \min\bigl\{ X^\nu_{\hat{\sigma}_k} : \nu \in \widehat{N}^{(k,i)}(\hat{\sigma}_k),\ 1\leq i<\widehat{\mathcal{O}}_k \bigr\}
        \]
        denote the minimal position among all subtrees branching off the spine at time $t-\hat\sigma_k$, with $\min\emptyset=+\infty$. Next we prove:
        \begin{equation}\label{eq:Ehat_l1-main1}
            \forall a\in\R : \lim_{s\to\infty}\limsup_{t\to\infty}\Qo_0\bigl( \exists\hat\sigma_k\in [s,t] :  X^{\mP}_{t-\hat\sigma_k} + M^{(k)} + \rho t \leq a \mid X^{\mP}_t = -\rho t \bigr) =0.
        \end{equation}
        Fix some $L>0$. First we note that by the reflection principle for Brownian bridges (cf. Lemma~2.2 in \cite{bramson1983convergence}),
        \begin{equation}\label{eq:mP-bounded}
            \Qo_0\bigl( \exists s\in[0,t] : X^{\mP}_s \geq L \mid X^{\mP}_t=-\rho t \bigr) = {\rm e}^{-2L(L+\rho t)/t} \leq {\rm e}^{-2\rho L}.
        \end{equation}
        Hence, by taking $L$ large, we may assume $X^{\mP}$ to remain uniformly bounded.
        Let $(\widehat{N}^{(k,i)}_L)_{k\in\N,\,i<\widehat{\mathcal{O}}_k}$ denote a collection of independent realizations of branching Brownian motion starting at $0$ and evolving in the shifted environment $\xi(\cdot+L).$
        On the complementary event of \eqref{eq:mP-bounded} we have $\xi^{(k)}(\cdot) \leq \xi(\cdot+L)$; hence there exists a natural coupling such that $\widehat{N}^{(k,i)}(\hat\sigma_k) \subset \widehat{N}^{(k,i)}_L(\hat\sigma_k)$ for all $i<\widehat{\mathcal{O}}_k$, and thus
        \begin{equation}\label{eq:L-coupling}
            M^{(k)} \geq M^{(k)}_L \coloneqq \min\bigl\{X^{\nu}_{\hat\sigma_k} : \nu\in\widehat{N}^{(k,i)}_L(\hat\sigma_k),\ 1\leq i<\widehat{\mathcal{O}}_k\bigr\}.
        \end{equation}
        With \eqref{eq:mP_BB} and the coupling in \eqref{eq:L-coupling}, in order to prove \eqref{eq:Ehat_l1-main1} it is sufficient to prove
        \begin{equation}\label{eq:Ehat_l1-main1.1}
            \forall a\in\R : \lim_{s\to\infty}\limsup_{t\to\infty}\Qo_0\bigl( \exists\hat\sigma_k\in [s,t] :  \beta_t({t-\hat\sigma_k}) + M^{(k)}_L \leq a - \rho\,\hat{\sigma}_k \bigr) =0.
        \end{equation}
        Markov's inequality gives
        \begin{equation}\label{eq:Ehat_l1-eq2}
        \begin{split}
            &\Qo_0\bigl( \exists\hat\sigma_k\in [s,t] :  \beta_t({t-\hat\sigma_k}) + M^{(k)}_L \leq a - \rho\,\hat{\sigma}_k \bigr) \\
            &\quad\leq \EQo_0\Bigl[ \sum_{\substack{k\in\N \\ \hat\sigma_k\in[s,t]}} \1{\beta_t(t-\hat\sigma_k) + M^{(k)}_L \leq a - \rho\,\hat\sigma_k} \Bigr].
        \end{split}
        \end{equation}
        With the law of the iterated logarithm and the coupling in \eqref{eq:BB-coupling}, we may infer that for any $\varepsilon>0$ almost surely there exists a random $s_0\geq0$ (almost surely finite and independent of $t$) such that
        \[
            \beta_t(t-s) \geq -\varepsilon s\qquad \text{for all } s\in[s_0,t]
        \]
        and $t$ large enough. Plugging this into the right hand side of \eqref{eq:Ehat_l1-eq2}, and conditioning on $(\hat\sigma_k)_k$, we obtain
        \begin{equation}\label{eq:Ehat_l1-eq2.1}
        \begin{split}
            &\Qo_0\bigl( \exists\hat\sigma_k\in [s,t] :  \beta_t({t-\hat\sigma_k}) + M^{(k)}_L \leq a - \rho\,\hat{\sigma}_k \bigr) \\
            &\quad\leq \Qo_0(s_0>s) + \EQo_0\Bigl[ \sum_{\substack{k\in\N \\ \hat\sigma_k\in[s,t]}} \Qo_0\bigl( M^{(k)}_L \leq a - (\rho-\varepsilon)\hat\sigma_k \mid \hat\sigma_k\bigr) \1{s_0 \leq s} \Bigr].
        \end{split}    
        \end{equation}
        Since $M^{(k)}_L$ is the minimum over the $\widehat{\mathcal{O}}_k-1$ independent branching Brownian motions $\widehat{N}^{(k,i)}_L$ evolving in the environment $\xi(\cdot+L)$, and $\widehat{\mathcal{O}}_k$ is independent of these and of $\hat\sigma_k$ with $\EQo_0[\widehat{\mathcal{O}}_k-1]=\frac{m_2-2}{2}$ by \eqref{eq:Qoffspring} and \eqref{eq:mom_offspr}, a union bound over $i$ gives
        \begin{equation}\label{eq:Ehat_l1-eq2.2}
        \begin{split}
            &\Qo_0\bigl( M^{(k)}_L \leq a - (\rho-\varepsilon)\hat\sigma_k \mid \hat\sigma_k\bigr)\\
            &\quad\leq \tfrac{m_2-2}{2}\,\Pbe{0}{\xi(\cdot+L)}{M_{\hat\sigma_k} \leq a -(\rho-\varepsilon)\hat\sigma_k} = \tfrac{m_2-2}{2}\,\Pbe{L}{\xi}{M_{\hat\sigma_k} \leq a+L -(\rho-\varepsilon)\hat\sigma_k}.
        \end{split}
        \end{equation}
        By \eqref{eq:main_assumption}, $\rho_0^2=2\lambda>\mu_+$, whence
        \[
            \rho = \rho_0 + o_t(1) > \frac{\mu_+}{\rho_0} = v_\mu
        \]
        for $t$ large enough. Hence, choosing $\varepsilon$ so small that $\rho-\varepsilon>v_\mu$ for all $t$ large enough, Lemma~\ref{lem:first_bound} implies that
        \begin{equation}\label{eq:Ehat_l1-eq2.3}
            \Pbe{L}{\xi}{M_u \leq a+L- (\rho-\varepsilon)u} \leq \Pbe{L}{\xi}{M_u \leq a+L-v_\mu u} \leq \frac{C(L\vee1)}{(r_*u)^{3/2}}
        \end{equation}
        for $u$ large enough. Combining \eqref{eq:Ehat_l1-eq2.1} with \eqref{eq:Ehat_l1-eq2.2} and \eqref{eq:Ehat_l1-eq2.3},
        \begin{equation*}
        \begin{split}
            &\Qo_0\bigl( \exists\hat\sigma_k\in [s,t] :  \beta_t({t-\hat\sigma_k}) + M^{(k)}_L \leq a - \rho\,\hat{\sigma}_k \bigr) \\
            &\quad\leq \Qo_0(s_0>s) +  \EQo_0\biggl[ \sum_{\substack{k\in\N \\ \hat\sigma_k\in[s,t]}} \frac{C(L\vee1)}{(r_*\hat\sigma_k)^{3/2}} \1{s_0 \leq s} \biggr],
        \end{split}
        \end{equation*}
        where $C$ now also contains the factor $\frac{m_2-2}{2}$.
        First taking $t\to\infty$ and then taking $s\to\infty$, monotone convergence implies \eqref{eq:Ehat_l1-main1.1}, thereby proving \eqref{eq:Ehat_l1-main1}.

        \bigskip

        \noindent\textbf{Step 4:}
        Let
        \begin{equation}\label{def:T_st}
            T^{\geq0}_{s,t} \coloneqq \int_0^s \1{\beta_t(r)\geq \rho\,r}\,{\rm d}r
        \end{equation}
        and
        \begin{equation}\label{def:B_st}
            \mathcal{B}^\rho_{s,t} \coloneqq \delta_0 + \sum_{\substack{k\in\N,i<\widehat{\mathcal{O}}_k \\ \hat\sigma_k\leq s}} \sum_{\nu\in \widehat{N}^{(k,i)}(\hat\sigma_k)} \delta_{\beta_t(t-\hat\sigma_k) + X^\nu_{\hat\sigma_k}+\rho\,\hat\sigma_k}.
        \end{equation}
        Now we prove
        \begin{equation}\label{eq:Ehat_l1-main2}
        \begin{split}
            &\lim_{t\to\infty}\EQo_0\bigl[{\rm e}^{\lambda\widehat{T}^{\geq0}_t}{\rm e}^{-\langle{\widehat{\mathcal{E}}}^\rho_t, \varphi \rangle} \1{\widehat{\mathcal{E}}^\rho_t( (-\infty,0) )=0} \mid X^{\mP}_t=-\rho\, t \bigr]\\
            &= \lim_{K\to\infty}\lim_{s\to\infty}\lim_{t\to\infty} \EQo_0\bigl[{\rm e}^{\lambda T^{\geq0}_{K,t}}\bigr]\, \EQo_0\bigl[{\rm e}^{-\langle{\mathcal{B}^\rho_{s,t}, \varphi \rangle}} \1{\mathcal{B}^\rho_{s,t}( (-\infty,0) )=0}  \bigr].
        \end{split}
        \end{equation}
        For some $0\leq s<t$, let
        \begin{equation*}
            \widehat{\mathcal{E}}^\rho_{s,t} \coloneqq \delta_{X^{\mP}_t + \rho t} + \sum_{\substack{k\in\N,i<\widehat{\mathcal{O}}_k \\ \hat{\sigma}_k \leq s}} \sum_{\nu\in \widehat{N}^{(k,i)}(\hat{\sigma}_k)} \delta_{X^{\mP}_{t-\hat{\sigma}_k} + X^\nu_{\hat{\sigma}_k} + \rho t}.
        \end{equation*}
        The only difference from $\widehat{\mathcal{E}}^\rho_{t}$ (see \eqref{def:Ehat_rho}) is that now we only consider $\hat\sigma_k$ up to time $s$ instead of $t$.
        By choice of $\varphi$ there exists $a\in\R$ such that $\varphi(x)=0$ for all $x\geq a$.
        By \eqref{eq:Ehat_l1-main0} we may restrict to the event $\{g_t^{\mP} \leq K\}$ on which $\widehat T^{\geq0}_t=\widehat T^{\geq0}_K$. Moreover, by \eqref{eq:Ehat_l1-main1} we may restrict to the event
        \[
            \bigl\{ \forall\hat\sigma_k\in [s,t] :  X^{\mP}_{t-\hat\sigma_k} + M^{(k)} + \rho t \geq (a\vee0) \bigr\}
        \]
        on which
        \[
            \langle{\widehat{\mathcal{E}}}^\rho_t, \varphi \rangle = \langle{\widehat{\mathcal{E}}}^\rho_{s,t}, \varphi \rangle \quad\text{ and }\quad \1{\widehat{\mathcal{E}}^\rho_t( (-\infty,0) )=0}=\1{\widehat{\mathcal{E}}^\rho_{s,t}( (-\infty,0) )=0}.
        \]
        Hence,
        \begin{equation}\label{eq:Ehat_l1-eq3}
        \begin{split}
            &\lim_{t\to\infty}\EQo_0\bigl[{\rm e}^{\lambda\widehat{T}^{\geq0}_t}{\rm e}^{-\langle{\widehat{\mathcal{E}}}^\rho_t, \varphi \rangle} \1{\widehat{\mathcal{E}}^\rho_t( (-\infty,0) )=0} \mid X^{\mP}_t=-\rho\, t \bigr]\\
            &= \lim_{K\to\infty}\lim_{s\to\infty}\lim_{t\to\infty}\EQo_0\bigl[{\rm e}^{\lambda\widehat{T}^{\geq0}_K}{\rm e}^{-\langle{\widehat{\mathcal{E}}}^\rho_{s,t}, \varphi \rangle} \1{\widehat{\mathcal{E}}^\rho_{s,t}( (-\infty,0) )=0} \mid X^{\mP}_t=-\rho\, t \bigr].
        \end{split}
        \end{equation}
        With \eqref{eq:mP_BB} and \eqref{eq:Ehat_l1-eq1}, together with \eqref{def:T_st} and \eqref{def:B_st}, the expectation on the right hand side equals
        \[
            \EQo_0\bigl[{\rm e}^{\lambda{T}^{\geq0}_{K,t}}{\rm e}^{-\langle{\mathcal{B}}^\rho_{s,t}, \varphi \rangle} \1{\mathcal{B}^\rho_{s,t}( (-\infty,0) )=0} \bigr].
        \]
        Since ${T}^{\geq0}_{K,t}$ only depends on $\bigl(\beta_t(r)\bigr)_{r\leq K}$ while ${\mathcal{B}}^\rho_{s,t}$ depends on $\bigl(\beta_t(t-r)\bigr)_{r\leq s}$, from the coupling \eqref{eq:BB-coupling} we infer that they are asymptotically independent as $t\to\infty$. Together with \eqref{eq:Ehat_l1-eq3} this proves \eqref{eq:Ehat_l1-main2}.

        \bigskip

        \noindent\textbf{Step 5:} Now we prove
        \begin{equation}\label{eq:Ehat_l1-main3}
            \lim_{K\to\infty}\lim_{t\to\infty} \EQo_0\bigl[{\rm e}^{\lambda T^{\geq0}_{K,t}}\bigr] = \E{0}{{\rm e}^{\lambda\int_0^\infty\1{B_r\geq \rho_0r}\,{\rm d}r}} = C_{\bullet}.
        \end{equation}
        With \eqref{eq:BB-coupling} and time-reversibility of a Brownian bridge, $\beta_t(r)\overset{d}{=}B_r-\frac{r}{t} B_t$, so that
        \[
            T^{\geq0}_{K,t} \overset{d}{=} \int_0^K \1{B_r-\frac{r}{t}B_t \geq \rho\,r}\,{\rm d}r \xrightarrow{t\to\infty} \int_0^K \1{B_r \geq \rho_0r}\,{\rm d}r \quad\text{a.s.}
        \]
        Equation \eqref{eq:Ehat_l1-main3} then follows by first letting $t\to\infty$ and using dominated convergence, and then letting $K\to\infty$ and using monotone convergence.

        \bigskip

        \noindent\textbf{Step 6:} Lastly we prove
        \begin{equation}\label{eq:Ehat_l1-main4}
        \begin{split}
            \lim_{s\to\infty}\lim_{t\to\infty}\EQo_0\bigl[{\rm e}^{-\langle{\mathcal{B}^\rho_{s,t}, \varphi \rangle}} \1{\mathcal{B}^\rho_{s,t}( (-\infty,0) )=0}\bigr] = \mathbb{E}_0\bigl[{\rm e}^{-\langle \mathcal{B}^{\rho_0}, \varphi\rangle}\1{\mathcal{B}^{\rho_0}( (-\infty,0) )=0}\bigr].
        \end{split}
        \end{equation}
        To this end, we construct a coupling between $\mathcal{B}^\rho_{s,t}$ and $\mathcal{B}^{\rho_0}$. 
        With the coupling in \eqref{eq:BB-coupling}, we have
        \begin{equation}\label{eq:Ehat_l1-eq4}
            \mathcal{B}^\rho_{s,t} = \delta_0 + \sum_{\substack{k\in\N, i<\widehat{\mathcal{O}}_k \\ \hat\sigma_k\leq s}} \sum_{\nu\in \widehat{N}^{(k,i)}(\hat\sigma_k)} \delta_{B_{\hat\sigma_k}-\frac{\hat\sigma_k}{t}B_t + X^\nu_{\hat\sigma_k}+\rho\,\hat\sigma_k}.
        \end{equation}
        Recall that, under $\Qo_0$ and this coupling, $(\hat\sigma_k)_{k\in\N}$ is a Poisson point process with intensity $2\xi(B_r-\frac{r}{t}B_t-\rho(t-r))\,{\rm d}r$.
        Since
        \begin{equation}\label{eq:B-asymptotic}
            B_r-\frac{r}{t}B_t - \rho(t-r) \xrightarrow{t\to\infty} - \infty \quad\text{uniformly in } r\in[0,s] \text{ almost surely},
        \end{equation}
        for sufficiently large $t$, $(\hat{\sigma}_k,\widehat{\mathcal{O}}_k)_k$ is, up to time $s$, a Poisson point process with constant intensity $2\mu_-$ and i.i.d.\ marks with law $(\widetilde p_j)_{j\in\N}$. This is precisely the law of $(\sigma_k,\mathcal{O}_k)_k$ in \eqref{def:B_rho}, since $\mathbb{P}(\mathcal{O}_k=j)=jp_j/2=\widetilde p_j$. Therefore, we may couple $(\hat{\sigma}_k,\widehat{\mathcal{O}}_k)_k$ and $(\sigma_k,\mathcal{O}_k)_k$ so that they coincide up to time $s$ and are independent afterwards.
        Thus \eqref{eq:Ehat_l1-eq4} turns into
        \begin{equation}\label{eq:Ehat_l1-eq4.1}
            \mathcal{B}^\rho_{s,t} = \delta_0 + \sum_{\substack{k\in\N, i<\mathcal{O}_k \\ \sigma_k\leq s}} \sum_{\nu\in \widehat{N}^{(k,i)}(\sigma_k)} \delta_{B_{\sigma_k}-\frac{\sigma_k}{t}B_t + X^\nu_{\sigma_k}+\rho\,\sigma_k}
        \end{equation}
        for all $t$ sufficiently large.
        Moreover, recall that $\widehat{N}^{(k,i)}(r)$ denotes the set of particles of a BBM alive at time $r$ and evolving in $\xi(\cdot + B_r-\frac{r}{t}B_t-\rho(t-r))$.
        From \eqref{eq:B-asymptotic} we infer that almost surely, for $t$ large enough, any particle inside $\widehat{N}^{(k,i)}({\sigma}_k)$, $\sigma_k \leq s$, only sees the constant environment $\mu_-$, and we may couple
        \[
            \widehat{N}^{(k,i)}({\sigma}_k) = N^{(k,i)}(\sigma_k) \quad \forall \sigma_k \leq s \text{ and } i<\mathcal{O}_k.
        \]
        Plugging this into \eqref{eq:Ehat_l1-eq4.1} yields
        \begin{equation}\label{eq:Ehat_l1-eq4.2}
            \mathcal{B}^\rho_{s,t} = \delta_0 + \sum_{\substack{k\in\N, i<\mathcal{O}_k \\ \sigma_k\leq s}} \sum_{\nu\in {N}^{(k,i)}(\sigma_k)} \delta_{B_{\sigma_k}-\frac{\sigma_k}{t}B_t + X^\nu_{\sigma_k}+\rho\,\sigma_k}.
        \end{equation}
        Let $\mathcal{B}^{\rho_0}_s$ denote the point process \eqref{def:B_rho} restricted to $\sigma_k\leq s$. 
        For fixed $s$, \eqref{eq:Ehat_l1-eq4.2} has almost surely finitely many atoms, each of which converges 
        almost surely to the corresponding atom of $\mathcal{B}^{\rho_0}_s$ as $t\to\infty$. Since $\varphi$ is 
        continuous and, apart from $\delta_0$, $\mathcal{B}^{\rho_0}_s$ almost surely has no atom at $0$, we obtain
        \begin{equation*}
            {\rm e}^{-\langle\mathcal{B}^\rho_{s,t},\varphi\rangle}\1{\mathcal{B}^\rho_{s,t}((-\infty,0))=0}
            \xrightarrow{t\to\infty}
            {\rm e}^{-\langle\mathcal{B}^{\rho_0}_s,\varphi\rangle}\1{\mathcal{B}^{\rho_0}_s((-\infty,0))=0}
            \quad\text{a.s.}
        \end{equation*}
        As $s$ increases, atoms are only added. Hence 
        \[
            \langle\mathcal{B}^{\rho_0}_s,\varphi\rangle\uparrow\langle\mathcal{B}^{\rho_0},\varphi\rangle \quad\text{and}\quad \1{\mathcal{B}^{\rho_0}_s((-\infty,0))=0}\downarrow\1{\mathcal{B}^{\rho_0}_s((-\infty,0))=0}
        \]
        almost surely as $s\to\infty$.
        Dominated convergence proves \eqref{eq:Ehat_l1-main4}.

        Finally, combining \eqref{eq:Ehat_l1-main2} with \eqref{eq:Ehat_l1-main3} and \eqref{eq:Ehat_l1-main4} proves Lemma~\ref{lem:Ehat_limit1}.
    \end{proof}

    \begin{lemma}\label{lem:Ehat_limit2}
        Fix some $y\in\R$.
        With the notation of Proposition~\ref{prop:Erho_limit},
        \begin{equation*}
            \lim_{t\to\infty}\gamma_\rho(t)\,\Ee{0}{\xi}{{\rm e}^{-\langle \mathcal{E}^\rho_t, \varphi\rangle}\1{M_t+\rho t\leq y}} = C_{\bullet}\int_{-\infty}^y {\rm e}^{\rho_0x}\, \E{0}{{\rm e}^{-\langle\mathcal{B}^{\rho_0},\varphi(x+\cdot)\rangle}\1{\mathcal{B}^{\rho_0}((-\infty,0))=0}}{\rm d}x.
        \end{equation*}
    \end{lemma}
    \begin{proof}
        We start with a change of measure: recall the definition of $\Qo_0$ in \eqref{def:Q} and let $\nu_t^{\rm min}\in N(t)$ denote the particle at the minimal position at time $t$, i.e. $X^{\nu_t^{\rm min}}_t = M_t$.
        From \eqref{eq:QmPart} we infer
        \begin{equation}\label{eq:Ehat_lim2-eq0}
        \begin{split}
            \Ee{0}{\xi}{{\rm e}^{-\langle {\mathcal{E}}^\rho_t, \varphi\rangle}\1{M_t+\rho t\leq y}} &= \EQo_0\Bigl[\frac1{Z_t}{\rm e}^{-\langle {\mathcal{E}}^\rho_t, \varphi\rangle}\1{M_t+\rho t\leq y}\Bigr]\\
            &= \EQo_0\Bigl[{\rm e}^{\int_0^t\xi(X^{\mP}_r)\,\mathrm{d}r}{\rm e}^{-\langle \widehat{\mathcal{E}}^\rho_t, \varphi\rangle} \,\1{\nu_t^{\rm min}={\mP}} \1{X^{\mP}_t+\rho t\leq y}\Bigr] \\
            &= {\rm e}^{\mu_-t}\,\EQo_0\Bigl[{\rm e}^{\lambda\widehat{T}^{\geq0}_t} {\rm e}^{-\langle \widehat{\mathcal{E}}^\rho_t, \varphi\rangle} \,\1{\nu_t^{\rm min}={\mP}} \1{X^{\mP}_t+\rho t\leq y}\Bigr],
        \end{split}
        \end{equation}
        where we also replaced $\mathcal{E}^\rho_t$ by its backward construction defined in \eqref{def:Ehat_rho}. 
        Next we average over the particle position of $\mP$ at time $t$. Since its trajectory is distributed as a Brownian motion, the right hand side of \eqref{eq:Ehat_lim2-eq0} equals
        \begin{equation*}
        \begin{split}
            &\frac{{\rm e}^{\mu_-t}}{\sqrt{2\pi t}} \int_{-\infty}^y {\rm e}^{-\frac{(x-\rho t)^2}{2t}}\, \EQo_0\Bigl[ {\rm e}^{\lambda\widehat{T}^{\geq0}_t} {\rm e}^{-\langle \widehat{\mathcal{E}}^\rho_t, \varphi\rangle} \,\1{\nu_t^{\rm min}={\mP}} \,\big\vert\, X^{\mP}_t+\rho t = x \Bigr]\,{\rm d}x\\
            &= \frac{{\rm e}^{\mu_-t-\frac{\rho^2t}{2}}}{\sqrt{2\pi t}} \int_{-\infty}^y {\rm e}^{\rho\,x-\frac{x^2}{2t}}\, \EQo_0\Bigl[ {\rm e}^{\lambda\widehat{T}^{\geq0}_t} {\rm e}^{-\langle \widehat{\mathcal{E}}^\rho_t, \varphi\rangle} \,\1{\nu_t^{\rm min}={\mP}} \,\big\vert\, X^{\mP}_t+\rho t = x \Bigr]\,{\rm d}x.
        \end{split}
        \end{equation*}
        Conditioned on $\{X^{\mP}_t+\rho t = x\}$, the event $\{\nu_t^{\rm min}={\mP}\}$ is equivalent to the event $\{\widehat{\mathcal{E}}^\rho_t\bigl( (-\infty,x) \bigr)=0\}$, hence
        \begin{equation*}
        \begin{split}
            &\gamma_{\rho}(t)\,\Ee{0}{\xi}{{\rm e}^{-\langle \mathcal{E}^\rho_t, \varphi\rangle}\1{M_t+\rho t\leq y}} \\
            &= \int_{-\infty}^y {\rm e}^{\rho\,x-\frac{x^2}{2t}}\, \EQo_0\Bigl[ {\rm e}^{\lambda\widehat{T}^{\geq0}_t} {\rm e}^{-\langle \widehat{\mathcal{E}}^\rho_t, \varphi\rangle} \,\1{\widehat{\mathcal{E}}^\rho_t( (-\infty,x) )=0} \,\big\vert\, X^{\mP}_t+\rho t = x \Bigr]\,{\rm d}x.
        \end{split}
        \end{equation*}
        The claim then follows by Lemma~\ref{lem:Ehat_limit1} and dominated convergence. The dominating function can be obtained from the estimates in \eqref{eq:Ehat_l1-eq0} and \eqref{eq:Ehat_l1-uniform} with $\rho$ replaced by $\rho-x/t$ and $K=0$.
    \end{proof}
    \begin{proof}[Proof of Proposition~\ref{prop:Erho_limit}]
        Let $y=\inf\{x\in\R : \varphi(x)=0\}$. Then
        \[
            {\rm e}^{-\langle{\mathcal{E}}^\rho_t, \varphi \rangle} = 1 \quad \text{on the event} \quad \{M_t+\rho t>y\}
        \]
        and we may write
        \begin{align*}
            \Ee{0}{\xi}{{\rm e}^{-\langle {\mathcal{E}}^\rho_t, \varphi\rangle}} &= \Ee{0}{\xi}{\1{M_t+\rho t>y}} + \Ee{0}{\xi}{{\rm e}^{-\langle {\mathcal{E}}^\rho_t, \varphi\rangle}\1{M_t+\rho t\leq y}} \\
            &= 1 - \Ee{0}{\xi}{\1{M_t+\rho t\leq y}} + \Ee{0}{\xi}{{\rm e}^{-\langle{\mathcal{E}}^\rho_t, \varphi\rangle}\1{M_t+\rho t\leq y}}.
        \end{align*}
        The claim then follows by first applying Lemma~\ref{lem:Ehat_limit2} to the second expectation and then again to the first expectation with $\varphi\equiv 0$.
    \end{proof}

    \subsection{Extremal process when starting above the origin}
    Building on Proposition~\ref{prop:Erho_limit}, we characterize the Laplace functional of $\mathcal{E}_t$ when starting above the origin, at least for a sufficiently large class of test functions.
    \begin{proposition}\label{prop:extr_0}
        Let $\varphi$ be a continuous, non-increasing function with support bounded from the right. Set
        \[
            \kappa_\varphi\coloneqq \int_{-\infty}^\infty {\rm e}^{\rho_0x}\, \E{0}{\bigl(1-{\rm e}^{-\langle\mathcal{B}^{\rho_0},\varphi(x+\cdot)\rangle}\bigr)\1{\mathcal{B}^{\rho_0}((-\infty,0))=0}}{\rm d}x
        \]
        and
        \[
            \mathfrak{c} \coloneqq \bigl(\pi\lambda\,r_*^3\bigr)^{-1/2}.
        \]
        There exist $\varepsilon_K\to0$ as $K\to\infty$ and constants $C_K>0$, all depending only on $\varphi$ and $\mu_\pm$, such that for all $K\geq2$, $z>0$ and $y\geq0$,
        \begin{equation}\label{eq:extr0-claim}
            \limsup_{t\to\infty} \abs{\frac{{\rm e}^{\rho_0y}}{z}\Ee{z}{\xi}{1-{\rm e}^{-\langle\mathcal{E}_t,\varphi(y+\cdot)\rangle}}-\mathfrak{c}\,\kappa_{\varphi}} \leq \varepsilon_K + C_K\bigl(z^{-1}+z\,{\rm e}^{-\rho_0y}\bigr).
        \end{equation}
        In particular, the left hand side vanishes if $z\to\infty$ and $z\,{\rm e}^{-\rho_0y}\to0$.
    \end{proposition}
    \begin{proof}
        We use Lemmas~\ref{lem:h_0+} and \ref{lem:h_0-} to restrict attention to a certain set of particles. Recall the definitions of $\mathcal{N}^h_{K,+}(t)$ and $\mathcal{N}^h_{K,-}(t)$ from \eqref{def:Nh+} and \eqref{def:Nh-}, respectively, and set
        \[
            \mathcal{N}_K(t) \coloneqq \mathcal{N}^h_{K,+}(t) \cap \mathcal{N}^h_{K,-}(t)
        \]
        Fix $z>0$, $y\geq0$ and $K\geq2$.
        Set $\varphi_y(\cdot)=\varphi(y+\cdot)$ and
        \[
            \mathcal{G}_K(t) = \{ \exists\nu\in N(t)\setminus\mathcal{N}_K(t): \varphi_y(X^\nu_t+m_\mu(t))>0\}.
        \]
        We have
        \begin{equation}\label{eq:extr0-eq0}
        \begin{split}
            &\Ee{z}{\xi}{{\rm e}^{-\langle\mathcal{E}_t,\varphi_y\rangle}}\\
            &= \Ee{z}{\xi}{{\rm e}^{-\sum_{\nu\in \mathcal{N}_K(t)}\varphi_y(X^\nu_t+m_\mu(t))}} - \Ee{z}{\xi}{\Bigl({\rm e}^{-\sum_{\nu\in \mathcal{N}_K(t)}\varphi_y(X^\nu_t+m_\mu(t))}-{\rm e}^{-\langle\mathcal{E}_t,\varphi_y\rangle}\Bigr)\mathds{1}_{\mathcal{G}_K(t)}},
        \end{split}
        \end{equation}
        since the two exponentials coincide on $(\mathcal{G}_K(t))^c$.
        By Lemmas~\ref{lem:h_0+} and \ref{lem:h_0-}
        \begin{equation}\label{eq:extr0-GK}
            \limsup_{t\to\infty}\Pbe{z}{\xi}{\mathcal{G}_K(t)} \leq C\bigl(1+z\,{\rm e}^{-\lambda K^2/4}\bigr) {\rm e}^{-\rho_0y},
        \end{equation}
        with $C$ depending only on $\varphi$ and $\mu_\pm$.
        It therefore suffices to analyze the contribution coming from particles $\nu\in\mathcal{N}_K(t)$.
        
        For a Brownian motion $B$ let $h_0\coloneqq \inf\{t\geq0 : B_t=0\}$ denote the first hitting time of $0$ as in \eqref{def:h-g}.
        Recall the definition of the stopping line in \eqref{def:stopping_line}, and define the set of first hitting times of $0$ occurring before time $t$ by
        \[
            \widetilde{\mathcal{L}}(t) = \{h\in [0,t] : \exists\nu\in N(h) \text{ s.t. } (\nu,h)\in\mathcal{L}_{h_0}\}.
        \]
        Note that by restricting to $\mathcal{N}_K(t)$, we only consider hitting times inside $[r_*t\pm K\sqrt{t}]$. Thus, writing 
        \begin{equation*}
            \widetilde{\mathcal{L}}_{K}(t) \coloneqq \widetilde{\mathcal{L}}(t)\cap[r_*t\pm K\sqrt{t}],
        \end{equation*}
        the branching property yields
        \begin{equation}\label{eq:extr0-eq1}
            \Ee{z}{\xi}{{\rm e}^{-\sum_{\nu\in \mathcal{N}_K(t)}\varphi_y(X^\nu_t+m_\mu(t))}} = \Ee{z}{\xi}{\prod_{h\in\widetilde{\mathcal{L}}_{K}(t)} \bigl(1-\Psi_t(h)\bigr)},
        \end{equation}
        where
        \begin{equation*}
            \Psi_t(h) \coloneqq \Ee{0}{\xi}{1-{\rm e}^{-\sum_{\nu\in N(t-h)}\varphi_y(X^\nu_{t-h}+m_\mu(t))}}.
        \end{equation*}
        Recall the notation of $v_\mu$ and $\ell_\mu$ in \eqref{def:m(t)_v_l}.
        Since $v_\mu t=\rho_0(t-r_*t)$ and thus, by \eqref{def:m(t)}, $m_\mu(t)= \rho_0(t-h) + \rho_0(h-r_*t) - \ell_\mu(t)$, we may rewrite the argument of $\varphi_y$ as
        \begin{equation*}
        \begin{split}
            X^\nu_{t-h} + \rho_0(t-h)\bigl(1+\frac{h-r_*t}{t-h}\bigr)-\ell_\mu(t).
        \end{split}
        \end{equation*}
        Setting 
        \begin{equation}\label{def:extr0-rho}
            \rho \coloneqq \rho_0\Bigl(1+\frac{h-r_*t}{t-h}\Bigr)- \frac{\ell_\mu(t)}{t-h},
        \end{equation}
        we have
        \begin{equation}\label{eq:Psi}
            \Psi_t(h)  = \Ee{0}{\xi}{1-{\rm e}^{-\langle\mathcal{E}^\rho_{t-h},\varphi_y\rangle}}
        \end{equation}
        with $\mathcal{E}^\rho_{t-h}$ as in \eqref{def:E_rho}.
        In order to make use of the many-to-one lemma for stopping lines (cf. Lemma~\ref{lem:stopping_line1}) we linearize the product.
        For $a_i\in[0,1]$ the Bonferroni inequality implies
        \begin{equation*}
            0\leq \prod_{i=1}^n (1-a_i) - \Bigl(1 - \sum_{i=1}^n a_i\Bigr) \leq \sum_{1\leq i_1<i_2\leq n}{a_{i_1}a_{i_2}}.
        \end{equation*}
        Applying this to \eqref{eq:extr0-eq1}, we obtain
        \begin{equation}\label{eq:extr0-eq2.2}
        \begin{split}
            &\Ee{z}{\xi}{{\rm e}^{-\sum_{\nu\in \mathcal{N}_K(t)}\varphi_y(X^\nu_t+m_\mu(t))}}\\
            &\quad= 1 - \Ee{z}{\xi}{\sum_{h\in\widetilde{\mathcal{L}}_{K}(t)}\Psi_t(h)} + O\Bigl(\Ee{z}{\xi}{ \sum_{ \substack{ h_1,h_2\in\widetilde{\mathcal{L}}_{K}(t) \\ h_1\neq h_2 } } \Psi_t(h_1)\Psi_t(h_2) }\Bigr).
        \end{split}
        \end{equation}
        To finish the proof, we need two lemmas. We postpone the proofs of these lemmas, and finish the proof of Proposition~\ref{prop:extr_0} first.
        \begin{lemma}\label{lem:extr0-lem1}
            With the notation of Proposition~\ref{prop:extr_0} and $\Psi_t(h)$ as in \eqref{eq:Psi},
            \begin{equation*}
                \lim_{t\to\infty}\Ee{z}{\xi}{\sum_{h\in\widetilde{\mathcal{L}}_{K}(t)}\Psi_t(h)} = \mathfrak{c}_K\, \kappa_\varphi\, z\,{\rm e}^{-\rho_0y},
            \end{equation*}
            with
            \[
                \mathfrak{c}_K \coloneqq \mathfrak{c}\,\Bigl(\frac{\lambda}{\pi(1-r_*)}\Bigr)^{1/2} \int_{-K}^K{\rm e}^{-\lambda\frac{u^2}{1-r_*}}\,{\rm d}u \xrightarrow{K\to\infty}\mathfrak{c}.
            \]
        \end{lemma}
        \begin{lemma}\label{lem:extr0-lem2}
            With the notation of Proposition~\ref{prop:extr_0} and $\Psi_t(h)$ as in \eqref{eq:Psi},
            \begin{equation*}
                \limsup_{t\to\infty}\Ee{z}{\xi}{ \sum_{ \substack{ h_1,h_2\in\widetilde{\mathcal{L}}_{K}(t) \\ h_1\neq h_2 } } \Psi_t(h_1)\Psi_t(h_2) } \leq C_K(1+z^2)\,{\rm e}^{-2\rho_0y},
            \end{equation*}
            where $C_K>0$ is a constant depending only on $K$, $\varphi$ and $\mu_\pm$.
        \end{lemma}
        By \eqref{eq:extr0-eq0} and \eqref{eq:extr0-eq2.2},
        \[
            \Bigl\lvert \Ee{z}{\xi}{1-{\rm e}^{-\langle\mathcal{E}_t,\varphi_y\rangle}} - \Ee{z}{\xi}{\sum_{h\in\widetilde{\mathcal{L}}_{K}(t)}\Psi_t(h)}\Bigr\rvert \leq \Ee{z}{\xi}{ \sum_{ \substack{ h_1,h_2\in\widetilde{\mathcal{L}}_{K}(t) \\ h_1\neq h_2 } } \Psi_t(h_1)\Psi_t(h_2) } + \Pbe{z}{\xi}{\mathcal{G}_K(t)}.
        \]
        Inserting \eqref{eq:extr0-GK} and the asymptotics from Lemma~\ref{lem:extr0-lem1}, together with the bound of Lemma~\ref{lem:extr0-lem2} and dividing by $z\,{\rm e}^{-\rho_0y}$ proves \eqref{eq:extr0-claim} with 
        \[
            \varepsilon_K\coloneqq (\mathfrak{c}-\mathfrak{c}_K)\kappa_\varphi + C{\rm e}^{-\lambda K^2/4}.
        \]
        This proves the proposition.
    \end{proof}

        \begin{proof}[Proof of Lemma~\ref{lem:extr0-lem1}]
        By the many-to-one lemma for stopping lines (cf. Lemma~\ref{lem:stopping_line1}) and because $\xi(B_s)=\mu_+$ for $s\leq h_0$,
        \begin{equation*}
            \Ee{z}{\xi}{\sum_{h\in\widetilde{\mathcal{L}}_{K}(t)}\Psi_t(h)} = \E{z}{{\rm e}^{\mu_+ h_0} \Psi_t(h_0) \1{\abs{h_0-r_*t}\leq K\sqrt{t}}}.
        \end{equation*}
        Since the density of $h_0$ is given by
        \begin{equation*}
            \Pb{z}{h_0\in{\rm d}h} = \frac{z}{\sqrt{2\pi h^3}} {\rm e}^{-\frac{z^2}{2h}},
        \end{equation*}
        we infer
        \begin{equation}\label{eq:extr0-eq2.5}
            \Ee{z}{\xi}{\sum_{h\in\widetilde{\mathcal{L}}_{K}(t)}\Psi_t(h)} = \frac{z}{\sqrt{2\pi}} \int_{r_*t-K\sqrt{t}}^{r_*t+K\sqrt{t}} h^{-3/2} {\rm e}^{\mu_+h-\frac{z^2}{2h}} \Psi_t(h)\,{\rm d}h.
        \end{equation}
        We now apply Proposition~\ref{prop:Erho_limit}. Recalling $\rho=\rho(t,h)$
        from \eqref{def:extr0-rho}, let $\gamma_\rho$ be as in Proposition~\ref{prop:Erho_limit} and set
        \begin{equation*}
            \widetilde{\Psi}_t(h) \coloneqq \gamma_\rho(t-h)\Psi_t(h).
        \end{equation*}
        Then \eqref{eq:extr0-eq2.5} turns into
        \begin{equation}\label{eq:extr0-eq3}
        \begin{split}
            \Ee{z}{\xi}{\sum_{h\in\widetilde{\mathcal{L}}_{K}(t)}\Psi_t(h)} &= \frac{z}{2\pi} \int_{r_*t-K\sqrt{t}}^{r_*t+K\sqrt{t}} (t-h)^{-\frac{1}{2}} h^{-\frac{3}{2}} {\rm e}^{\mu_+h+\mu_-(t-h)-\frac{\rho^2(t-h)}{2}}{\rm e}^{-\frac{z^2}{2h}}\,\widetilde\Psi_t(h)\,{\rm d}h\\
            &= \frac{z\,(1+o_t(1))}{2\pi(1-r_*)^{1/2}r_*^{3/2}} \,t^{-2} \int_{r_*t-K\sqrt{t}}^{r_*t+K\sqrt{t}} {\rm e}^{\mu_+h+\mu_-(t-h)-\frac{\rho^2(t-h)}{2}}\,\widetilde\Psi_t(h)\,{\rm d}h,
        \end{split}
        \end{equation}
        where the $o_t(1)$-term is uniform in $h\in[r_*t\pm K\sqrt{t}]$.
        We further calculate the exponent in the exponential term. By \eqref{def:extr0-rho} and $\ell_\mu(t)=O(\log t)$, we have
        \begin{align*}
            \frac{\rho^2(t-h)}{2} = \lambda\frac{(t-r_*t)^2}{t-h} - \rho_0\,\ell_\mu(t)+o_t(1)
        \end{align*}
        uniformly for $h\in[r_*t\pm K\sqrt{t}]$,
        which follows by expanding the numerator and using
        \[r_* = \frac{\mu_+-2\mu_-}{2\lambda}=\rho_0^{-2}(\mu_+-2\mu_-).\]
        Therefore,
        \begin{equation}\label{eq:rho_exp}
        \begin{split}
            &\mu_+h + \mu_-(t-h) - \frac{\rho^2(t-h)}{2} \\
            &= - \lambda\frac{(h-r_*t)^2}{t-h} + \rho_0\,\ell_\mu(t)+o_t(1).
        \end{split}
        \end{equation}
        Plugging \eqref{eq:rho_exp} into \eqref{eq:extr0-eq3} together with $\rho_0\ell_\mu(t)=\frac32\log t$ and changing variables $h=r_*t+u\sqrt{t}$, we obtain
        \begin{equation}\label{eq:extr0-eq4}
        \begin{split}
            \Ee{z}{\xi}{\sum_{h\in\widetilde{\mathcal{L}}_{K}(t)}\Psi_t(h)} = \frac{z\,(1+o_t(1))}{2\pi(1-r_*)^{1/2}r_*^{3/2}} \int_{-K}^{K} {\rm e}^{- \lambda\frac{u^2}{(1-r_*)-u/\sqrt{t}}}\,\widetilde{\Psi}_t(r_*t+u\sqrt{t})\,{\rm d}u.
        \end{split}
        \end{equation}
        For fixed $u$ and $h=r_*t+u\sqrt{t}$ we have $\rho(t-h)=\rho_0(t-h)+\rho_0u\sqrt{t}-\ell_\mu(t) = \rho_0(t-h) + O(\sqrt{t-h})$, so Proposition~\ref{prop:Erho_limit}, with $C_\bullet=2$ by \eqref{eq:C_bullet}, yields
        \begin{equation*}
            \lim_{t\to\infty}\widetilde\Psi_t(r_*t+u\sqrt{t}) = 2\int_{\R}{\rm e}^{\rho_0x}\,\E{0}{\bigl(1-{\rm e}^{-\langle\mathcal{B}^{\rho_0},\varphi_y(x+\cdot)\rangle}\bigr)\1{\mathcal{B}^{\rho_0}((-\infty,0))=0}}{\rm d}x = 2\,\kappa_\varphi\,{\rm e}^{-\rho_0y},
        \end{equation*}
        where the last equality follows by shifting the integral by $y$.
        This convergence is uniform in $u\in[-K,K]$. Indeed, otherwise there would be $\varepsilon>0$, 
        $t_n\to\infty$ and $u_n\in[-K,K]$ such that, with $h_n=r_*t_n+u_n\sqrt{t_n}$, the sequence 
        $\widetilde\Psi_{t_n}(h_n)$ stays at distance at least $\varepsilon$ from the limit. However, 
        $\rho_n\coloneqq\rho(t_n,h_n)$ satisfies $\rho_n(t_n-h_n)=\rho_0(t_n-h_n)+O(\sqrt{t_n-h_n})$ 
        since $\abs{u_n}\leq K$, so Proposition~\ref{prop:Erho_limit} applied along this sequence yields a 
        contradiction. In particular, 
        \begin{equation}\label{eq:extr0-Psibound}
            \widetilde{\Psi}_t(h) \leq C_K\,{\rm e}^{-\rho_0y} 
            \quad\text{for all } h\in[r_*t\pm K\sqrt{t}]
        \end{equation}
        and $t$ large enough,
        with $C_K$ depending only on $K$, $\varphi$ and $\mu_\pm$. Hence, dominated convergence in \eqref{eq:extr0-eq4} implies
        \begin{equation*}
            \lim_{t\to\infty}\Ee{z}{\xi}{\sum_{h\in\widetilde{\mathcal{L}}_{K}(t)}\Psi_t(h)} = \frac{\kappa_\varphi\,z\,{\rm e}^{-\rho_0y}}{\pi(1-r_*)^{1/2}r_*^{3/2}} \int_{-K}^{K} {\rm e}^{- \lambda\frac{u^2}{(1-r_*)}}\,{\rm d}u = \mathfrak{c}_K\kappa_\varphi\,z\,{\rm e}^{-\rho_0y}.
        \end{equation*}
        This proves Lemma~\ref{lem:extr0-lem1}.
        \end{proof}
        
        \begin{proof}[Proof of Lemma~\ref{lem:extr0-lem2}]
        By the many-to-two lemma for stopping lines (cf. Lemma~\ref{lem:stopping_line2}),
        \begin{equation}\label{eq:extr_2nd_mom-eq0}
        \begin{split}
            &\Ee{z}{\xi}{ \sum_{ \substack{ h_1,h_2\in\widetilde{\mathcal{L}}_{K}(t) \\ h_1\neq h_2 } } \Psi_t(h_1)\Psi_t(h_2) } \\
            &= (m_2-2)\mu_+\!\int_0^\infty\! {\rm e}^{-\mu_+r} \E{z}{{\rm e}^{\mu_+(h_0^{1,r}+h_0^{2,r})} \prod_{k=1}^2 \Psi_t(h_0^{k,r}) \1{h_0^{k,r}>r,\,|h_0^{k,r}-r_*t|\leq K\sqrt{t}} } \,{\rm d}r,
        \end{split}
        \end{equation}
        where $h^{1,r}_0,h^{2,r}_0$ denote the hitting times of $0$ of two Brownian motions that coincide until time $r$ and move independently afterwards.
        Applying \eqref{eq:extr0-Psibound} to each factor $\Psi_t$, we obtain that there exists a constant $C_K>0$, depending only on $K$, $\varphi$ and $\mu_\pm$, such that
        \begin{align*}
            \eqref{eq:extr_2nd_mom-eq0} \leq&\, C_K(1+o_t(1))\,t^{-1} {\rm e}^{-2\rho_0y}  \\
            &\times\!\int_0^\infty \!{\rm e}^{-\mu_+r} \E{z}{{\rm e}^{\mu_+(h_0^{1,r}+h_0^{2,r})}\prod_{k=1}^2 {\rm e}^{\mu_-(t-h_0^{k,r})-\frac{\rho^2(t-h_0^{k,r})}{2}} \1{h_0^{k,r}>r,\,|h_0^{k,r}-r_*t|\leq K\sqrt{t}} } \,{\rm d}r.
        \end{align*}
        Using \eqref{eq:rho_exp} for each $k$, together with $\rho_0\ell_\mu(t)=\frac32\log t$, this becomes       
        \begin{equation}\label{eq:extr_2nd_mom-eq1}
        \begin{split}
            &C_K(1+o_t(1))\,t^2 {\rm e}^{-2\rho_0y} \\
            &\quad\times\int_0^\infty\! {\rm e}^{-\mu_+r} \E{z}{\prod_{k=1}^2 \exp\Bigl\{- \lambda\frac{(h_0^{k,r}-r_*t)^2}{t-h_0^{k,r}} \Bigr\}\1{h_0^{k,r}>r,\,|h_0^{k,r}-r_*t|\leq K\sqrt{t}} } \,{\rm d}r.
        \end{split}
        \end{equation}
        Now we bound the inner expectation. 
        Conditionally on the branching time $r$, the two descendants evolve independently after the split. By the Markov property, the joint density of $(h_0^{1,r},h_0^{2,r})$ is
        \begin{align*}
            &\mathbb{P}_{z}\bigl((h_0^{1,r},h_0^{2,r}) \in {\rm d}(h_1,h_2)\bigr)\\
            &\quad= \frac1{2\pi} \E{z}{\1{h_0>r} B_r^2 {\rm e}^{-\frac{B_r^2}{2(h_1-r)}}{\rm e}^{-\frac{B_r^2}{2(h_2-r)}}} \prod_{k=1}^2 (h_k-r)^{-\frac32} \1{h_k > r}.
        \end{align*}
        Therefore, with $I=[r_*t\pm K\sqrt{t}]$, the inner expectation in \eqref{eq:extr_2nd_mom-eq1} equals
        \begin{equation}\label{eq:extr_2nd_mom-eq2}
        \begin{split}
            \frac1{2\pi}\int_{I\times I} &\E{z}{\1{h_0>r} B_r^2 {\rm e}^{-\frac{B_r^2}{2(h_1-r)}}{\rm e}^{-\frac{B_r^2}{2(h_2-r)}}} \\
            &\times\prod_{k=1}^2 (h_k-r)^{-\frac32} \exp\Bigl\{- \lambda\frac{(h_k-r_*t)^2}{t-h_k} \Bigr\} \1{h_k > r}\,{\rm d}(h_1,h_2).
        \end{split}
        \end{equation}
        After the change of variables $u_k=\frac{h_k-r_*t}{\sqrt{t}}$, $k=1,2$, we obtain, uniformly in $r\leq r_*t/2$,
        \begin{equation}\label{eq:extr_2nd_mom-eq3}
        \begin{split}
            \eqref{eq:extr_2nd_mom-eq2} \leq C t^{-2}\int_{[-K,K]^2} \E{z}{\1{h_0>r} B_r^2} &{\rm e}^{-\lambda(u_1^2+u_2^2)}\,{\rm d}(u_1,u_2) \\
            &\quad\leq C\,t^{-2}(r+z^2),
        \end{split}
        \end{equation}
        where for the second inequality we used $\mathbb{E}_{z}\bigl[{B_r^2}\bigr]=r+z^2$.
        For $r\geq r_*t/2$ we simply upper bound the inner expectation in \eqref{eq:extr_2nd_mom-eq1} by $1$ and obtain an estimate that decays exponentially in $t$, which is of lower order than \eqref{eq:extr_2nd_mom-eq3}.
        Inserting this estimate into \eqref{eq:extr_2nd_mom-eq1} and \eqref{eq:extr_2nd_mom-eq0}, we obtain
        \begin{equation*}
        \begin{split}
            \Ee{z}{\xi}{ \sum_{ \substack{ h_1,h_2\in\widetilde{\mathcal{L}}_{K}(t) \\ h_1\neq h_2 } } \Psi_t(h_1)\Psi_t(h_2) }
            &\leq C_K\,{\rm e}^{-2\rho_0y} \int_0^\infty {\rm e}^{-\mu_+r}(r+z^2)\,{\rm d}r \\
            &\leq C_K(1+z^2)\,{\rm e}^{-2\rho_0y}
        \end{split}
        \end{equation*}
        for $t$ large enough. This proves Lemma~\ref{lem:extr0-lem2}.
        \end{proof}

    \subsection{Proof of Theorem~\ref{the:extremal_process}}
    In this section we prove Theorem~\ref{the:extremal_process}; Theorem~\ref{thm:main} is derived from it in the next subsection.
    \begin{proof}[Proof of Theorem~\ref{the:extremal_process}]
        Let $y=\inf\{x\in\R:\varphi(x)=0\}$ and recall the definition of
        \[
            \mathcal{N}_{r}^s(t) = \Big\{ \nu\in N(t) : X^\nu_l \geq 0 \text{ for all } l\in [r, s] \text{ and } s^{1/4} < X_s^\nu < s^{3/4} \Big\}
        \]
        in \eqref{def:N_rs}. By Lemma~\ref{lem:localization2} it is unlikely that a minimal particle lies outside $\mathcal{N}_{r}^s(t)$. Letting 
        \[
            \mathcal{G}_r^s(t)=\{\exists\nu\in N(t)\setminus\mathcal{N}_r^s(t) : X^\nu_t+m_\mu(t)\leq y\},
        \]
        as in \eqref{eq:extr0-eq0} from the proof of Proposition~\ref{prop:extr_0}, we may write
        \begin{equation}\label{eq:extr_eq-2}
        \begin{split}
            &\Ee{0}{\xi}{{\rm e}^{-\langle\mathcal{E}_t,\varphi\rangle}}\\
            &= \Ee{0}{\xi}{{\rm e}^{-\sum_{\nu\in \mathcal{N}_r^s(t)}\varphi(X^\nu_t+m_\mu(t))}} - \Ee{0}{\xi}{\Bigl({\rm e}^{-\sum_{\nu\in \mathcal{N}_r^s(t)}\varphi(X^\nu_t+m_\mu(t))}-{\rm e}^{-\langle\mathcal{E}_t,\varphi\rangle}\Bigr)\mathds{1}_{\mathcal{G}_r^s(t)}}.
        \end{split}
        \end{equation}
        We now compute the limit of 
        \[
            \Ee{0}{\xi}{{\rm e}^{-\sum_{\nu\in \mathcal{N}_r^s(t)}\varphi(X^\nu_t+m_\mu(t))}}.
        \]
        For fixed $r$ and $s$, the branching property yields
        \begin{equation}\label{eq:extr_eq0}
            \Ee{0}{\xi}{{\rm e}^{-\sum_{\nu\in\mathcal{N}_r^s(t)}\varphi(X^\nu_t+m_\mu(t))} \mid \mathcal{F}_s} = \prod_{\nu\in\mathcal{N}_r^s(s)} \bigl(1-\Xi_{s,t}(X^\nu_s)\bigr),
        \end{equation}
        where $\Xi_{s,t}(z)\coloneqq\Ee{z}{\xi}{1-{\rm e}^{-\sum_{\nu\in N(t-s)}\varphi(X^\nu_{t-s}+m_\mu(t-s)+v_\mu s+o_t(1))}}$.
        For every $\nu\in\mathcal{N}_r^s(s)$ and $K\geq2$, Proposition~\ref{prop:extr_0} gives, using $\rho_0v_\mu=\mu_+$,
        \begin{equation}\label{eq:extr_eq0.5}
            \limsup_{t\to\infty} \abs{ \frac{{\rm e}^{\mu_+s}}{X^\nu_s} \Xi_{s,t}(X^\nu_s) - \mathfrak{c}\,\kappa_\varphi } \leq \varepsilon_K + C_K\bigl(s^{-1/4}+s^{3/4}{\rm e}^{-\mu_+s}\bigr).
        \end{equation}
        In particular, $\Xi_{s,t}(X^\nu_s) \leq C s^{3/4}{\rm e}^{-\mu_+s}$ for $t$ large enough, so that 
        \[
            \log(1-\Xi_{s,t}(X^\nu_s))=-(1+o_s(1))\,\Xi_{s,t}(X^\nu_s).
        \]
        Since $\mathcal{N}_r^s(s)$ is almost surely finite, taking the logarithm in \eqref{eq:extr_eq0} together with \eqref{eq:extr_eq0.5} yields that almost surely
        \begin{equation}\label{eq:extr_eq1}
            \limsup_{t\to\infty}\,\log\Ee{0}{\xi}{{\rm e}^{-\sum_{\nu\in\mathcal{N}_r^s(t)}\varphi(X^\nu_t+m_\mu(t))} \mid \mathcal{F}_s} = -(1+o_s(1))\,\mathfrak{c}\,\kappa_\varphi\,{\rm e}^{-\mu_+s}\sum_{\nu\in\mathcal{N}_r^s(s)} X^\nu_s.
        \end{equation}
        From \eqref{eq:extr_eq-2} together with \eqref{eq:extr_eq1} we infer
        \begin{equation*}
        \begin{split}
            &\limsup_{t\to\infty}\abs{\Ee{0}{\xi}{{\rm e}^{-\langle\mathcal{E}_t,\varphi\rangle}} - \Ee{0}{\xi}{{\rm e}^{-\mathfrak{c}\,\kappa_\varphi\mathcal{D}}}} \\ 
            &\quad\leq \limsup_{t\to\infty}\Pbe{0}{\xi}{\mathcal{G}_r^s(t)} + \abs{\Ee{0}{\xi}{{\rm e}^{-(1+o_s(1))\,\mathfrak{c}\,\kappa_\varphi\,{\rm e}^{-\mu_+s}\sum_{\nu\in\mathcal{N}_r^s(s)} X^\nu_s}} - \Ee{0}{\xi}{{\rm e}^{-\mathfrak{c}\,\kappa_\varphi\mathcal{D}}}}.
        \end{split}
        \end{equation*}
        By Lemma~\ref{lem:localization2}, the probability goes to $0$ as first $s\to\infty$ and then $r\to\infty$.
        For the second term, write $W^{(r)}_s={\rm e}^{-\mu_+s}\sum_{\nu\in\mathcal{N}_r^s(s)} X^\nu_s$ as in Lemma~\ref{lem:W_to_D} and $a=\mathfrak{c}\,\kappa_\varphi$. Since $\abs{{\rm e}^{-u}-{\rm e}^{-v}}\leq\abs{u-v}$ for $u,v\geq0$, it is at most
        \begin{equation*}
            a\,\Ee{0}{\xi}{\abs{W^{(r)}_s-\mathcal{D}}} + a\,o_s(1)\,\Ee{0}{\xi}{W^{(r)}_s}.
        \end{equation*}
        The first summand vanishes as first $s\to\infty$ and then $r\to\infty$ by Lemma~\ref{lem:W_to_D}, and the second vanishes as $s\to\infty$ since $\Ee{0}{\xi}{W^{(r)}_s}\leq\Ee{0}{\xi}{D^{(r)}_s}=\Ee{0}{\xi}{D^{(r)}_\infty}\leq\Ee{0}{\xi}{\mathcal{D}}<\infty$ by Lemma~\ref{lem:D_convergence}. This proves the theorem.
    \end{proof}

\subsection{Proof of Theorem~\ref{thm:main} and Corollary~\ref{cor:min}}\label{sec:main_proof}

\begin{proof}[Proof of Theorem~\ref{thm:main}]
    We verify the assumptions of Lemma~\ref{lem:PP_Conv} for $\mathcal{P}_t=\mathcal{E}_t$ and $\mathcal{P}_\infty=\mathcal{E}$, and then statement (iv).

    Given $\mathcal{D}$, $(x_i)_i$ are the atoms of a Poisson point process with intensity $C_\ast\mathcal{D}\rho_0\,{\rm e}^{\rho_0x}{\rm d}x$. Because $\mathcal{D}<\infty$ a.s. by Lemma~\ref{lem:K^r_limit_welldefined}, we have that almost surely there are only finitely many $x_i$ in $(-\infty,0)$. Since $\mathcal{B}^{\rho_0}$ is almost surely locally finite (the same holds for $\overline{\mathcal{B}}$, as $q_{\mathcal{B}}>0$ by \eqref{def:q_B}), it immediately follows that $\mathcal{E}\bigl((-\infty,0)\bigr)<\infty$ almost surely. Hence, Lemma~\ref{lem:PP_Conv} applies, and to prove Theorem~\ref{thm:main} it suffices to prove that the Laplace functional of $\mathcal{E}$ equals the right hand side of Theorem~\ref{the:extremal_process}.

    To that end, let $\varphi$ be continuous, non-increasing, with support bounded from the right. Conditionally on $\mathcal{D}$, $\mathcal{E}$ is obtained from the Poisson point process $(x_i)_i$ by attaching i.i.d.\ marks $\overline{\mathcal{B}}^{(i)}$ with atoms $(\Delta^{(i)}_j)_j$, and $\langle\mathcal{E},\varphi\rangle=\sum_i\langle\overline{\mathcal{B}}^{(i)},\varphi(x_i+\cdot)\rangle$. Then, by Campbell's theorem,
    \begin{equation*}
        \Ee{0}{\xi}{{\rm e}^{-\langle\mathcal{E},\varphi\rangle}\,\big\vert\,\mathcal{D}} 
        = \exp\Bigl\{-C_\ast\mathcal{D}\,\rho_0\int_\R{\rm e}^{\rho_0x}\,\mathbb{E}\bigl[1-{\rm e}^{-\langle\overline{\mathcal{B}},\varphi(x+\cdot)\rangle}\bigr]\,{\rm d}x\Bigr\}.
    \end{equation*}
    By definition of $\overline{\mathcal{B}}$,
    \begin{equation*}
        \mathbb{E}\bigl[1-{\rm e}^{-\langle\overline{\mathcal{B}},\varphi(x+\cdot)\rangle}\bigr] 
        = \frac{1}{q_{\mathcal{B}}}\,\E{0}{\bigl(1-{\rm e}^{-\langle\mathcal{B}^{\rho_0},\varphi(x+\cdot)\rangle}\bigr)\1{\mathcal{B}^{\rho_0}((-\infty,0))=0}},
    \end{equation*}
    and by \eqref{def:C_star} and \eqref{def:lambda_rho0},
    \begin{equation*}
        \frac{C_\ast\,\rho_0}{q_{\mathcal{B}}} = \frac{\sqrt{2\lambda}}{\sqrt{2\pi}\,\lambda\,r_*^{3/2}} = \frac{1}{\sqrt{\pi\lambda\,r_*^3}}.
    \end{equation*}
    Taking expectations, $\Ee{0}{\xi}{{\rm e}^{-\langle\mathcal{E},\varphi\rangle}}$ coincides with the right hand side in Theorem~\ref{the:extremal_process}. Hence
    \begin{equation}\label{eq:laplace_equal}
        \lim_{t\to\infty}\Ee{0}{\xi}{{\rm e}^{-\langle\mathcal{E}_t,\varphi\rangle}} = \Ee{0}{\xi}{{\rm e}^{-\langle\mathcal{E},\varphi\rangle}}.
    \end{equation}
    This proves the theorem.
\end{proof}
\begin{proof}[Proof of Corollary~\ref{cor:min}]
    Note that $\min\mathcal{E}_t=M_t+m_\mu(t)$. Since every copy of $\overline{\mathcal{B}}$ has its minimum at its atom $0$, the minimum of $\mathcal{E}$ is the smallest atom of $(x_i)_i$.
    Hence, for $y\in\R$,
    \begin{equation*}
        \Pbe{0}{\xi}{\min\mathcal{E}\geq y\,\vert\,\mathcal{D}} 
        = \Pbe{0}{\xi}{x_i\geq y\ \forall i\,\vert\,\mathcal{D}} 
        = \exp\Bigl\{-C_\ast\mathcal{D}\!\int_{-\infty}^y\rho_0{\rm e}^{\rho_0x}\,{\rm d}x\Bigr\} 
        = \exp\bigl\{-C_\ast\mathcal{D}\,{\rm e}^{\rho_0y}\bigr\}.
    \end{equation*}
    The right hand side is continuous in $y$ after taking expectations, so $\min\mathcal{E}_t\Rightarrow\min\mathcal{E}$ from Lemma~\ref{lem:PP_Conv} and \eqref{eq:laplace_equal} yields the claim for every $y\in\R$.
\end{proof}

\appendix
\newpage

\section{Proof of Lemma~\ref{lem:K^r_limit_welldefined}}\label{sec:martingale}
Lemma~\ref{lem:K^r_limit_welldefined} follows from Lemma~\ref{lem:D_convergence}, which proves the convergence, and Lemma~\ref{lem:D_positive}, which proves $\Pbe{0}{\xi}{\mathcal{D}\in(0,\infty)}=1$.
Both rely on the following representation. Write $D_\infty^{(0)} \coloneqq \lim_{t\to\infty} D_t^{(0)}$, and note that $D_t^{(0)}=0$ for all $t$ under $\mathbb{P}^\xi_x$ if $x<0$. By the branching property at time $r$,
\begin{equation*}
    D_t^{(r)} = {\rm e}^{-\mu_+ r} \sum_{\nu\in N(r)} {\rm e}^{-\mu_+(t-r)} \sum_{\substack{u\in N(t) \\ u \geq \nu}} X^u_t \1{X^u_l \geq 0\,\forall l\in[r,t]},
\end{equation*}
hence
\begin{equation}\label{eq:D_infty^r-repr}
    D_\infty^{(r)} = {\rm e}^{-\mu_+ r} \sum_{\nu\in N(r)} \bigl(D_\infty^{(0)}\bigr)^{\nu} \qquad\mathbb{P}_0^\xi\text{-a.s.},
\end{equation}
where $\bigl(D_\infty^{(0)}\bigr)^{\nu}$, $\nu\in N(r)$, denote independent copies of $D_\infty^{(0)}$ started from $X^\nu_r$, respectively.

In Lemma~\ref{lem:D_convergence}, we prove that the second moments of $D_t^{(0)}$ are uniformly bounded in $t>0$, from which we infer the $L^1$-convergence and that $\mathcal{D}$ has finite expectation.
In Lemma~\ref{lem:D_positive} we prove that $\mathcal{D}$ is almost surely positive and finite. The latter follows immediately from its finite expectation. For the positivity, we make use of the Paley--Zygmund inequality, together with the moment bounds shown in Lemma~\ref{lem:D_convergence} and a zero-one argument.
\begin{lemma}\label{lem:D_convergence}
    For every $x\geq0$,
    \begin{equation}\label{eq:D_t^2}
        \sup_{t>0}\Ee{x}{\xi}{(D_t^{(0)})^2} \leq (m_2-1)(x^2+\mu_+^{-1}),
    \end{equation}
    with $m_2$ as in \eqref{eq:mom_offspr},
    and $\Ee{x}{\xi}{D_\infty^{(0)}}=x$. Moreover, under $\mathbb{P}^\xi_0$, $D^{(r)}_t\to D^{(r)}_\infty$ almost surely and in $L^1$ as $t\to\infty$ for every $r>0$, and $D^{(r)}_\infty\to\mathcal{D}$ almost surely and in $L^1$ as $r\to\infty$. In particular,
    \begin{equation}\label{eq:D_expectation}
        \Ee{0}{\xi}{\mathcal{D}} \leq \frac1{\rho_0}.
    \end{equation}
\end{lemma}
\begin{proof}
    We first prove \eqref{eq:D_t^2}. Let $x\geq0$. By the many-to-one and many-to-two lemmas (Lemmas~\ref{lem:many-to-one} and~\ref{lem:many-to-two}),
    \begin{align*}
        &\Ee{x}{\xi}{(D_t^{(0)})^2}\\
        &= {\rm e}^{-2\mu_+t} \Ee{x}{\xi}{\sum_{\nu\in N(t)}(X^\nu_t)^2\1{X^\nu_s\geq0\forall s\in[0,t]}} + {\rm e}^{-2\mu_+t}\Ee{x}{\xi}{\sum_{\substack{u,v\in N(t) \\ u\neq v}} X_t^u X_t^v \1{X_s^u,X_s^v \geq 0 \forall s\in[0,t]} } \\
        &= {\rm e}^{-\mu_+t}\E{x}{B_t^2\1{B_s\geq0\forall s\in[0,t]}}\\
        &\qquad+ (m_2-2)\int_0^t \mu_+ {\rm e}^{-\mu_+ s}\,\E{x}{\1{B_r\geq0 \forall r\in[0,s]}\E{B_s}{B_{t-s}\1{B_r\geq0 \forall r\in[0,t-s]}}^2}\,{\rm d}s.
    \end{align*}
    The inner expectation of the second term equals $B_s$ and we bound the outer expectation via
    \[
        \E{x}{\1{B_r\geq0 \forall r\in[0,s]}\E{B_s}{B_{t-s}\1{B_r\geq0 \forall r\in[0,t-s]}}^2} \leq \E{x}{B_s^2} = x^2 + s.
    \]
    Bounding the first term in the same way by ${\rm e}^{-\mu_+t}(x^2+t)\leq x^2+\mu_+^{-1}$ yields \eqref{eq:D_t^2}.

    Consequently, $(D_t^{(0)})_{t>0}$ is uniformly integrable under $\mathbb{P}^\xi_x$, so that
    \begin{equation*}
        \Ee{x}{\xi}{D_\infty^{(0)}} = \lim_{t\to\infty} \Ee{x}{\xi}{D_t^{(0)}} = x.
    \end{equation*}
    The almost sure convergence of $D^{(r)}_t$ as $t\to\infty$ and of $D^{(r)}_\infty$ as $r\to\infty$ was already noted before Lemma~\ref{lem:K^r_limit_welldefined}. For the $L^1$-convergence in $t$, note that \eqref{eq:D_infty^r-repr} and $\Ee{z}{\xi}{D_\infty^{(0)}}=z\vee0$ for arbitrary $z\in\R$ give
    \begin{equation}\label{eq:D_r_expectation}
        \Ee{0}{\xi}{D^{(r)}_\infty} = \Ee{0}{\xi}{{\rm e}^{-\mu_+r} \sum_{\nu\in N(r)} X_r^\nu \1{X_r^\nu\geq0}} = \Ee{0}{\xi}{D^{(r)}_r} = \Ee{0}{\xi}{D^{(r)}_t}
    \end{equation}
    for all $t\geq r$, where the last equality is the martingale property. Since $D^{(r)}_t\geq0$ converges almost surely and its expectation converges to that of the limit, Scheff\'e's lemma yields the $L^1$-convergence.
    
    For the convergence in $r$, monotone convergence, \eqref{eq:D_r_expectation}, the many-to-one lemma and Lemma~\ref{lem:BB_laplace2} yield
    \[
        \Ee{0}{\xi}{\mathcal{D}} = \sup_{r>0}\Ee{0}{\xi}{D^{(r)}_\infty} = \sup_{r>0} \Ee{0}{\xi}{{\rm e}^{-\mu_+r} \sum_{\nu\in N(r)} X_r^\nu \1{X_r^\nu\geq0} } \leq \frac1{\rho_0},
    \]
    which proves \eqref{eq:D_expectation}. Since $D^{(r)}_\infty$ increases to $\mathcal{D}$ and $\mathcal{D}$ is integrable, monotone convergence gives $\Ee{0}{\xi}{\mathcal{D}-D^{(r)}_\infty}\to0$, i.e.\ the $L^1$-convergence.
\end{proof}

\begin{lemma}\label{lem:D_positive}
    $\Pbe{0}{\xi}{\mathcal{D}\in(0,\infty)}=1$.
\end{lemma}
\begin{proof}
    By \eqref{eq:D_expectation}, $\Pbe{0}{\xi}{\mathcal{D}<\infty}=1$. It remains to prove $\Pbe{0}{\xi}{\mathcal{D}>0}=1$. By \eqref{eq:D_infty^r-repr} and monotonicity in $r$, we may write
    \[
        \Pbe{0}{\xi}{\mathcal{D}=0} = \lim_{r\to\infty} \Pbe{0}{\xi}{D^{(r)}_\infty=0} = \lim_{r\to\infty} \Ee{0}{\xi}{\prod_{\nu\in N(r)} \Pbe{X^\nu_r}{\xi}{D_\infty^{(0)}=0}}.
    \]
    Upper bounding the inner expectation by $\Pbe{\max_{\nu\in N(r)}X^\nu_r}{\xi}{D_\infty^{(0)}=0}$ and using that
    \[
        \max_{\nu\in N(r)}X^\nu_r \to \infty \quad\text{almost surely}
    \]
    as $r\to\infty$, we infer
    \begin{equation}\label{eq:D=0}
        \Pbe{0}{\xi}{\mathcal{D}=0} \leq \lim_{x\to\infty} \Pbe{x}{\xi}{D_\infty^{(0)}=0}.
    \end{equation}
    Next we argue that the limit on the right hand side only takes values in $\{0,1\}$. Let 
    \[
        p(x) \coloneqq \Pbe{x}{\xi}{D_\infty^{(0)}=0}
    \]
    and $p\coloneqq \lim_{x\to\infty} p(x)$.
    Note that, since $\xi$ is non-decreasing, $x\mapsto p(x)$ is non-increasing.
    On the event that the first particle stays above $0$, the first branching time is exponentially distributed with rate $\mu_+$ under $\mathbb{P}^\xi_x$.

    Let $\sigma$ be an exponentially distributed random variable with rate $\mu_+$ and let $G(u)\coloneqq\sum_{k\in\N}p_ku^k$, $u\in[0,1]$, denote the generating function of the offspring distribution. Decomposing whether the initial particle crossed the level $0$ before or after its first branching event, at which it is replaced by $k$ independent copies with probability $p_k$, we have
    \begin{align*}
        p(x) &= \E{x}{\1{B_s \geq 0 \forall s\in[0,\sigma]}\,G\bigl(p(B_\sigma)\bigr)} + \Pb{x}{\exists s\in[0,\sigma] : B_s = 0} \\
        &= \E{0}{\1{B_s \geq -x \forall s\in[0,\sigma]}\,G\bigl(p(x+B_\sigma)\bigr)} + \Pb{0}{\exists s\in[0,\sigma] : B_s = -x}.
    \end{align*}
    Letting $x\to\infty$ and using dominated convergence and the continuity of $G$, we obtain $p=G(p)$. 
    It remains to note that $0$ and $1$ are the only fixed points of $G$ in $[0,1]$. Indeed, $G(0)=0$, $G(1)=1$, and $G$ is strictly convex on $[0,1]$, since $G''(u)=\sum_{k\geq2}k(k-1)p_ku^{k-2}>0$ for $u\in(0,1]$; here we used that $\sum_k kp_k=2$ implies $p_k>0$ for some $k\geq2$. Hence $G(u)<u$ for all $u\in(0,1)$. Consequently,
    \begin{equation}\label{eq:D_infty_0-1}
        p = \lim_{x\to\infty} \Pbe{x}{\xi}{D_\infty^{(0)}=0} \in \{0,1\}.
    \end{equation}
    Therefore, if we can show that $p<1$, the claim follows from \eqref{eq:D=0}. We do so by applying the Paley--Zygmund inequality on the complementary event. By Lemma~\ref{lem:D_convergence} and Fatou's lemma,
    \begin{equation}\label{eq:D_infty-paley}
        \Pbe{x}{\xi}{D_\infty^{(0)}>0} \geq \frac{\Ee{x}{\xi}{D_\infty^{(0)}}^2}{\Ee{x}{\xi}{(D_\infty^{(0)})^2}} \geq \frac{x^2}{\liminf_{t\to\infty}\Ee{x}{\xi}{(D_t^{(0)})^2}} \geq \frac{x^2}{(m_2-1)(x^2+\mu_+^{-1})}.
    \end{equation}
    The right hand side of \eqref{eq:D_infty-paley} converges to $1/(m_2-1)>0$ as $x\to\infty$. Thus
    \[
        \lim_{x\to\infty}\Pbe{x}{\xi}{D_\infty^{(0)}>0} > 0,
    \]
    so that $p<1$ and therefore $p=0$ by \eqref{eq:D_infty_0-1}.
\end{proof}

\section{Many-to-one/two lemmas and stopping lines}\label{sec:many}
    \begin{lemma}[many-to-one lemma]\label{lem:many-to-one}
        Let $(p_k)_{k\in\N}$ fulfill \eqref{eq:mom_offspr} and let $\xi\,:\,\R\mapsto [0,\infty)$ be a locally integrable function. Then for any $t\geq0$ and measurable non-negative function $f$, we have
        \begin{equation*}
            \Ee{x}{\xi}{\sum_{\nu\in N(t)} f(X^\nu_r\,;\,r\leq t) } = \E{x}{{\rm e}^{\int_0^t \xi(B_r)\,\mathrm{d}r}f(B_r\,;\,r\leq t)},
        \end{equation*}
        where $B$ is a Brownian motion.
    \end{lemma}
    \begin{lemma}[many-to-two lemma]\label{lem:many-to-two}
        Let $(p_k)_{k\in\N}$ fulfill \eqref{eq:mom_offspr} and recall the definition of $m_2$. Furthermore let $\xi\,:\,\R\mapsto [0,\infty)$ be a locally integrable function. Then for any $t\geq0$ and measurable non-negative function $f$, we have
        \begin{align*}
            &\Ee{x}{\xi}{\sum_{\substack{\nu_1,\nu_2\in N(t) \\ \nu_1\neq\nu_2}} f(X^{\nu_1}_r\,;\,r\leq t) f(X^{\nu_2}_r\,;\,r\leq t) }\\
            &= (m_2-2) \int_0^t \E{x}{{\rm e}^{\int_0^t\xi(B_r^{1,s})\,\mathrm{d}r + \int_s^t\xi(B_r^{2,s})\,\mathrm{d}r} \xi(B^{1,s}_s)f(B_r^{1,s}\,;\,r\leq t)f(B_r^{2,s}\,;\,r\leq t) }\,\mathrm{d}s,
        \end{align*}
        where $B^{1,s}$ and $B^{2,s}$ are two Brownian motions that coincide until time $s$ and move independently afterwards.
    \end{lemma}
    We also require a variant of the previous two lemmas where particles are observed at stopping times rather than at a fixed time. Let $T=T(B)$ be an almost surely finite stopping time for a Brownian motion. To formulate the analogue for branching Brownian motion, we introduce the notion of a \emph{stopping line}. We define the \emph{$T$-stopping line} by
    \begin{equation}\label{def:stopping_line}
        \mathcal{L}_T \coloneqq \{ (\nu,t) : \nu\in N(t) \text{ and } t=T(X^\nu) \};
    \end{equation}
    importantly, each particle is stopped at its individual stopping time, based solely on its own trajectory, and no lineage is stopped more than once. A trivial stopping line is given by the constant stopping time $T(B) = t$ for some fixed $t\geq0$, in which case $\mathcal{L}_T = N(t) \times \{t\}$. A more thorough and detailed description can be found in \cite[Section 3.2]{MR3568046}. We may now formulate the many-to-one/two lemma in terms of stopping lines.
    \begin{lemma}\label{lem:stopping_line1}
        Let $(p_k)_{k\in\N}$ fulfill \eqref{eq:mom_offspr} and let $\xi\,:\,\R\mapsto [0,\infty)$ be a locally integrable function. Then for any measurable non-negative function $f$, we have
        \begin{equation*}
            \Ee{x}{\xi}{\sum_{(\nu,t)\in\mathcal{L}_T} f\bigl((X^\nu_r)_{r\leq t}, t\bigr)} = \E{x}{{\rm e}^{\int_{0}^{T} \xi(B_r)\,\mathrm{d}r}f\bigl((B_r)_{r\leq T}, T\bigr)}
        \end{equation*}
        where $B$ denotes a Brownian motion and $T=T(B)$ a stopping time for $B$.
    \end{lemma}
    \begin{lemma}\label{lem:stopping_line2}
        Let $(p_k)_{k\in\N}$ fulfill \eqref{eq:mom_offspr} and let $\xi\,:\,\R\mapsto [0,\infty)$ be a locally integrable function. Then for any measurable non-negative function $f$, we have
        \begin{equation*}
        \begin{split}
            &\E{x}{\sum_{\substack{(\nu_1,t_1),(\nu_2,t_2)\in\mathcal{L}_T\\(\nu_1,t_1)\neq(\nu_2,t_2)}} f\bigl((X^{\nu_1}_r)_{r\leq t_1}, t_1\bigr)f\bigl((X^{\nu_2}_r)_{r\leq t_2}, t_2\bigr)}\\
            &= (m_2-2) \!\!\int_0^\infty\!\!\! \E{x}{{\rm e}^{\int_0^{T^{1,s}}\!\!\xi(B_r^{1,s})\mathrm{d}r + \int_s^{T^{2,s}}\!\!\xi(B_r^{2,s})\mathrm{d}r} \xi(B^{1,s}_s) \!\prod_{k=1}^2\! f\bigl((B_r^{k,s})_{r\leq T^{k,s}},T^{k,s}\bigr) \1{T^{k,s}>s}}\mathrm{d}s
        \end{split}
        \end{equation*}
        where $B^{1,s}$ and $B^{2,s}$ are two Brownian motions that coincide until time $s$ and move independently afterwards, and $T^{1,s}=T(B^{1,s})$ and $T^{2,s}=T(B^{2,s})$ denote the stopping times for $B^{1,s}$ and $B^{2,s}$, respectively.
    \end{lemma}
    Lemma~\ref{lem:many-to-one} and Lemma~\ref{lem:many-to-two} follow as special cases of Lemma~\ref{lem:stopping_line1} and Lemma~\ref{lem:stopping_line2}, respectively, by taking the constant stopping time $T\equiv t$.

    \subsection{Proof of the many-to-one lemma for stopping lines}
    As in Section~\ref{sec:change_of_measure}, we prove Lemma~\ref{lem:stopping_line1} via a spine decomposition generalized to stopping lines.
    Among all stopped particles $\nu\in\{\nu : \exists t>0 \text{ s.t. }(\nu,t)\in\mathcal{L}_T\}\eqqcolon \mathcal{N}_T$ (note that $\mathcal{N}_T=N(t)$ when $T\equiv t$), let $\mP$ denote the unique marked (stopped) particle and let $\hat{T} = T(X^{\mP})$ be its associated stopping time. Furthermore, for any $\nu\in N(t)$, let $A_s(\nu)$ denote the number of branching events along its ancestral lineage up to time $s\leq t$, and let $A_T(\nu)$ denote the corresponding quantity up to the stopping time $T(X^\nu)$. With $\mathcal{O}^\nu_i$ as in \eqref{def:Lambda},
    \begin{equation}\label{def:LambdaT}
        \Lambda_T(\nu) \coloneqq \prod_{i=1}^{A_T(\nu)}\mathcal{O}^\nu_i,
    \end{equation}
    with the convention that the empty product equals $1$.
    Writing $\mathcal{F}_{\mathcal{L}_T}$ for the sigma-algebra generated by the stopping line and its past (so that $\mathcal{F}_{\mathcal{L}_T} = \mathcal{F}_t$ when $T\equiv t$), we obtain the following analogue of \eqref{eq:mPart}:
    \begin{equation}\label{eq:nu=marked}
        \Pbe{x}{\xi}{\nu=\mP \,\vert\, \mathcal{F}_{\mathcal{L}_T}} = \Lambda_T(\nu)^{-1} > 0 \quad\text{a.s.}
    \end{equation}
    for every stopped particle $\nu\in\mathcal{N}_T$.
    
    Lemma~\ref{lem:stopping_line1} could also be proved with a change-of-measure argument, using a measure analogous to \eqref{def:Q} but conditioned on the stopping line rather than on a fixed time $t$. Instead, we present a simpler and more direct proof.
    \begin{proof}[Proof of Lemma~\ref{lem:stopping_line1}]
        By \eqref{eq:nu=marked},
        \begin{align*}
            \Ee{x}{\xi}{\sum_{(\nu,t)\in\mathcal{L}_T} f\bigl((X^\nu_r)_{r\leq t}, t\bigr) } 
            &= \Ee{x}{\xi}{\sum_{(\nu,t)\in\mathcal{L}_T} f\bigl((X^\nu_r)_{r\leq t}, t\bigr)\,\Lambda_T(\nu)\,\Pbe{x}{\xi}{\nu=\mP \,\vert\, \mathcal{F}_{\mathcal{L}_T}}} \\
            &= \Ee{x}{\xi}{\sum_{(\nu,t)\in\mathcal{L}_T} f\bigl((X^\nu_r)_{r\leq t}, t\bigr)\,\Lambda_T(\nu)\,\1{\nu=\mP}} \\
            &= \Ee{x}{\xi}{ f\bigl((X^{\mP}_r)_{r\leq {\hat T}}, {\hat T}\bigr)\,\Lambda_T(\mP)}.
        \end{align*}
        Conditionally on the spatial trajectory of $\mP$ and $\hat T$, we have under $\mathbb{P}_{x}^{\xi}$ that
        \[
            A_T(\mP) \sim {\rm Poi}\Bigl(\int_0^{\hat T} \xi(X^{\mP}_r)\,{\rm d}r\Bigr),
        \]
        similar to \eqref{eq:At_law}, and that the $(\mathcal{O}^{\mP}_i)_i$ are i.i.d.\ with law $(p_k)_{k\in\N}$ and independent of $A_T(\mP)$. Since $\sum_k kp_k=2$ by \eqref{eq:mom_offspr}, this yields
        \begin{align*}
            \Ee{x}{\xi}{\Lambda_T(\mP)\,\vert\, \bigl((X^{\mP}_r)_{r\leq {\hat T}}, {\hat T}\bigr)} 
            = \Ee{x}{\xi}{2^{A_T(\mP)}\,\vert\, \bigl((X^{\mP}_r)_{r\leq {\hat T}}, {\hat T}\bigr)} 
            = {\rm e}^{\int_0^{\hat T}\xi(X^{\mP}_r)\,\mathrm{d}r},
        \end{align*}
        and hence
        \begin{equation*}
            \Ee{x}{\xi}{\sum_{(\nu,t)\in\mathcal{L}_T} f\bigl((X^\nu_r)_{r\leq t}, t\bigr) } = \Ee{x}{\xi}{ f\bigl((X^{\mP}_r)_{r\leq {\hat T}}, {\hat T}\bigr)\,{\rm e}^{\int_0^{\hat T}\xi(X^{\mP}_r)\,\mathrm{d}r}}.
        \end{equation*}
        The claim follows since $\bigl((X^{\mP}_r)_{r\leq {\hat T}}, {\hat T}\bigr) \overset{d}{=} \bigl( (B_r)_{r\leq T}, T \bigr)$ under $\mathbb{P}^\xi_x$.
    \end{proof}

    \subsection{Proof of the many-to-two lemma for stopping lines}
    Analogously to $\mP$, we construct $\mP_1$ and $\mP_2$ as follows: at time $t=0$ the initial particle is assigned \emph{two distinct} marks.
    Whenever a particle carrying at least one mark branches, each of its marks is passed, independently of the other, to one of its children chosen uniformly at random. Let $\mP_1$ and $\mP_2$ denote the two unique particles carrying the first and second mark, and $\hat{T}_1=T(X^{\mP_1}), \hat{T}_2=T(X^{\mP_2})$ their associated stopping times. Note that $\mP_1=\mP_2$ if and only if both marks followed the same branching choices. Similar to \eqref{eq:nu=marked}, we have
    \begin{equation}\label{eq:nu=marked2}
        \Pbe{x}{\xi}{\nu_1=\mP_1, \nu_2=\mP_2\,\vert\, \mathcal{F}_{\mathcal{L}_T}} = \Lambda_T(\nu_1)^{-1} \,\Lambda_T(\nu_2)^{-1} > 0 \quad \text{a.s.}
    \end{equation}
    for any two stopped particles $\nu_1,\nu_2\in\mathcal{N}_T$, since both marks propagate independently given the branching structure.
    Furthermore, for two particles $\nu_1,\nu_2\in N(t)$, let 
    \[
        \sigma(\nu_1, \nu_2) = \sup\{s\leq t : \nu_1 \text{ and } \nu_2 \text{ share a common ancestor at  time } s \}
    \]
    denote the time of their most recent common ancestor's branching event.
    In particular, let $\hat{\sigma} \coloneqq \sigma(\mP_1, \mP_2)$ denote the first branching time at which the two marks split into different lineages. In order to prove Lemma~\ref{lem:stopping_line2} we employ a change-of-measure argument that is largely based on the proof of \cite[Lemma~1]{harris_robert_multiple_spines}.
    First, let $\widehat{\mathcal{F}}_{\mathcal{L}_T}$ denote the sigma-algebra $\mathcal{F}_{\mathcal{L}_T}$ enriched with all the information about the marked particles. 
    Recall the definition of $\Lambda_T$ in \eqref{def:LambdaT}.
    Similar to \eqref{def:zeta1}, define the $\widehat{\mathcal{F}}_{\mathcal{L}_T}$-measurable random variable
    \begin{equation*}
        \zeta^{(2)}_T \coloneqq \Lambda_T(\mP_1)\Lambda_T(\mP_2) \exp\Bigl(-(m_2-3)\!\!\int_0^{\hat{\sigma}\wedge \hat{T}_1} \!\!\xi(X^{\mP_1}_r)\,{\rm d}r-\!\int_{0}^{\hat{T}_1}\!\xi(X^{\mP_1}_r)\,{\rm d}r-\!\int_{0}^{\hat{T}_2}\!\xi(X^{\mP_2}_r)\,{\rm d}r\Bigr).
    \end{equation*}
    \begin{lemma}\label{lem:zeta_mean_one}
        $\mathbb{E}_{x}^{\xi}\bigl[\zeta^{(2)}_T\bigr]=1$.
    \end{lemma}
    \begin{proof}
        Let $\widehat{\mathcal{G}}_\infty$ denote the sigma-algebra generated by the whole trajectory of $\mP_1$, and write $\tau\coloneqq\hat\sigma\wedge\hat T_1$. Since the trajectories of $\mP_1$ and $\mP_2$ coincide up to time $\hat\sigma$, we have $\Lambda_\tau(\mP_1)=\Lambda_\tau(\mP_2)$.
        After time $\tau$, the branching along each marked lineage is independent of the past, so by \eqref{eq:At_law} and $\sum_k kp_k=2$ the product of the offspring numbers along $\mP_k$ in $(\tau,\hat T_k]$ has conditional expectation ${\rm e}^{\int_\tau^{\hat T_k}\xi(X^{\mP_k}_r)\,{\rm d}r}$, which cancels with the corresponding part of the exponential in $\zeta^{(2)}_T$. This leaves
        \begin{equation*}
            \Ee{x}{\xi}{\zeta^{(2)}_T\,\vert\,\widehat{\mathcal{G}}_\infty} = \Ee{x}{\xi}{V_\tau\,\vert\,\widehat{\mathcal{G}}_\infty}, \qquad V_s\coloneqq\Lambda_s(\mP_1)^2\,{\rm e}^{-(m_2-1)\int_0^s\xi(X^{\mP_1}_r)\,{\rm d}r}.
        \end{equation*}
        Conditionally on $\widehat{\mathcal{G}}_\infty$, the branching events along $\mP_1$ form a Poisson point process with intensity $\xi(X^{\mP_1}_s)\,{\rm d}s$, and $\mathbb{E}[(\mathcal{O}^{\mP_1}_i)^2]=m_2$. Hence $(V_s)_{s\geq0}$ is a martingale with $V_0=1$ with respect to $(\widehat{\mathcal{G}}_\infty\vee\widehat{\mathcal{F}}_s)_{s\geq0}$, where $\widehat{\mathcal{F}}_s$ denotes $\mathcal{F}_s$ enriched with the information about both marks. As $\tau$ is a stopping time for this filtration, bounded by the $\widehat{\mathcal{G}}_\infty$-measurable time $\hat T_1$, the optional stopping theorem yields $\Ee{x}{\xi}{\zeta^{(2)}_T\,\vert\,\widehat{\mathcal{G}}_\infty}=1$.
    \end{proof}
    Moreover, note that
    \begin{equation}\label{def:Z^2_t}
    \begin{split}
        &\Ee{x}{\xi}{\zeta^{(2)}_T\,\big\vert\, \mathcal{F}_{\mathcal{L}_T}}\\
        &= \sum_{(\nu_1,t_1),(\nu_2,t_2)\in \mathcal{L}_T} {\rm e}^{-(m_2-3)\int_0^{\sigma(\nu_1,\nu_2)\wedge t_1}\xi(X^{\nu_1}_r)\,\mathrm{d}r-\int_{0}^{t_1}\xi(X^{\nu_1}_r)\,\mathrm{d}r-\int_{0}^{t_2}\xi(X^{\nu_2}_r)\,\mathrm{d}r} \eqqcolon Z_T
    \end{split}
    \end{equation}
    by summing over all possibilities for $\mP_1$ and $\mP_2$ together with \eqref{eq:nu=marked2}.
    We now define the two-spine analogue of \eqref{def:Q} as follows,
    \begin{equation}\label{def:Q^2}
        \frac{{\rm d}\widetilde{\mathbb{P}}_x^\xi}{{\rm d}\mathbb{P}_{x}^{\xi}}\Bigg\vert_{\widehat{\mathcal{F}}_{\mathcal{L}_T}} = \zeta^{(2)}_T
    \end{equation}
    and denote expectations with respect to $\widetilde{\mathbb{P}}_x^\xi$ by $\widetilde{\mathbb{E}}_x^\xi$.
    By Lemma~\ref{lem:zeta_mean_one} this measure is a probability measure.
    We need two lemmas. The first one describes the probability of two specific particles being the marked particles under this new measure. The proof is analogous to \cite[Lemma~6]{harris_robert_multiple_spines}.
    \begin{lemma}
        For any $(\nu_1,t_1), (\nu_2,t_2)\in \mathcal{L}_T$ let $t=t_1\wedge t_2$. Then
        \begin{equation}\label{eq:Q_pick_nu}
            \widetilde{\mathbb{P}}^\xi_x\bigl( \nu_1 = \mP_1, \nu_2=\mP_2 \,\vert\,\mathcal{F}_{\mathcal{L}_T} \bigr) = \frac{1}{Z_T} {\rm e}^{-(m_2-3)\int_0^{\sigma(\nu_1,\nu_2)\wedge t}\xi(X^{\nu_1}_r)\,\mathrm{d}r-\int_{0}^{t_1}\xi(X^{\nu_1}_r)\,\mathrm{d}r-\int_{0}^{t_2}\xi(X^{\nu_2}_r)\,\mathrm{d}r}
        \end{equation}    
    \end{lemma}
        \begin{proof}
            By definition of $\widetilde{\mathbb{P}}^\xi_x$ in \eqref{def:Q^2} together with \eqref{def:Z^2_t},
            \begin{align*}
                &\widetilde{\mathbb{P}}^\xi_x\bigl( \nu_1 = \mP_1, \nu_2=\mP_2 \,\vert\,\mathcal{F}_{\mathcal{L}_T} \bigr) = \frac{\Ee{x}{\xi}{\1{\nu_1 = \mP_1, \nu_2=\mP_2} \zeta^{(2)}_T \,\vert\,\mathcal{F}_{\mathcal{L}_T}}}{\Ee{x}{\xi}{\zeta^{(2)}_T \,\vert\,\mathcal{F}_{\mathcal{L}_T}}}\\
                &\quad= \frac1{Z_T}\,{\rm e}^{-(m_2-3)\!\int_0^{\sigma(\nu_1,\nu_2)\wedge t}\!\xi(X^{\nu_1}_r){\rm d}r-\!\int_{0}^{t_1}\xi(X^{\nu_1}_r){\rm d}r-\!\int_{0}^{t_2}\xi(X^{\nu_2}_r){\rm d}r} \\ 
                &\qquad\qquad\times\Lambda_T(\nu_1)\Lambda_T(\nu_2)\,\Pbe{x}{\xi}{\nu_1=\mP_1, \nu_2=\mP_2 \mid \mathcal{F}_{\mathcal{L}_T}}
            \end{align*}
            and plugging in \eqref{eq:nu=marked2} finishes the proof.
        \end{proof}
    This next lemma describes the distribution of $\hat{\sigma}$ under the measure $\widetilde{\mathbb{P}}^\xi_x$: the two marked particles separate from each other at position $y$ with rate $(m_2-2)\,\xi(y)$.
    \begin{lemma}
        Let $\widehat{\mathcal{G}}_t$ denote the sigma-algebra of the trajectory of the first marked particle up to time $t$. Then
        \begin{equation}\label{eq:Q_sigma}
            \widetilde{\mathbb{P}}^\xi_x\bigl(\hat{\sigma}> t \,\vert\,\widehat{\mathcal{G}}_t \bigr) = {\rm e}^{-(m_2-2)\int_0^t\xi(X^{\mP_1}_r)\,\mathrm{d}r}
        \end{equation}
        for all $t\geq0$.
    \end{lemma}
    \begin{proof}
              On $\{\hat\sigma>t\}$ we have $\mP_1=\mP_2$, so that by definition of $\widetilde{\mathbb{P}}^\xi_x$
      \begin{equation*}
          \widetilde{\mathbb{P}}^\xi_x\bigl(\hat{\sigma}>t\,\vert\,\widehat{\mathcal{G}}_t\bigr) = {\rm e}^{-(m_2-1)\int_0^t\xi(X^{\mP_1}_r)\,\mathrm{d}r} \,\Ee{x}{\xi}{\1{\hat{\sigma}>t}\Lambda_t(\mP_1)^2\,\big\vert\,\widehat{\mathcal{G}}_t}.
      \end{equation*}
      Given $\widehat{\mathcal{G}}_t$ and the offspring numbers along $\mP_1$, both marks follow the same child at the $i$-th branching event with probability $1/\mathcal{O}^{\mP_1}_i$. Hence
      \begin{equation*}
          \Ee{x}{\xi}{\1{\hat{\sigma}>t}\Lambda_t(\mP_1)^2\,\big\vert\,\widehat{\mathcal{G}}_t} = \Ee{x}{\xi}{\Lambda_t(\mP_1)\,\big\vert\,\widehat{\mathcal{G}}_t} = \Ee{x}{\xi}{2^{A_t(\mP_1)}\,\big\vert\,\widehat{\mathcal{G}}_t} = {\rm e}^{\int_0^t\xi(X^{\mP_1}_r)\,\mathrm{d}r},
      \end{equation*}
    again making use of
    \[
        A_t(\mP_1)\,\vert\,(X^{\mP_1}_r)_{r\leq t} \sim {\rm Poi}\bigl(\int_0^t \xi(X^{\mP_1}_r)\,{\rm d}r\bigr)
    \] 
    under $\mathbb{P}_{x}^{\xi}$, which completes the proof.
    \end{proof}
    \begin{proof}[Proof of Lemma~\ref{lem:stopping_line2}]
        We follow the same proof strategy as \cite[Lemma~1]{harris_robert_multiple_spines}.
        For $(\nu_1,t_1),(\nu_2,t_2)\in\mathcal{L}_T$ write 
        \[
            Y(\nu_1,\nu_2) = f\bigl((X^{\nu_1}_r)_{r\leq t_1}, t_1\bigr)f\bigl((X^{\nu_2}_r)_{r\leq t_2}, t_2\bigr)
        \]
        and $\hat{T} = \hat{T}_1\wedge\hat{T}_2$. We start by proving
        \begin{equation}\label{eq:many_two_claim}
        \begin{split}
            &\Ee{x}{\xi}{\sum_{(\nu_1,t_1),(\nu_2,t_2)\in\mathcal{L}_T} Y(\nu_1,\nu_2)}\\
            &\quad= \widetilde{\mathbb{E}}^\xi_x\Bigl[ {\rm e}^{(m_2-3)\!\int_0^{\hat{\sigma}\wedge \hat{T}}\xi(X^{\mP_1}_r)\,{\rm d}r+\int_{0}^{\hat{T}_1}\xi(X^{\mP_1}_r)\,{\rm d}r+\int_{0}^{\hat{T}_2}\xi(X^{\mP_2}_r)\,{\rm d}r}\,Y(\mP_1,\mP_2) \Bigr].
        \end{split}
        \end{equation}
        We start with the right hand side. For $(\nu_1,t_1),(\nu_2,t_2)\in\mathcal{L}_T$ write
        \[
            E(\nu_1,\nu_2) = \exp\Bigl((m_2-3)\!\int_0^{\sigma(\nu_1,\nu_2)\wedge t_1}\xi(X^{{\nu}_1}_r)\,{\rm d}r+\int_{0}^{t_1}\xi(X^{{\nu}_1}_r)\,{\rm d}r+\int_{0}^{t_2}\xi(X^{{\nu}_2}_r)\,{\rm d}r\Bigr).
        \]
        Then, summing over all possible pairs of particles and conditioning on $\mathcal{F}_{\mathcal{L}_{T}}$ yields
        \begin{align*}
            \widetilde{\mathbb{E}}^\xi_x\Bigl[ E(\mP_1,\mP_2)Y(\mP_1,\mP_2) \Bigr] \!=\! \widetilde{\mathbb{E}}^\xi_x\Bigl[ \!\!\!\sum_{(\nu_1,t_1),(\nu_2,t_2)\in\mathcal{L}_T} \!\!\!E(\nu_1,\nu_2)Y(\nu_1,\nu_2)\widetilde{\mathbb{P}}^\xi_x\bigl( \nu_1 = \mP_1, \nu_2=\mP_2 \,\vert\,\mathcal{F}_{\mathcal{L}_{T}} \bigr)\Bigr].
        \end{align*}
        From \eqref{eq:Q_pick_nu}, we have
        \begin{align*}
            \widetilde{\mathbb{P}}^\xi_x\bigl( \nu_1 = \mP_1, \nu_2=\mP_2 \,\vert\,\mathcal{F}_{\mathcal{L}_T} \bigr) = \frac{1}{Z_T} (E(\nu_1,\nu_2))^{-1}
        \end{align*}
        and thus
        \begin{align*}
            \widetilde{\mathbb{E}}^\xi_x\Bigl[ E(\mP_1,\mP_2)\,Y(\mP_1,\mP_2) \Bigr] = \widetilde{\mathbb{E}}^\xi_x\Bigl[ \frac1{Z_T} \sum_{(\nu_1,t_1),(\nu_2,t_2)\in\mathcal{L}_T} Y(\nu_1,\nu_2)\Bigr].
        \end{align*}
        Then \eqref{eq:many_two_claim} follows from the definition of $\widetilde{\mathbb{P}}^\xi_x$ together with \eqref{def:Z^2_t}. Averaging over $\hat{\sigma}$ by means of \eqref{eq:Q_sigma} yields
        \begin{align*}
            &\Ee{x}{\xi}{\sum_{(\nu_1,t_1),(\nu_2,t_2)\in\mathcal{L}_T} Y(\nu_1,\nu_2)} = \widetilde{\mathbb{E}}^\xi_x\Bigl[ {\rm e}^{\int_{0}^{\hat{T}}\xi(X^{\mP_1}_r)\,{\rm d}r}\,Y(\mP_1,\mP_1) \1{\hat\sigma \geq \hat{T}}\Bigr]\\
            &\phantom{=}+ (m_2-2)\int_0^\infty \widetilde{\mathbb{E}}^\xi_x\Bigl[ {\rm e}^{\int_{0}^{\hat{T}_1}\xi(X^{\mP_1}_r)\,{\rm d}r+\int_{s}^{\hat{T}_2}\xi(X^{\mP_2}_r)\,{\rm d}r}\,\xi(X^{\mP_1}_s) Y(\mP_1,\mP_2) \1{\hat{T}>s} \,\Big\vert\,\hat{\sigma}\in\mathrm{d}s\Bigr]\,\mathrm{d}s.
        \end{align*}
        By rewriting the first summand as the expectation of a sum over all particles using Lemma~\ref{lem:stopping_line1} and replacing the paths of the marked particles with Brownian motions, the proof is complete.
    \end{proof}

\section{Laplace transforms of Brownian occupation times on the positive half-line}\label{sec:laplace}
In this section, $\lambda>0$ denotes an arbitrary parameter; in the main text the results are applied with $\lambda=\mu_+-\mu_-$.
For $t>0$, let $T_t^{\geq0} \coloneqq \int_0^t \1{B_s\geq 0}\,\mathrm{d}s$, as in \eqref{def:T_occ}, and $T_t^{<0} \coloneqq \int_0^t \1{B_s< 0}\,\mathrm{d}s$ denote the time a Brownian motion spends above $0$ and below $0$, respectively. Also define 
\[
    g_t \coloneqq \sup\{s\in[0,t]\,:\,B_s=0\}
\]
as the last passage time of the origin before time $t$, as in \eqref{def:h-g}.
We gather here results on the Laplace transform of $T^{\geq0}_t$ that are used extensively throughout the article.
\begin{lemma}\label{lem:BB_laplace1}
    Let $t>0$ and let $I\subset (0,t)$ be an interval. For $x,\lambda>0$ we have
    \begin{equation*}
        \E{0}{{\rm e}^{\lambda T_t^{\geq0}}\1{g_t\in I}\,\vert\, B_t\in\mathrm{d}x} = \frac{x\sqrt{t}}{\lambda \sqrt{2\pi}}\, {\rm e}^{\lambda t} \int_I \frac{1-{\rm e}^{-\lambda s}}{(s(t - s))^{\frac{3}{2}}} {\rm e}^{-\frac{x^2s}{2t(t-s)}} \,\mathrm{d}s.
    \end{equation*}
    On the other hand, if $x<0$, then
    \begin{equation*}
        \E{0}{{\rm e}^{\lambda T_t^{\geq0}}\1{g_t\in I}\,\vert\, B_t\in\mathrm{d}x} = \frac{(-x)\sqrt{t}}{\lambda \sqrt{2\pi}}\int_I \frac{{\rm e}^{\lambda s}-1}{(s(t-s))^{\frac{3}{2}}} {\rm e}^{-\frac{x^2s}{2t(t-s)}} \,\mathrm{d}s.
    \end{equation*}
\end{lemma}
\begin{proof}
    First assume $x>0$. Then
    \begin{equation}\label{eq:BB_eq0}
        \E{0}{{\rm e}^{\lambda T_t^{\geq0}}\,\vert\, B_t\in\mathrm{d}x} = \E{0}{{\rm e}^{\lambda (t-g_t) + \lambda T_{g_t}^{\geq0}} \,\vert\, B_t\in\mathrm{d}x} = {\rm e}^{\lambda t} \E{0}{{\rm e}^{-\lambda T_{g_t}^{<0}} \,\vert\, B_t\in\mathrm{d}x}.
    \end{equation}
    Given $g_t$, $T_{g_t}^{<0}$ is uniformly distributed on $[0,g_t]$ (see \cite{Pitman99}); thus
    \begin{equation}\label{eq:BB_eq1}
        \E{0}{{\rm e}^{-\lambda T_{g_t}^{<0}} \,\vert\, B_t\in\mathrm{d}x} = \E{0}{\frac{1-{\rm e}^{-\lambda g_t}}{\lambda g_t} \,\vert\, B_t\in\mathrm{d}x}.
    \end{equation}
    Next we calculate the density of $g_t$. Note that
    \begin{equation*}
        \Pb{0}{g_t \leq s \,\vert\,B_t\in\mathrm{d}x} = \Pb{0}{\min_{s\leq r\leq t}B_r > 0 \,\vert\,B_t\in\mathrm{d}x} = \Pb{0}{\max_{0\leq r\leq t-s}B_r < x \,\vert\,B_t\in\mathrm{d}x},
    \end{equation*}
    where in the last equality we used time-reversibility and symmetry of the Brownian bridge, 
    \begin{align*}
        &\Pb{0}{\min_{s\leq r\leq t}B_r > 0 \,\vert\,B_t\in\mathrm{d}x}\\ &= \Pb{x}{\min_{0\leq r\leq t-s}B_r > 0 \,\vert\,B_t\in\mathrm{d}0} = \Pb{0}{\min_{0\leq r\leq t-s}B_r > -x \,\vert\,B_t\in\mathrm{d}(-x)}.
    \end{align*}
    From Theorem~2.1 in \cite{BeghinOrsinger99} we infer that
    \begin{equation*}
        \Pb{0}{g_t \leq s \,\vert\,B_t\in\mathrm{d}x} = 1 - 2\int_{\frac{x\sqrt{s}}{\sqrt{t(t-s)}}}^{\infty} \frac{{\rm e}^{-y^2/2}}{\sqrt{2\pi}} \,\mathrm{d}y
    \end{equation*}
    and therefore
    \begin{equation}\label{eq:BB_eq2}
        \Pb{0}{g_t \in\mathrm{d}s \,\vert\,B_t\in\mathrm{d}x} = \frac{x\sqrt{t}}{(t - s)^{\frac{3}{2}} \sqrt{s}} \frac{{\rm e}^{-\frac{x^2s}{2t(t-s)}}}{\sqrt{2\pi}}.
    \end{equation}
    Plugging \eqref{eq:BB_eq2} into \eqref{eq:BB_eq1} yields
    \begin{align*}
        \E{0}{{\rm e}^{-\lambda T_{g_t}^{<0}} \,\vert\, B_t\in\mathrm{d}x} &= \frac{x\sqrt{t}}{\lambda \sqrt{2\pi}} \int_0^t \frac{1-{\rm e}^{-\lambda s}}{(s(t - s))^{\frac{3}{2}}} {\rm e}^{-\frac{x^2s}{2t(t-s)}} \,\mathrm{d}s
    \end{align*}
    and together with \eqref{eq:BB_eq0}, this concludes the first case. If $x<0$, note that
    \begin{equation*}
        \E{0}{{\rm e}^{\lambda T_t^{\geq0}}\,\vert\, B_t\in\mathrm{d}x} = \E{0}{{\rm e}^{\lambda T_{g_t}^{\geq0}} \,\vert\, B_t\in\mathrm{d}x}
    \end{equation*}
    and the second case follows from an analogous calculation.
\end{proof}
\begin{lemma}\label{lem:BB_laplace_avg}
    Let $t>0,y\geq0$ and let $I\subset (0,t)$ be an interval. For $\lambda>0$ we have
    \begin{equation}\label{eq:BB_laplace_avg_>0}
        \E{0}{{\rm e}^{\lambda T_t^{\geq0}}\1{g_t\in I} \1{B_t>y}} = \frac{{\rm e}^{\lambda t}}{\lambda\,2\pi} \int_{I} \frac{1-{\rm e}^{-\lambda s}}{s^{3/2}(t-s)^{1/2}} {\rm e}^{-\frac{y^2}{2(t-s)}}\,{\rm d}s
    \end{equation}
    and
    \begin{equation}\label{eq:BB_laplace_avg_<0}
        \E{0}{{\rm e}^{\lambda T_t^{\geq0}}\1{g_t\in I} \1{B_t\leq -y}} = \frac1{\lambda\,2\pi} \int_{I} \frac{1-{\rm e}^{-\lambda s}}{s^{3/2}(t-s)^{1/2}} {\rm e}^{\lambda s-\frac{y^2}{2(t-s)}}\,{\rm d}s.
    \end{equation}
\end{lemma}
\begin{proof}
    By Lemma~\ref{lem:BB_laplace1} and averaging over $B_t$, we have
    \begin{align*}
        \E{0}{{\rm e}^{\lambda T_t^{\geq0}}\1{g_t\in I} \1{B_t>y}} &= \frac1{\sqrt{2\pi t}} \int_{y}^{\infty} {\rm e}^{-\frac{x^2}{2t}} \frac{x\sqrt{t}}{\lambda \sqrt{2\pi}}{\rm e}^{\lambda t}\int_I \frac{1-{\rm e}^{-\lambda s}}{(s(t-s))^{\frac{3}{2}}} {\rm e}^{-\frac{x^2s}{2t(t-s)}} \,\mathrm{d}s\,{\rm d}x \\
        &= \frac{{\rm e}^{\lambda t}}{\lambda\,2\pi} \int_I \frac{1-{\rm e}^{-\lambda s}}{(s(t-s))^{\frac{3}{2}}} \int_y^\infty x\,{\rm e}^{-\frac{x^2}{2(t-s)}}\,{\rm d}x \,\mathrm{d}s
    \end{align*}
    by Fubini's theorem. Together with
    \[
        \int_y^\infty x\,{\rm e}^{-\frac{x^2}{2(t-s)}}\,{\rm d}x = (t-s)\,{\rm e}^{-\frac{y^2}{2(t-s)}}
    \]
    this yields \eqref{eq:BB_laplace_avg_>0}. Equation \eqref{eq:BB_laplace_avg_<0} follows analogously.
\end{proof}
\begin{lemma}\label{lem:BB_laplace_Bt>0}
    For $\lambda,t>0$ we have
    \begin{equation*}
        \E{0}{{\rm e}^{\lambda T^{\geq0}_t}\1{B_t\geq0}} = \frac{{\rm e}^{\lambda t}(1+o_t(1))}{\sqrt{\pi \lambda t}}.
    \end{equation*}
\end{lemma}
\begin{proof}
    From \eqref{eq:BB_laplace_avg_>0} we have
    \begin{align*}
        \E{0}{{\rm e}^{\lambda T^{\geq0}_t}\1{B_t\geq0}} = \frac{{\rm e}^{\lambda t}}{\lambda\,2 \pi t} \int_0^1 \frac{1-{\rm e}^{-\lambda st}}{s^{3/2}(1-s)^{1/2}} \,\mathrm{d}s.
    \end{align*}
    Rewriting
    \begin{equation*}
        1-{\rm e}^{-\lambda st} = \lambda t \int_0^{s} {\rm e}^{-\lambda u t}\,\mathrm{d}u
    \end{equation*}
    and noting that $\int_u^1 s^{-3/2}(1-s)^{-1/2}\,\mathrm{d}s = \frac{2\sqrt{1-u}}{\sqrt{u}}$ gives
    \begin{align*}
        \E{0}{{\rm e}^{\lambda T^{\geq0}_t}\1{B_t\geq0}} &= \frac{2\lambda t\,{\rm e}^{\lambda t}}{\lambda\,2\pi t} \int_0^1 {\rm e}^{-\lambda t u} \frac{\sqrt{1-u}}{\sqrt{u}}\,\mathrm{d}u = \frac{{\rm e}^{\lambda t}}{\pi} \frac{1}{(\lambda t)^{1/2}}\int_0^\infty \frac{{\rm e}^{-u}}{\sqrt{u}}\,\mathrm{d}u \times(1+o_t(1))\\
        &= \frac{{\rm e}^{\lambda t}}{\pi} \frac{1}{(\lambda t)^{1/2}} \sqrt{\pi} \times(1+o_t(1))
    \end{align*}
    and the proof is finished.
\end{proof}

\begin{lemma}\label{lem:BB_laplace2}
For $\lambda,t>0$ and $a\geq0$ we have
\begin{equation*}
    \E{0}{{\rm e}^{\lambda T_t^{\geq0}} B_t \1{B_t\geq a}} \leq \frac{{\rm e}^{\lambda t}}{\sqrt{\lambda\pi}} \int_{a/\sqrt{t}}^\infty x^2 {\rm e}^{-x^2/2}\,{\rm d}x.
\end{equation*}
\end{lemma}
\begin{proof}
    By a calculation analogous to the one leading to \eqref{eq:BB_laplace_avg_>0}, we have
    \begin{equation*}
    \begin{split}
        \E{0}{{\rm e}^{\lambda T_t^{\geq0}} B_t \1{B_t\geq a}} &= \frac{{\rm e}^{\lambda t}}{\lambda\,2\pi} \int_0^t \frac{1-{\rm e}^{-\lambda s}}{s^{3/2}}\int_{a/\sqrt{t-s}}^{\infty} x^2\,{\rm e}^{-x^2/2} \,\mathrm{d}x\,\mathrm{d}s\\
        &\leq \frac{{\rm e}^{\lambda t}}{\sqrt{\lambda\pi}} \int_{a/\sqrt{t}}^\infty x^2\,{\rm e}^{-x^2/2}\,{\rm d}x,
    \end{split}
    \end{equation*}
    where we used that $\int_0^{\infty} \frac{1-{\rm e}^{-\lambda s}}{s^{3/2}} \mathrm{d}s = 2\sqrt{\lambda\pi}$.
\end{proof}

\begin{lemma}\label{lem:BB_laplace_Bt0}
    For $\lambda,t>0$ we have
    \begin{equation*}
        \E{0}{{\rm e}^{\lambda T^{\geq0}_t}\1{B_t\leq0}} = \frac{{\rm e}^{\lambda t}(1+o_t(1))}{2\sqrt{\pi}(\lambda t)^{3/2}}.
    \end{equation*}
\end{lemma}
\begin{proof}
    Equation~\eqref{eq:BB_laplace_avg_<0} gives
    \begin{equation*}
        \E{0}{{\rm e}^{\lambda T^{\geq0}_t}\1{B_t\leq0}} = \frac1{\lambda\,2\pi} \int_{0}^t \frac{1-{\rm e}^{-\lambda s}}{s^{3/2}(t-s)^{1/2}} {\rm e}^{\lambda s}\,{\rm d}s.
    \end{equation*}
    Substituting $u=t-s$, we have
    \begin{equation*}
        \E{0}{{\rm e}^{\lambda T^{\geq0}_t}\1{B_t\leq0}} = \frac{{\rm e}^{\lambda t}}{\lambda\,2\pi} t^{-3/2} \int_{0}^t \frac{1-{\rm e}^{-\lambda (t-u)}}{(1-u/t)^{3/2}u^{1/2}} {\rm e}^{-\lambda u}\,{\rm d}u.
    \end{equation*}
    Dominated convergence gives
    \[
        \lim_{t\to\infty}\int_{0}^t \frac{1-{\rm e}^{-\lambda (t-u)}}{(1-u/t)^{3/2}u^{1/2}} {\rm e}^{-\lambda u}\,{\rm d}u = \int_0^\infty u^{-1/2}{\rm e}^{-\lambda u}\,{\rm d}u = \sqrt{\frac{\pi}{\lambda}},
    \]
    which proves the lemma.
\end{proof}
Define
\[
    h_0 \coloneqq \inf\{ s\geq0 : B_s=0 \}
\]
the first hitting time of the origin.
\begin{lemma}\label{lem:BB_laplace3}
    For $\lambda,z,y,t>0$ and intervals $I,J\subset(0,t)$,
    \begin{equation*}
    \begin{split}
        &\E{z}{{\rm e}^{\lambda T_t^{\geq0}} \1{h_0\in I} \1{g_t\in J} \1{B_t\leq -y}}\\
        &= \frac{z\,{\rm e}^{\lambda t-\sqrt{2\lambda}y}}{\lambda(2\pi)^{3/2}} \int_J \frac{{\rm e}^{-\lambda\frac{(s-s_*)^2}{t-s}}}{(t-s)^{1/2}} \int_I \1{s>h} \frac{{\rm e}^{-\frac{z^2}{2h}}}{h^{3/2}} \frac{1-{\rm e}^{-\lambda (s-h)}}{(s-h)^{3/2}} {\rm d}h\,{\rm d}s,
    \end{split}
    \end{equation*}
    with $s_* = t - \frac{y}{\sqrt{2\lambda}}$.
\end{lemma}
\begin{proof}
    Averaging over the hitting time of $0$ together with the strong Markov property, we have
    \begin{align*}
        &\E{z}{{\rm e}^{\lambda T_t^{\geq0}} \1{h_0\in I} \1{g_t\in J} \1{B_t\leq -y}}\\
        &= \frac{z}{\sqrt{2\pi}} \int_I \frac{{\rm e}^{-\frac{z^2}{2h}}}{h^{3/2}} {\rm e}^{\lambda h}\, \E{0}{{\rm e}^{\lambda T^{\geq0}_{t-h}}\1{h+g_{t-h}\in J}\1{B_{t-h}\leq -y}} \mathrm{d}h
    \end{align*}
    and together with \eqref{eq:BB_laplace_avg_<0} we get
    \begin{align*}
        &\E{z}{{\rm e}^{\lambda T_t^{\geq0}}\1{h_0\in I}\1{g_t\in J}\1{B_t\leq -y}} \\
        &= \frac{z}{\lambda(2\pi)^{3/2}} \int_I \frac{{\rm e}^{-\frac{z^2}{2h}}}{h^{3/2}} {\rm e}^{\lambda h} \int_{0}^{t-h} \1{s+h\in J} \frac{1-{\rm e}^{-\lambda s}}{s^{3/2}(t-h-s)^{1/2}} {\rm e}^{\lambda s-\frac{y^2}{2(t-h-s)}} \,\mathrm{d}s\, \mathrm{d}h \\
        &= \frac{z}{\lambda(2\pi)^{3/2}} \int_I \frac{{\rm e}^{-\frac{z^2}{2h}}}{h^{3/2}} \int_J\1{s>h} \frac{1-{\rm e}^{-\lambda (s-h)}}{(s-h)^{3/2}(t-s)^{1/2}} {\rm e}^{\lambda s-\frac{y^2}{2(t-s)}} \,\mathrm{d}s\, \mathrm{d}h.
    \end{align*}
    By an elementary calculation, $s_* = t-\frac{y}{\sqrt{2\lambda}}$ is the unique maximizer of
    \begin{equation}\label{eq:exp_optimal}
        s\mapsto \lambda s - \frac{y^2}{2(t-s)} \quad\text{and}\quad \lambda s - \frac{y^2}{2(t-s)} = \lambda t-\sqrt{2\lambda}y - \lambda \frac{(s-s_*)^2}{t-s}.
    \end{equation}
    Applying Fubini's theorem together with \eqref{eq:exp_optimal}, we obtain
    \begin{align*}
        &\E{z}{{\rm e}^{\lambda T_t^{\geq0}} \1{h_0\in I} \1{g_t\in J} \1{B_t\leq -y}}\\
        &= \frac{z\,{\rm e}^{\lambda t-\sqrt{2\lambda}y}}{\lambda(2\pi)^{3/2}} \int_J \frac{{\rm e}^{-\lambda\frac{(s-s_*)^2}{t-s}}}{(t-s)^{1/2}} \int_I \1{s>h} \frac{{\rm e}^{-\frac{z^2}{2h}}}{h^{3/2}} \frac{1-{\rm e}^{-\lambda (s-h)}}{(s-h)^{3/2}} {\rm d}h\,{\rm d}s.
    \end{align*}
    This proves the lemma.
\end{proof}

\begin{lemma}\label{lem:BB_laplace3_h}
    Fix $\lambda,z>0$. For any $s>0$,
    \[
         \int_0^s \frac{{\rm e}^{-\frac{z^2}{2h}}}{h^{3/2}} \frac{1-{\rm e}^{-\lambda (s-h)}}{(s-h)^{3/2}} {\rm d}h \leq s^{-3/2} 2^{3/2}\bigl( \frac{\sqrt{2\pi}}{z} + 2\sqrt{\pi\lambda} \bigr)
    \]
    and
    \[
        \lim_{s\to\infty} s^{3/2}\int_0^s \frac{{\rm e}^{-\frac{z^2}{2h}}}{h^{3/2}} \frac{1-{\rm e}^{-\lambda (s-h)}}{(s-h)^{3/2}} {\rm d}h = \frac{\sqrt{2\pi}}{z} + 2\sqrt{\pi\lambda}.
    \]
\end{lemma}
\begin{proof}
    We split the integral into two parts. We first consider
    \begin{equation*}
        \int_0^{s/2} \frac{{\rm e}^{-\frac{z^2}{2h}}}{h^{3/2}} \frac{1-{\rm e}^{-\lambda (s-h)}}{(s-h)^{3/2}} {\rm d}h = s^{-3/2} \int_0^{s/2} \frac{{\rm e}^{-\frac{z^2}{2h}}}{h^{3/2}} \frac{1-{\rm e}^{-\lambda (s-h)}}{(1-h/s)^{3/2}} {\rm d}h.
    \end{equation*}
    Bounding 
    \[\frac{1-{\rm e}^{-\lambda (s-h)}}{(1-h/s)^{3/2}} \leq 2^{3/2}\]
    for $h\leq s/2$ yields
    \begin{equation}\label{eq:BB_laplace3_h1}
        \int_0^{s/2} \frac{{\rm e}^{-\frac{z^2}{2h}}}{h^{3/2}} \frac{1-{\rm e}^{-\lambda (s-h)}}{(s-h)^{3/2}} {\rm d}h \leq s^{-3/2} 2^{3/2} \int_0^{\infty} \frac{{\rm e}^{-\frac{z^2}{2h}}}{h^{3/2}}\,{\rm d}h = s^{-3/2} 2^{3/2} \frac{\sqrt{2\pi}}{z}.
    \end{equation}
    Hence, dominated convergence implies
    \begin{equation}\label{eq:BB_laplace3_h2}
        \lim_{s\to\infty}s^{3/2}\int_0^{s/2} \frac{{\rm e}^{-\frac{z^2}{2h}}}{h^{3/2}} \frac{1-{\rm e}^{-\lambda (s-h)}}{(s-h)^{3/2}} {\rm d}h = \int_0^{\infty} \frac{{\rm e}^{-\frac{z^2}{2h}}}{h^{3/2}}\,{\rm d}h = \frac{\sqrt{2\pi}}{z}.
    \end{equation}
    Similarly, we have
    \begin{equation}\label{eq:BB_laplace3_h3}
        \int_{s/2}^s \frac{{\rm e}^{-\frac{z^2}{2h}}}{h^{3/2}} \frac{1-{\rm e}^{-\lambda (s-h)}}{(s-h)^{3/2}} {\rm d}h \leq s^{-3/2} 2^{3/2} \int_0^{s/2} \frac{1-{\rm e}^{-\lambda h}}{h^{3/2}}\,{\rm d}h \leq s^{-3/2} 2^{3/2} 2\sqrt{\pi\lambda}
    \end{equation}
    and
    \begin{equation}\label{eq:BB_laplace3_h4}
        \lim_{s\to\infty}s^{3/2}\int_{s/2}^s \frac{{\rm e}^{-\frac{z^2}{2h}}}{h^{3/2}} \frac{1-{\rm e}^{-\lambda (s-h)}}{(s-h)^{3/2}} {\rm d}h = 2\sqrt{\pi\lambda}.
    \end{equation}
    Combining \eqref{eq:BB_laplace3_h1} with \eqref{eq:BB_laplace3_h3} yields the first assertion. The second follows from \eqref{eq:BB_laplace3_h2} together with \eqref{eq:BB_laplace3_h4}.
\end{proof}

\begin{lemma}\label{lem:BB_below0}
    Let $\lambda,t>0$ and $y,z\geq0$. Then
    \begin{equation*}
        \E{-z}{{\rm e}^{\lambda T^{\geq0}_t}\1{B_t\leq -y}\1{h_0\leq t}} 
        = \E{0}{{\rm e}^{\lambda T^{\geq0}_t}\1{B_t\leq -y-z}}.
    \end{equation*}
\end{lemma}
\begin{proof}
    For $x\in\R$ let $h_x\coloneqq\inf\{s\geq0 : B_s=x\}$, and set 
    $F(s)\coloneqq\E{0}{{\rm e}^{\lambda T^{\geq0}_s}\1{B_s\leq -y}}$. 
    Since $T^{\geq0}_{h_0}=0$, the strong Markov property at $h_0$ shows that the left hand side equals 
    $\E{-z}{\1{h_0\leq t}\,F(t-h_0)}$. As $h_0$ under $\mathbb{P}_{-z}$ has the same distribution as $h_z$ 
    under $\mathbb{P}_0$, it suffices to show that the right hand side equals $\E{0}{\1{h_z\leq t}\,F(t-h_z)}$.

    Since $(B_{t-r}-B_t)_{r\in[0,t]}$ is again a standard Brownian motion, replacing $B$ by it gives
    \begin{equation}\label{eq:BB_below0-eq1}
        \E{0}{{\rm e}^{\lambda T^{\geq0}_t}\1{B_t\leq -y-z}} 
        = \E{0}{{\rm e}^{\lambda \int_0^t\1{B_r \geq B_t}\,{\rm d}r}\1{B_t\geq y+z}}.
    \end{equation}
    On $\{B_t\geq y+z\}$ we have $h_z\leq t$ and $B_r<z\leq B_t$ for $r<h_z$, so the integral only runs over 
    $[h_z,t]$. The strong Markov property at $h_z$ thus gives
    \begin{equation*}
        \E{0}{{\rm e}^{\lambda T^{\geq0}_t}\1{B_t\leq -y-z}} = \E{0}{\1{h_z\leq t}\,G(t-h_z)}, 
        \qquad G(s)\coloneqq\E{0}{{\rm e}^{\lambda \int_0^s\1{B_r \geq B_s}\,{\rm d}r}\1{B_s\geq y}}.
    \end{equation*}
    Finally, $G=F$ by the same time reversal as in \eqref{eq:BB_below0-eq1}, now on $[0,s]$ and with $y$ 
    in place of $y+z$.
\end{proof}


\newpage
\bibliographystyle{alpha}
\bibliography{bibliography}

\begin{thebibliography}{BBCM22}

\bibitem[ABBS13]{BBMtip2013}
E.~A{\"{\i}}d{\'e}kon, J.~Berestycki, {\'E}.~Brunet, and Z.~Shi.
\newblock Branching {Brownian} motion seen from its tip.
\newblock {\em Probab. Theory Relat. Fields}, 157(1-2):405--451, 2013.

\bibitem[ABGH25]{VarSpeedBBM2025}
Alexander Alban, Anton Bovier, Annabell Gros, and Lisa Hartung.
\newblock From 1 to infinity: the log-correction for the maximum of variable speed branching {Brownian} motion.
\newblock {\em Electron. J. Probab.}, 30:46, 2025.
\newblock Id/No 27.

\bibitem[ABK13]{BBMextremal2013}
Louis-Pierre Arguin, Anton Bovier, and Nicola Kistler.
\newblock The extremal process of branching {Brownian} motion.
\newblock {\em Probab. Theory Relat. Fields}, 157(3-4):535--574, 2013.

\bibitem[BBCM22]{lDevExtremal}
Julien Berestycki, {\'E}ric Brunet, Aser Cortines, and Bastien Mallein.
\newblock A simple backward construction of branching {Brownian} motion with large displacement and applications.
\newblock {\em Ann. Inst. Henri Poincar{\'e}, Probab. Stat.}, 58(4):2094--2113, 2022.

\bibitem[BGP26]{BGP2026}
Julien Berestycki, David Geldbach, and Michel Pain.
\newblock Polynomial slowdown in an angle-dependent 2d branching {Brownian} motion.
\newblock Preprint, {arXiv}:2506.10623 [math.{PR}] (2026), 2026.

\bibitem[BH14]{TwoSpeedExtremal2014}
Anton Bovier and Lisa~B{\"a}rbel Hartung.
\newblock The extremal process of two-speed branching {Brownian} motion.
\newblock {\em Electron. J. Probab.}, 19:28, 2014.
\newblock Id/No 18.

\bibitem[BH15]{VarSpeedBBM2015}
Anton Bovier and Lisa Hartung.
\newblock Variable speed branching {Brownian} motion. {I}: {Extremal} processes in the weak correlation regime.
\newblock {\em ALEA, Lat. Am. J. Probab. Math. Stat.}, 12(1):261--291, 2015.

\bibitem[BH16]{BocharovHarris2016}
Sergey Bocharov and Simon~C. Harris.
\newblock Limiting distribution of the rightmost particle in catalytic branching {Brownian} motion.
\newblock {\em Electron. Commun. Probab.}, 21:12, 2016.
\newblock Id/No 70.

\bibitem[BH20]{VarSpeedBBM2020}
Anton Bovier and Lisa Hartung.
\newblock From 1 to 6 : a finer analysis of perturbed branching {Brownian} motion.
\newblock {\em Commun. Pure Appl. Math.}, 73(7):1490--1525, 2020.

\bibitem[BO99]{BeghinOrsinger99}
L.~Beghin and E.~Orsingher.
\newblock On the maximum of the generalized {B}rownian bridge.
\newblock {\em Liet. Mat. Rink.}, 39(2):200--213, 1999.

\bibitem[Boc20]{CatalyticBBM2020}
Sergey Bocharov.
\newblock Limiting distribution of particles near the frontier in the catalytic branching {Brownian} motion.
\newblock {\em Acta Appl. Math.}, 169:433--453, 2020.

\bibitem[Bra78]{Bramson1978}
Maury~D. Bramson.
\newblock Maximal displacement of branching {Brownian} motion.
\newblock {\em Commun. Pure Appl. Math.}, 31:531--581, 1978.

\bibitem[Bra83]{bramson1983convergence}
Maury Bramson.
\newblock Convergence of solutions of the {K}olmogorov equation to travelling waves.
\newblock {\em Mem. Amer. Math. Soc.}, 44(285):iv+190, 1983.

\bibitem[BS02]{handbookBM}
A.~N. Borodin and Paavo Salminen.
\newblock {\em Handbook of {Brownian} motion: {Facts} and formulae.}
\newblock Probab. Appl. Basel: Birkh{\"a}user, 2nd ed. edition, 2002.

\bibitem[{\v{C}}DO25]{CDO2025}
Ji{\v{r}}{\'{\i}} {\v{C}}ern{\'y}, Alexander Drewitz, and Pascal Oswald.
\newblock On the tightness of the maximum of branching {Brownian} motion in random environment.
\newblock {\em Ann. Probab.}, 53(2):509--543, 2025.

\bibitem[CR88]{ChauvinRouault88}
Brigitte Chauvin and Alain Rouault.
\newblock K{PP} equation and supercritical branching {B}rownian motion in the subcritical speed area. {A}pplication to spatial trees.
\newblock {\em Probab. Theory Related Fields}, 80(2):299--314, 1988.

\bibitem[DHH26]{drewitz2026sublinearpowerlawgrowthlevel}
Alexander Drewitz, Pascal Hanigk, and Lisa Hartung.
\newblock Sublinear power-law growth of level set diameters in heterogeneous f-kpp equations, 2026.

\bibitem[FZ12]{FangZeitouni2012}
Ming Fang and Ofer Zeitouni.
\newblock Slowdown for time inhomogeneous branching {Brownian} motion.
\newblock {\em J. Stat. Phys.}, 149(1):1--9, 2012.

\bibitem[HH09]{HH2009}
J.~W. Harris and S.~C. Harris.
\newblock Branching {Brownian} motion with an inhomogeneous breeding potential.
\newblock {\em Ann. Inst. Henri Poincar{\'e}, Probab. Stat.}, 45(3):793--801, 2009.

\bibitem[HN22]{HN2022}
Fran{\c{c}}ois Hamel and Gr{\'e}goire Nadin.
\newblock Diameters of the level sets for reaction-diffusion equations in nonperiodic slowly varying media.
\newblock {\em Proc. Am. Math. Soc.}, 150(8):3549--3564, 2022.

\bibitem[HR17]{harris_robert_multiple_spines}
Simon~C. Harris and Matthew~I. Roberts.
\newblock The many-to-few lemma and multiple spines.
\newblock {\em Ann. Inst. Henri Poincar\'e Probab. Stat.}, 53(1):226--242, 2017.

\bibitem[LS87]{LalleySellke87}
S.~P. Lalley and T.~Sellke.
\newblock A conditional limit theorem for the frontier of a branching {B}rownian motion.
\newblock {\em Ann. Probab.}, 15(3):1052--1061, 1987.

\bibitem[LS88]{LS1988}
S.~Lalley and T.~Sellke.
\newblock Traveling waves in inhomogeneous branching {Brownian} motions. {I}.
\newblock {\em Ann. Probab.}, 16(3):1051--1062, 1988.

\bibitem[LS89]{LS1989}
S.~Lalley and T.~Sellke.
\newblock Travelling waves in inhomogeneous branching {Brownian} motions. {II}.
\newblock {\em Ann. Probab.}, 17(1):116--127, 1989.

\bibitem[LTZ22]{LTZ2022}
Eyal Lubetzky, Chris Thornett, and Ofer Zeitouni.
\newblock Maximum of branching {Brownian} motion in a periodic environment.
\newblock {\em Ann. Inst. Henri Poincar{\'e}, Probab. Stat.}, 58(4):2065--2093, 2022.

\bibitem[Luo26]{TwoSpeedBRW}
Lianghui Luo.
\newblock {The extremal process of two-speed branching random walk}.
\newblock {\em Electronic Journal of Probability}, 31(none):1 -- 29, 2026.

\bibitem[Mai16]{MR3568046}
Pascal Maillard.
\newblock Speed and fluctuations of {$N$}-particle branching {B}rownian motion with spatial selection.
\newblock {\em Probab. Theory Related Fields}, 166(3-4):1061--1173, 2016.

\bibitem[MZ16]{MaillardZeitouni2016}
Pascal Maillard and Ofer Zeitouni.
\newblock Slowdown in branching {Brownian} motion with inhomogeneous variance.
\newblock {\em Ann. Inst. Henri Poincar{\'e}, Probab. Stat.}, 52(3):1144--1160, 2016.

\bibitem[Pit99]{Pitman99}
Jim Pitman.
\newblock The distribution of local times of a {B}rownian bridge.
\newblock In {\em S\'eminaire de {P}robabilit\'es, {XXXIII}}, volume 1709 of {\em Lecture Notes in Math.}, pages 388--394. Springer, Berlin, 1999.

\end{thebibliography}

\end{document}